\documentclass[11pt,reqno]{amsart}

\usepackage[T1]{fontenc}
\usepackage{lmodern}
\usepackage[letterpaper,margin=24.4mm]{geometry}
\usepackage{amsmath,amssymb,amsthm,mathtools}
\usepackage{microtype}
\usepackage{pgfplots}
\pgfplotsset{compat=1.16}
\usepackage{hyperref}
\hypersetup{colorlinks=true,linkcolor=blue,citecolor=blue,urlcolor=blue,
  pdftitle={Periodic Homogenization of Viscoelasticity with Riesz Fractional Strain},
  pdfauthor={Hermann Douanla, Jean Louis Woukeng}}

\newtheorem{theorem}{Theorem}[section]
\newtheorem{maintheorem}{Theorem}
\newtheorem{proposition}[theorem]{Proposition}
\newtheorem{corollary}[theorem]{Corollary}
\newtheorem{lemma}[theorem]{Lemma}
\theoremstyle{definition}
\newtheorem{definition}[theorem]{Definition}
\theoremstyle{remark}
\newtheorem{remark}[theorem]{Remark}
\theoremstyle{plain}
\newcommand{\eps}{\varepsilon}
\newcommand{\grads}{\nabla^s}
\newcommand{\gradys}{\nabla_y^s}
\newcommand{\Ho}{H^s_0(\Omega)}
\newcommand{\Hdual}{(H^s_0(\Omega))'}
\newcommand{\twoweak}{\stackrel{2}{\rightharpoonup}}
\newcommand{\twostrong}{\stackrel{2}{\longrightarrow}}

\newcommand{\R}{\mathbb R}
\newcommand{\sym}{\operatorname{sym}}
\newcommand{\CC}{\mathbf C}
\newcommand{\Sc}{\mathcal S_{\CC}}
\newcommand{\A}{\mathbb A}
\newcommand{\Ahom}{\mathbb A^\mathrm{hom}}
\newcommand{\Abar}{\overline{\mathbb A}}
\newcommand{\Lap}{\mathcal L_\nu}
\title[Viscoelasticity with Riesz fractional strain]{Periodic Homogenization of Viscoelasticity with Riesz Fractional Strain}
\author[H. Douanla]{Hermann Douanla}
\address{Department of Mathematics, Faculty of Science, University of Yaound\'e I, P.O. Box 812, Yaound\'e, Cameroon}
\email{hermann.douanla@facsciences-uy1.cm}
\author[J. L. Woukeng]{Jean Louis Woukeng}
\address{Department of Mathematics and Computer Science, University of Dschang, P.O. Box 67, Dschang, Cameroon}
\email{jeanlouis.woukeng@univ-dschang.org}
\date{}
\begin{document}
\begin{abstract}
Homogenization of viscoelastic composites can create memory, and nonlocal elasticity couples a body to the material outside it. We study both effects together, for periodic composites with the Riesz fractional strain $e^su=\sym\grads u$ of order $s\in(0,1]$. Displacements vanish outside a bounded open set $\Omega$, the motion is inertial and has zero past history, and the constitutive laws are given by their Laplace symbols; the class contains time-fractional Kelvin--Voigt laws of every order in $(0,1]$, phase-dependent orders and purely elastic phases. As the period tends to zero, the effective law is the homogenized symbol inside $\Omega$ and, for $0<s<1$, the arithmetic average of the symbol outside $\Omega$, where the fractional strain need not vanish. The displacement and the exterior strain converge strongly and the stress weakly, and correctors built from the cell problems give strong convergence of the corrected displacement in $H^s$ and, for the evolution problem, in $L^2_\nu(\R;H^s)$. The proofs combine two-scale convergence of symmetric Riesz strains with cell problems in the Fourier--Laplace domain. For laws given in every strain direction by complete Bernstein functions of the Laplace variable, the effective interior law is again of this form, with a variational formula for its viscosity. For Kelvin--Voigt phases with positive semidefinite viscosity, we characterize the strain directions in which homogenization creates memory: those in which the viscous stress of the elastically corrected strain has nonzero periodic divergence. A laminate whose constituents share a single relaxation rate develops, under normal extension, an additional rate in its effective interior law.
\end{abstract}
\maketitle

\section{Introduction}
\subsection{Problem and motivation}\label{sec:motivation}
Viscoelastic materials respond to the history of loading, and fractional constitutive laws describe power-law creep and relaxation \cite[Section~3.1]{Mainardi}. Memory can also arise from the microstructure alone: a composite of Kelvin--Voigt phases, none of which has a hereditary term, that is, a term depending on the past strain history, may have an effective law with one \cite{FrancfortSuquet,SanchezPalencia}. Tartar \cite{Tartar} showed that weak limits of solutions of the equations $\partial_tu+a_\eps(x)u=f$ satisfy an equation with a convolution kernel whose relaxation rates lie between the bounds of the coefficients $a_\eps$. Nonlocality can enter in space as well. The Riesz fractional strain $e^su=\sym\grads u$ of order $s\in(0,1]$ is the classical strain at $s=1$, and for $0<s<1$ its value at a point depends on the displacement away from that point. \v{S}ilhav\'y established its Korn inequality and compatibility conditions in three dimensions \cite{Silhavy}, and Evgrafov and Bellido proved well-posedness of an Eringen-type model with a Riesz kernel \cite{EvgrafovBellido}. This paper studies periodic homogenization when memory in time and the Riesz strain in space are present together.

The order $s$ is fixed, independent of the period $\eps$ of the microstructure, while the temporal memory, possibly of fractional order $\gamma$, is carried by the constitutive law. Displacements vanish outside a bounded open set $\Omega$, but for $s<1$ their fractional strain need not vanish outside $\Omega$, so the stress in $\Omega$ and on $\Omega^c$ enters the weak balance of momentum, which is posed in $\Omega$. We assume that the periodic composite fills the whole space and that the displacement is held at zero outside $\Omega$; the exterior strain then acts through the constitutive law of the same composite. A different exterior material would change the exterior law accordingly. Two questions guide the analysis. Which constitutive law acts in $\Omega$ and on $\Omega^c$ in the periodic limit? In which strain directions does homogenization of Kelvin--Voigt constituents create a hereditary term in the effective interior law?

\emph{Notation.} Let $\Omega\subset\R^N$ be a bounded open set, $N\ge2$ (for $N=1$ the strain is scalar), and write $\Omega^c=\R^N\setminus\Omega$. Let $Y=(0,1)^N$; ``periodic'' means $Y$-periodic, and the subscript $\#$ denotes $Y$-periodicity. Throughout, $\eps>0$ is the period of the microstructure: the periodic coefficients introduced below, $\mathbb C(y)$, $\rho(y)$ and $\A(y,p)$, act at the point $x$ through $\mathbb C(x/\eps)$, $\rho(x/\eps)$ and $\A(x/\eps,p)$, which are $\eps Y$-periodic in $x$, and we study the limit $\eps\to0$. Families indexed by $\eps$ are written $(u_\eps)_{\eps>0}$; a statement about a family as $\eps\to0$ means that it holds along every sequence $\eps_n\to0$, and subsequences are taken along such sequences. Let $\mathcal S=\R^{N\times N}_\mathrm{sym}$, with the Frobenius product $P:T=\sum_{i,j}P_{ij}T_{ij}$ and the norm $|P|=(P:P)^{1/2}$. We write $L(\mathcal S)$ for the space of linear maps from $\mathcal S$ to $\mathcal S$, normed by the operator norm; self-adjointness in $L(\mathcal S)$ refers to this product, and for self-adjoint $\mathbb A$ and $\mathbb B$, $\mathbb A\le\mathbb B$ means $\mathbb AE:E\le\mathbb BE:E$ for every $E\in\mathcal S$, and $\operatorname{Tr}$ denotes the trace of a linear map on $\mathcal S$, while $\operatorname{tr}$ denotes the trace of a matrix. We write $\mathbf 1_D$ for the indicator function of a set $D$, and $\CC$ for the field of complex numbers, to distinguish it from the elasticity tensor $\mathbb C$.

The strain of a displacement $u$ is $e^su=\sym\grads u$, where the whole-space Riesz gradient $\grads$ acts componentwise, and the space $\Ho$ of admissible displacements is the closure of $C_c^\infty(\Omega;\R^N)$ in $H^s(\R^N;\R^N)$ (Definition~\ref{def:fractional-strain}). The fractional divergence $\operatorname{div}^s:L^2(\R^N;\mathcal S)\to\Hdual$ is defined by
\[
 \langle \operatorname{div}^sT,\varphi\rangle_{\Hdual,\Ho}=-\int_{\R^N}T:e^s\varphi\,dx
 \qquad\forall\,\varphi\in \Ho.
\]
This bounded operator maps $L^2(\R^N;\mathcal S)$-valued time distributions to $\Hdual$-valued time distributions. Tested on $C_c^\infty(\Omega;\R^N)$, $\operatorname{div}^sT$ is the row-wise fractional divergence of $T$ in the sense of distributions on $\Omega$; at $s=1$ it is the usual divergence in $H^{-1}(\Omega;\R^N)$.

\emph{Elastic equilibrium.} Let $\mathbb C(y):\mathcal S\to\mathcal S$ be measurable, periodic and self-adjoint, with
\begin{equation}\label{eq:elastic-bounds}
 \alpha|E|^2\le \mathbb C(y)E:E\le\beta |E|^2
 \quad(E\in\mathcal S),\qquad 0<\alpha\le\beta .
\end{equation}
For a static load $g\in\Hdual$, the displacement $u_\eps\in\Ho$ solves $-\operatorname{div}^s\bigl(\mathbb C(x/\eps) e^s u_\eps\bigr)=g$ in $\Omega$, $u_\eps=0$ on $\Omega^c$, that is,
\[
 \int_{\R^N}\mathbb C(x/\eps)e^su_\eps:e^s\varphi\,dx
   =\langle g,\varphi\rangle_{\Hdual,\Ho}
   \qquad\forall\,\varphi\in \Ho.
\]
Equivalently, $u_\eps$ minimizes
\begin{equation}\label{eq:energy}
 J_\eps(u)=\frac12\int_{\R^N}\mathbb C(x/\eps)e^su:e^su\,dx
 -\langle g,u\rangle_{\Hdual,\Ho},\qquad u\in \Ho.
\end{equation}

\emph{Viscoelastic evolution.} Let $\rho$ be a periodic mass density, that is, a measurable periodic map $\rho:\R^N\to\R^{N\times N}_\mathrm{sym}$ with $\rho_0|\xi|^2\le\rho(y)\xi\cdot\xi\le\rho_1|\xi|^2$ for constants $0<\rho_0\le\rho_1$, and let $\A(y,p)$ be the Laplace symbol of a periodic constitutive law (Definition~\ref{def:memory-law}), that is, the tensor by which it acts after the Fourier--Laplace transform in time. The microscopic balance and constitutive law are written as follows, with the time derivatives understood distributionally:
\begin{equation}\label{eq:dynamic-strong}
\begin{aligned}
 \rho(x/\eps)\partial_t^2u_\eps-\operatorname{div}^s\sigma_\eps &= f
     &&\text{in }\R\times\Omega,\\
 \sigma_\eps &= \A(x/\eps,\partial_t)e^su_\eps
     &&\text{in }\R\times\R^N,\\
 u_\eps &=0 &&\text{on }\R\times\Omega^c,\\
 u_\eps &=0 &&\text{for }t<0 .
\end{aligned}
\end{equation}
The load $f$ is causal, that is, it vanishes for $t<0$, and $\A(x/\eps,\partial_t)$ denotes the operator with Laplace symbol $\A(x/\eps,p)$ (Section~\ref{sec:dynamic}). The weak form of \eqref{eq:dynamic-strong} reads
\begin{equation}\label{eq:dynamic-weak}
 \frac{d^2}{dt^2}\int_\Omega \rho(x/\eps)u_\eps\cdot\varphi\,dx
 +\int_{\R^N}\sigma_\eps:e^s\varphi\,dx
 =\langle f,\varphi\rangle_{\Hdual,\Ho}
 \qquad\forall\,\varphi\in\Ho.
\end{equation}
This identity holds in the sense of distributions in time for the solutions of Definition~\ref{def:causal}. We write it as $\rho(x/\eps)\partial_t^2u_\eps-\operatorname{div}^s\sigma_\eps=f$ in $\Hdual$.

\subsection{Related work}
\emph{Fractional elasticity and homogenization of nonlocal operators.} In addition to the well-posedness result recalled above, Evgrafov and Bellido \cite{EvgrafovBellido} discuss heterogeneous extensions of their Eringen-type model, and Bellido, Cueto, and Mora-Corral \cite{BCM} derive nonlocal linear elasticity by linearization. In our model, the periodic tensor acts pointwise on the Riesz strain and the energy is integrated over the whole space. Our two-scale argument builds on \cite{Allaire,LNW,Nguetseng} and on the two-scale calculus for Riesz fractional gradients of \cite{Douanla}. Caponi, Carbotti, and Maione \cite{CaponiCarbottiMaione} establish $H$-compactness for operators in fractional divergence form, and Buchinger et al.\ \cite{BuchingerEtAl} characterize homogenization limits for nonlocal diffusion through local topologies, with $H$-convergence in the domain and weak-star convergence on its complement, and compare them with the nonlocal $H$-convergence of \cite{WaurickNonlocal}. In the scalar periodic theory \cite{Douanla}, the interior coefficient is the classical homogenized matrix and the exterior coefficient its cell average. Compared with that theory, the symmetric strain requires the periodic Korn inequality \eqref{eq:periodic-korn}, a characterization of compatible periodic strain fluctuations (Proposition~\ref{prop:periodic-strains}), and the identification and realization of two-scale limits at amplitude $\eps^s$, with control of the strain on $\Omega^c$ (Theorem~\ref{thm:strain}). The evolution result of \cite{Douanla} concerns a scalar parabolic problem without memory; the inertial problem with memory, its correctors and stress reconstruction (Section~\ref{sec:dynamic}), and the results of Sections~\ref{sec:structure} and~\ref{sec:layered} are specific to the present paper.

\emph{Homogenization of time-fractional viscoelasticity.} Waurick \cite{Waurick} treats the local strain $e(u)=\sym\nabla u$, which is the case $s=1$ here, with sequences of single-order constitutive laws $C_n+D_n\partial_t^\gamma$, $\gamma\in[1/2,1]$. His compactness theorem gives, for bounded coefficients satisfying uniform positivity conditions, subsequential limits in the sense of G-convergence for evolutionary equations; the effective law is computed explicitly in the one-dimensional periodic case. Cherednichenko and Waurick \cite{CherednichenkoWaurick} derive operator-norm estimates for a one-dimensional periodic problem. In the periodic setting of Theorem~\ref{thm:dynamic}, the effective law is given by cell problems in every dimension $N\ge2$ and for every $s\in(0,1]$, the whole family converges, and correctors are constructed. The class of constitutive laws, defined by conditions (H1)--(H3) of Definition~\ref{def:memory-law}, contains all temporal orders $\gamma\in(0,1]$, including $\gamma<1/2$, as well as phase-dependent orders and purely elastic phases. At $s=1$, for periodic coefficients, the law $\mathbb C(y)+p^\gamma\mathbb D(y)$ of \cite{Waurick} satisfies (H1)--(H3) by Proposition~\ref{prop:memory-examples}(1), so Theorem~\ref{thm:dynamic} applies to it for every load $f$ as in that theorem. Picard, Trostorff and Waurick \cite[Theorems~3.5 and~4.1]{PicardTrostorffWaurick} proved well-posedness of the time-fractional Kelvin--Voigt model with the law $C+D\partial_t^\gamma$ for every $\gamma\in(0,1]$, assuming that $C$ and $D$ are nonnegative and self-adjoint, with $D$ strictly positive definite on its range and $C$ strictly positive definite on the null space of $D$. We prove well-posedness directly in the displacement formulation, by the Lax--Milgram lemma at each Laplace parameter and a Paley--Wiener argument (Lemma~\ref{lem:laplace}, Definition~\ref{def:causal} and Lemma~\ref{lem:causality}). This proof covers the nonlocal strain $e^s$ and the whole class (H1)--(H3), and its bounds are uniform in $\eps$, as the passage to the limit requires.

\emph{Memory in homogenized viscoelastic composites.} Sanchez-Palencia \cite[Chapter~6, Section~4]{SanchezPalencia} showed that homogenization of Kelvin--Voigt composites with the local strain ($s=1$) can produce a hereditary term, and Francfort, Leguillon and Suquet \cite{FrancfortLeguillonSuquet,FrancfortSuquet} studied this effect in the same setting; see Remark~\ref{rem:FS}. Tartar \cite{Tartar} analysed it on the scalar equations $\partial_tu+a_\eps(x)u=f$ recalled above, which have no spatial derivative, and Mascarenhas \cite{Mascarenhas} on their periodic analogue with a coefficient depending also on time, for which the memory kernel is no longer of convolution type. Bhattacharya et al.\ \cite{Bhattacharya,BhattacharyaLiu} treated one-dimensional Kelvin--Voigt cells. Golden and Papanicolaou \cite{GoldenPapanicolaou} developed the analytic continuation method for effective coefficients; see also \cite{Milton}, and \cite{GibianskyMilton} for bounds on complex effective moduli. Cherkaev \cite{Cherkaev} relates the relaxation spectrum to the microgeometry of a composite. Ram\'irez-Torres, Penta, and Grillo \cite{RamirezPentaGrillo} derive cell problems for fractional viscoelastic composites in a quasistatic setting, Visintin \cite{Visintin} obtains effective history-dependent relations for periodic quasistatic viscoelastic processes, and Gallican and Brenner \cite{Gallican} study the effective relaxation spectrum of composites with fractional Zener constituents. Gallican, Brenner and Suquet \cite{GallicanBrennerSuquet} obtain exact relations for moments of the effective relaxation spectrum.

\subsection{Contributions}
We identify the effective constitutive law for periodic inertial viscoelastic systems with symmetric Riesz strain. The homogenized symbol, obtained from a cell problem at each Laplace parameter, governs the stress in $\Omega$, and, for $0<s<1$, the arithmetic average of the microscopic symbol governs the stress on $\Omega^c$. No regularity of $\Omega$ is assumed: the boundary may have positive measure, and the exterior law then acts on it. We prove strong convergence of the exterior strains and construct displacement correctors for which the corrected error tends to zero in $H^s$ at equilibrium and in $L^2_\nu(\R;H^s)$ for the evolution problem (Theorems~\ref{thm:elastic} and~\ref{thm:dynamic}; the exterior is handled through Lemma~\ref{lem:exterior}). The cell correctors also yield a reconstruction of the microscopic stress in the temporal norms specified in Proposition~\ref{prop:stress-reconstruction}.

The periodic cell problem is independent of the spatial order $s$ (Definition~\ref{def:compatible}), so the structure results below hold for every $s\in(0,1]$, including the classical strain $s=1$. For the Bernstein laws introduced before Theorem~\ref{thm:structure}, the homogenized symbol admits a representation by a positive relaxation measure, which may be zero, and its effective viscosity has a variational formula.

For Kelvin--Voigt constituents with positive semidefinite viscosity, we characterize the strain directions in which homogenization creates a hereditary term, which here means a nonzero relaxation measure, although the constituents have none. The criterion is a periodic divergence condition on the viscous stress of the elastically corrected strain (Theorem~\ref{thm:structure}(3)). It allows the viscosity to vanish in a phase, and for $0<s<1$ the exterior law keeps its Kelvin--Voigt form. Two sufficient conditions for the absence of memory were known: proportional coefficients $\mathbb V=\kappa\mathbb C$ \cite{SanchezPalencia}, and, for uniformly coercive viscosity, coinciding elastic and viscous cell correctors \cite{FrancfortSuquet}. In that coercive setting the second condition is also necessary, since the mass of the created relaxation measure is the elastic energy of the difference of the two correctors; this identity can be read off from \cite{FrancfortSuquet} and is among the exact relations of Gallican, Brenner and Suquet \cite{GallicanBrennerSuquet} (Remarks~\ref{rem:mass} and~\ref{rem:FS}). For semidefinite viscosity, the viscous cell energy need not attain its infimum (Remark~\ref{rem:semidefinite}), and the criterion tests whether the elastic cell corrector attains it. To our knowledge, this characterization has not been stated before.

\subsection{Main results}
Write $\dot H^s_\#(Y;\R^N)$ for the mean-zero periodic Sobolev space, $e_y^s=\sym\gradys$ for the periodic fractional strain and $e_y=\sym\nabla_y$ for the classical periodic strain.

\begin{maintheorem}\label{thm:strain}
Let $(v_\eps)_{\eps>0}$ be a family in $\Ho$ with $v_\eps\rightharpoonup v$ in $\Ho$ as $\eps\to0$. Let $(\eps_n)_{n\in\mathbb N}$ be a sequence of positive numbers tending to zero such that $e^sv_{\eps_n}\twoweak F$ (Definition~\ref{def:two-scale}). Then
\[
 F(x,y)=e^s v(x)+\mathbf 1_\Omega(x)e_y^s w(x,y)
 \qquad\text{for a.e. }(x,y)\in\R^N\times Y
\]
for a unique $w$ in the space $L^2(\Omega;\dot H^s_\#(Y;\R^N))$. Conversely, for every $v\in\Ho$ and every $w$ in this space, there is a family $(c_\eps)_{\eps>0}$ in $\Ho$ with $c_\eps\rightharpoonup0$ in $\Ho$, of the form $c_\eps=\eps^s w_{j(\eps)}(x,x/\eps)$, extended by zero, for finite Fourier sums $w_j$ approximating $w$ (Definition~\ref{def:corrector}), such that $e^s(v+c_\eps)\twostrong e^sv+\mathbf 1_\Omega e_y^sw$.
\end{maintheorem}

Let $\mathbb C$ satisfy \eqref{eq:elastic-bounds} and $g\in\Hdual$. Section~\ref{sec:elastic} defines the elastic cell corrector $\chi_E$, the homogenized tensor $\mathbb C^\mathrm{hom}$ and the Voigt average $\overline{\mathbb C}=\int_Y\mathbb C(y)\,dy$.

\begin{maintheorem}\label{thm:elastic}
For each $\eps>0$, let $u_\eps\in\Ho$ be the unique minimizer of $J_\eps$ in \eqref{eq:energy}. As $\eps\to0$, the family $(u_\eps)_{\eps>0}$ converges weakly in $\Ho$ and strongly in $L^2(\R^N;\R^N)$ to the unique minimizer $u_0$ of
\[
 J_0(u)=\tfrac12\int_\Omega\mathbb C^\mathrm{hom}e^su:e^su\,dx
       +\tfrac12\int_{\Omega^c}\overline{\mathbb C}e^su:e^su\,dx-\langle g,u\rangle,\qquad u\in\Ho.
\]
The family $(e^su_\eps)_{\eps>0}$ converges strongly two-scale to $F_0\in L^2(\R^N\times Y;\mathcal S)$, defined by
\[
 F_0(x,y)=e^su_0(x)+\mathbf 1_\Omega(x)\,e_y\chi_{e^su_0(x)}(y)
 \qquad\text{for a.e. }(x,y)\in\R^N\times Y.
\]
Let $w(x,\cdot)=(-\Delta_y)^{(1-s)/2}\chi_{e^s u_0(x)}$ for $x\in\Omega$, where $(-\Delta_y)^{(1-s)/2}$ is the multiplier $|q|^{1-s}$ on the nonzero Fourier modes (see \eqref{eq:periodic-iso}). The realization of $w$ constructed in Proposition~\ref{prop:elastic-realization} is a family $(c_\eps)_{\eps>0}$ satisfying $c_\eps\rightharpoonup0$ in $\Ho$ and $\|u_\eps-u_0-c_\eps\|_{H^s(\R^N)}\to0$.
Moreover, $e^su_\eps\to e^su_0$ strongly in $L^2(\Omega^c;\mathcal S)$, and
\[
 \int_D\mathbb C(x/\eps)e^su_\eps:e^su_\eps\,dx
 \longrightarrow \int_D\mathbb C_D e^su_0:e^su_0\,dx,
 \quad (D,\mathbb C_D)\in\{(\Omega,\mathbb C^\mathrm{hom}),(\Omega^c,\overline{\mathbb C})\}.
\]
More generally, the stresses $\sigma_\eps=\mathbb C(x/\eps)e^su_\eps$ converge strongly two-scale to $\mathbb CF_0$ and weakly in $L^2(\R^N;\mathcal S)$ to
\[
 \sigma_0=\bigl(\mathbf 1_\Omega\mathbb C^\mathrm{hom}+\mathbf 1_{\Omega^c}\overline{\mathbb C}\bigr)e^su_0,
\]
and the energy densities $\sigma_\eps:e^su_\eps$ converge to $\sigma_0:e^su_0$ weakly in $L^1(\R^N)$.
\end{maintheorem}

Proposition~\ref{prop:contrast} characterizes the strain directions on which $\mathbb C^\mathrm{hom}$ and $\overline{\mathbb C}$ agree.

For the dynamic problem, let $\rho$ be the mass density of Section~\ref{sec:motivation}, and let $\A(y,p)$ be the Laplace symbol of a periodic constitutive law, with abscissa $\nu_0\ge0$ in the sense of Definition~\ref{def:memory-law}; that is, (H1)--(H3) hold on the half-plane $\operatorname{Re}p>\nu_0$, where (H3) is the rotated coercivity condition. An example is the time-fractional Kelvin--Voigt law $\mathbb C(y)+p^{\gamma}\mathbb D(y)$ with $\mathbb D$ uniformly coercive and $\gamma\in(0,1]$ (Proposition~\ref{prop:memory-examples}(1)). For each Laplace parameter $p$, write $\Ahom(p)$ for the homogenized symbol of $\A(\cdot,p)$, computed by the complex cell problem of Section~\ref{sec:dynamic}, and write $\Abar(p)=\int_Y\A(y,p)\,dy$. In Theorem~\ref{thm:dynamic}, hats denote the Fourier--Laplace transform in time, with $p=\nu+i\omega$; the weighted spaces $L^2_\nu$, $H^k_\nu$ and $H^{-1}_\nu$ are defined in Section~\ref{sec:dynamic}.

\begin{maintheorem}\label{thm:dynamic}
Fix $0<s\le1$ and $\nu>\nu_0$. Let $f\in H^1_\nu(\R;\Hdual)$ be real-valued and vanish for $t<0$, and, for each $\eps>0$, let $u_\eps$ be the solution of Definition~\ref{def:causal} of \eqref{eq:dynamic-strong}--\eqref{eq:dynamic-weak}, with stress $\widehat\sigma_\eps=\A(x/\eps,p)e^s\widehat u_\eps$. Then, as $\eps\to0$, $u_\eps\to u_0$ strongly in $H^1_\nu(\R;L^2(\Omega))$ and weakly in $L^2_\nu(\R;\Ho)$, where $u_0\in L^2_\nu(\R;\Ho)$ is the unique solution, vanishing for $t<0$, of the effective problem in the sense of Definition~\ref{def:causal} with the effective form $b_0$ of Section~\ref{sec:fixed-p} in place of $b_\eps$
\begin{align*}
 \widehat\sigma_0&=\bigl(\mathbf 1_\Omega\Ahom(p)+\mathbf 1_{\Omega^c}\Abar(p)\bigr)e^s\widehat u_0,\\
 \overline\rho\,\partial_t^2u_0-\operatorname{div}^s\sigma_0&=f
       \quad\text{in }H^{-1}_\nu(\R;\Hdual),\qquad \overline\rho=\int_Y\rho\,dy .
\end{align*}
The stresses $\sigma_\eps$ converge weakly to $\sigma_0$ in $H^{-1}_\nu(\R;L^2(\R^N;\mathcal S))$. If $f\in H^2_\nu(\R;\Hdual)$, this weak convergence holds in $L^2_\nu(\R;L^2(\R^N;\mathcal S))$.

There is a dynamic corrector constructed from $u_0$ and the cell correctors as in Definition~\ref{def:dynamic-corrector}, with $c_\eps\rightharpoonup0$ in $L^2_\nu(\R;\Ho)$ and $\|u_\eps-u_0-c_\eps\|_{L^2_\nu(\R;H^s)}\to0$. The truncations $\mathbf 1_{t>0}c_\eps$ are causal and have the same properties. Moreover, $e^su_\eps\to e^su_0$ strongly in $L^2_\nu(\R;L^2(\Omega^c;\mathcal S))$.
\end{maintheorem}

Proposition~\ref{prop:kinetic} gives the convergence of the integrated kinetic energy, and Proposition~\ref{prop:stress-reconstruction} that of the reconstructed stress to the microscopic stress in $H^{-1}_\nu(\R;L^2(\R^N;\mathcal S))$, and in $L^2_\nu(\R;L^2(\R^N;\mathcal S))$ if $f\in H^2_\nu(\R;\Hdual)$; Corollary~\ref{cor:L2-loads} extends these results to loads in $L^2_\nu(\R;L^2(\Omega))$, the $L^2_\nu$ stress assertions then requiring $f\in H^1_\nu(\R;L^2(\Omega))$.

The next theorem describes the structure of the homogenized symbol for the Bernstein laws
\[
 \A(y,p)=\mathbb C(y)+p\,\mathbb V(y)+\int_{(0,\infty)}\frac{p}{p+r}\,\mathbb M_y(dr).
\]
Here $\mathbb V\ge0$ is a periodic viscosity tensor and the relaxation measure $\mathbb M_y$ is a positive tensor-valued measure on relaxation rates $r>0$, the inverses of the relaxation times. The precise assumptions are those of Proposition~\ref{prop:memory-examples}(2), and we call these laws \emph{Bernstein laws}. By Proposition~\ref{prop:memory-examples}(3), this class contains the time-fractional Kelvin--Voigt laws $\mathbb C+p^\gamma\mathbb D$ with $\mathbb C$ satisfying \eqref{eq:elastic-bounds} and $\mathbb D$ measurable, periodic, bounded, self-adjoint and positive semidefinite, as well as phase-dependent fractional orders. For $E\in\mathcal S$, let $\chi^{\mathbb C}_E$ denote the elastic cell corrector of $\mathbb C$ from Section~\ref{sec:elastic}.

\begin{maintheorem}\label{thm:structure}
Let $\A$ be a Bernstein law.
\begin{enumerate}
\item The homogenized symbol $\Ahom$ extends holomorphically to $\CC\setminus(-\infty,0]$, and there are an effective viscosity tensor $0\le\mathbb V_*\le\overline{\mathbb V}$ and a positive, locally finite tensor-valued Borel measure $\mathbb M_\mathrm{int}$ satisfying
\[
 \int_{(0,\infty)}(1+r)^{-1}\operatorname{Tr}\mathbb M_\mathrm{int}(dr)<\infty,
\]
such that, for every $p\in\CC\setminus(-\infty,0]$,
\[
 \Ahom(p)=\mathbb C^\mathrm{hom}+p\,\mathbb V_*+\int_{(0,\infty)}\frac{p}{p+r}\,\mathbb M_\mathrm{int}(dr),
\]
whereas $\Abar$ has the averaged data $\overline{\mathbb C}$ and $\overline{\mathbb V}$ and the relaxation measure $\overline{\mathbb M}$ satisfying $\overline{\mathbb M}(B)=\int_Y\mathbb M_y(B)\,dy$ for every relatively compact Borel set $B\subset(0,\infty)$. For $\lambda>0$, $\Abar(\lambda)-\Ahom(\lambda)\ge0$. By the above representation, $\Ahom$ is itself a Bernstein law, with constant data $\mathbb C^\mathrm{hom}$, $\mathbb V_*$ and $\mathbb M_\mathrm{int}$, after enlarging $\beta$ if necessary.
\item For every $E\in\mathcal S$,
\[
 \mathbb V_*E:E=\inf_{\varphi\in\dot H^1_\#(Y;\R^N)}\int_Y\mathbb V(y)(E+e_y\varphi):(E+e_y\varphi)\,dy .
\]
\item Let $\A=\mathbb C+p\,\mathbb V$ be of Kelvin--Voigt type, so that $\mathbb M_y=0$. For $E\in\mathcal S$, the measure $\mathbb M_\mathrm{int}(\cdot)E:E$ vanishes if and only if $\operatorname{div}_y\bigl(\mathbb V(E+e_y\chi^{\mathbb C}_E)\bigr)=0$ in periodic distributions. The exterior law $\overline{\mathbb C}+p\overline{\mathbb V}$ has no hereditary term.
\end{enumerate}
\end{maintheorem}

Theorem~\ref{thm:memory-criterion} gives further conditions equivalent to the vanishing of $\mathbb M_\mathrm{int}(\cdot)E:E$. When this measure is nonzero, $\lambda\mapsto\Ahom(\lambda)E:E$ is strictly concave on $(0,\infty)$. For Kelvin--Voigt constituents, the relaxation rates created by homogenization lie between the extreme local ratios of the elastic to the viscous tensor (Proposition~\ref{prop:rate-range}). Remarks~\ref{rem:first-moment} and~\ref{rem:mass} express the inverse-rate moment and, for uniformly coercive viscosity, the mass of $\mathbb M_\mathrm{int}(\cdot)E:E$ through the cell correctors. The interior relaxation measure $\mathbb M_\mathrm{int}$ may give positive mass to relaxation rates outside the support of $\overline{\mathbb M}$ (Remark~\ref{rem:exterior} and Section~\ref{sec:layered}).

Sections~\ref{sec:prelim} and \ref{sec:periodic} develop the two-scale calculus for symmetric fractional strains and prove Theorem~\ref{thm:strain}; Sections~\ref{sec:elastic}, \ref{sec:dynamic} and \ref{sec:structure} prove Theorems~\ref{thm:elastic}, \ref{thm:dynamic} and \ref{thm:structure}. Section~\ref{sec:layered} treats laminates.

\section{Preliminaries and notation}\label{sec:prelim}
\subsection{Fractional strain and periodic spaces}
We use the unitary Fourier transform $\widehat u(\xi)=(2\pi)^{-N/2}\int_{\R^N}e^{-ix\cdot\xi}u(x)\,dx$, and all unqualified physical-space norms are over $\R^N$.
\begin{definition}[Fractional strain and admissible displacements]\label{def:fractional-strain}
For $u\in L^2(\R^N;\R^N)$, the Riesz fractional gradient is the tempered distribution $\grads u$ given by the Fourier multiplier
\[
 \widehat{\grads u}(\xi)=i|\xi|^{s-1}\widehat u(\xi)\otimes\xi
 \quad(\xi\ne0),\qquad \widehat{\grads u}(0)=0.
\]
Here $(a\otimes\xi)_{ij}=a_i\xi_j$. The distribution $\grads u$ lies in $L^2(\R^N;\R^{N\times N})$ if and only if $\int_{\R^N}|\xi|^{2s}|\widehat u(\xi)|^2\,d\xi<\infty$, in particular for $u\in H^s(\R^N;\R^N)$. The fractional strain is $e^su=\sym\grads u$, with $\sym M=(M+M^{\mathsf T})/2$. We equip $H^s(\R^N;\R^N)$ with the norm given by
$\|u\|_{H^s}^2=\int_{\R^N}(1+|\xi|^2)^s|\widehat u(\xi)|^2\,d\xi$.
The admissible displacement space $\Ho$ is the closure of $C_c^\infty(\Omega;\R^N)$ in this whole-space norm; we write $H^s_0(\Omega)$ although its elements are vector fields. Its elements vanish almost everywhere on $\Omega^c$. Likewise, $L^2(\Omega)$ denotes the space of square-integrable vector fields on $\Omega$.
\end{definition}

No regularity of $\Omega$ is assumed. The boundary $\partial\Omega$ is contained in $\Omega^c$ and may have positive Lebesgue measure; the exterior laws then act on it.

Plancherel's theorem gives
\[
 |\widehat{e^su}(\xi)|^2
 =\tfrac12|\xi|^{2s-2}
 \bigl(|\xi|^2|\widehat u(\xi)|^2+|\widehat u(\xi)\cdot\xi|^2\bigr).
\]
Consequently $\|\grads u\|_2\le\sqrt2\|e^su\|_2$.

\begin{lemma}[Fractional Korn--Poincar\'e inequality]\label{lem:korn-poincare}
For every $u\in\Ho$,
\[
 \|u\|_{H^s}\le C_{\Omega,s}\|e^su\|_2,\qquad
 C_{\Omega,s}^2=2+4(2\pi)^{-2s}\bigl(2|B_1||\Omega|\bigr)^{2s/N},
\]
where $B_r$ is the open ball of radius $r$ centered at $0$; $C_{\Omega,s}$ depends only on $N$, $s$ and $|\Omega|$. Moreover, $\|e^su\|_2\le\|u\|_{H^s}$.
\end{lemma}

\begin{proof}
For $u\in\Ho$, which vanishes outside $\Omega$, the Cauchy--Schwarz inequality gives $|\widehat u(\xi)|\le (2\pi)^{-N/2}|\Omega|^{1/2}\|u\|_2$. Choose $r=2\pi(2|B_1||\Omega|)^{-1/N}$, so that $(2\pi)^{-N}|\Omega||B_r|=1/2$. Since $|i|\xi|^{s-1}\widehat u(\xi)\otimes\xi|=|\xi|^s|\widehat u(\xi)|$, we have $\|\grads u\|_2^2=\int_{\R^N}|\xi|^{2s}|\widehat u|^2\,d\xi$. Splitting the frequency integral at $r$, we get
\[
\begin{aligned}
 \|u\|_2^2&=\int_{B_r}|\widehat u|^2\,d\xi+\int_{\R^N\setminus B_r}|\widehat u|^2\,d\xi
 \le(2\pi)^{-N}|\Omega||B_r|\,\|u\|_2^2+r^{-2s}\int_{\R^N}|\xi|^{2s}|\widehat u|^2\,d\xi\\
 &=\tfrac12\|u\|_2^2+r^{-2s}\|\grads u\|_2^2 .
\end{aligned}
\]
Since $(1+|\xi|^2)^s\le1+|\xi|^{2s}$ for $s\le1$, we obtain $\|u\|_{H^s}^2\le\|u\|_2^2+\|\grads u\|_2^2\le(2r^{-2s}+1)\|\grads u\|_2^2\le2(2r^{-2s}+1)\|e^su\|_2^2=C_{\Omega,s}^2\|e^su\|_2^2$. The second bound follows from $|\widehat{e^su}(\xi)|\le|\xi|^s|\widehat u(\xi)|$.
\end{proof}

\begin{remark}[The classical order]\label{rem:s-one}
The case $s=1$ is included. Then $\grads=\nabla$, $e^s$ is the classical symmetrized gradient and $\Ho=H^1_0(\Omega;\R^N)$. Since $u$ vanishes on $\Omega^c$ and $\nabla u=0$ almost everywhere on the set where $u=0$, $\nabla u=0$ almost everywhere on $\Omega^c$, so every exterior integral below vanishes.
\end{remark}

For a finite-dimensional space $Z$, $C_\#(Y;Z)$ is the space of continuous $Y$-periodic functions on $\R^N$ with values in $Z$, normed by the supremum over $Y$; $C^\infty_\#(Y;Z)$ consists of its smooth elements, and $L^p_\#(Y;Z)$ of the $Y$-periodic functions whose restriction to $Y$ lies in $L^p(Y;Z)$. Identify $Y$ with the flat torus and write $\widehat w(q)=\int_Y w(y)e^{-iq\cdot y}\,dy$ for $q\in2\pi\mathbb Z^N$.
\begin{definition}[Mean-zero periodic spaces and periodic strain]\label{def:periodic-strain}
For $t\ge0$, let $H^t_\#(Y;\R^N)$ be the space of periodic distributions $w$ with values in $\R^N$ such that $\|w\|_{H^t_\#}^2=\sum_{q}(1+|q|^2)^t|\widehat w(q)|^2<\infty$. For $t>0$, the space $\dot H^t_\#(Y;\R^N)$ consists of the $w\in H^t_\#(Y;\R^N)$ with $\widehat w(0)=0$. We equip it with the norm
\[
 \|w\|_{\dot H^t_\#}^2=\sum_{q\ne0}|q|^{2t}|\widehat w(q)|^2.
\]
Since $|q|\ge2\pi$ when $q\ne0$, this norm is equivalent to the norm of $H^t_\#(Y;\R^N)$ on the mean-zero space. Define $\gradys$ on $H^s_\#(Y;\R^N)$ by the multiplier $i q|q|^{s-1}$ on each component and by zero on the constant mode; it maps $H^s_\#(Y;\R^N)$ into $L^2_\#(Y;\R^{N\times N})$. Its symmetrization $e_y^s$ has Fourier coefficients
\[
 \widehat{e_y^s w}(q)=i|q|^{s-1}\sym(\widehat w(q)\otimes q)\qquad(q\ne0),
\]
and its constant Fourier mode is zero. The same definitions apply to fields with values in $\CC^N$.
\end{definition}

\subsection{Two-scale convergence}\label{sec:two-scale}
We use two-scale convergence \cite{Allaire,LNW,Nguetseng} on the whole space $\R^N$, since the fractional strain of an admissible displacement can be nonzero outside $\Omega$. We recall the definitions and the compactness theorem. The properties of tests, of products and of strong convergence on measurable subsets below are known on bounded open sets \cite[Theorem~1.8]{Allaire}, \cite[Theorems~4, 9, 10, 17 and~18, Proposition~13]{LNW}; we prove them on $\R^N$, with periodic coefficients $b(x/\eps)$ and complex fields, in the form used below.

We call the elements $T$ of $L^2(\R^N;C_\#(Y;\mathcal S))$ \emph{tests}, and write $T^\eps(x)=T(x,x/\eps)$. The elements of $C_c^\infty(\R^N;C^\infty_\#(Y;\mathcal S))$ are the \emph{smooth tests}; they are dense in $L^2(\R^N;C_\#(Y;\mathcal S))$, because finite Fourier sums in $y$ with amplitudes in $C_c$ are dense there (proof of Lemma~\ref{lem:admissible}) and $C_c^\infty$ is dense in $L^2$. We write $\langle\beta\rangle=\int_Y\beta\,dy$ for $\beta\in L^1_\#(Y)$, and $\langle F\rangle(x)=\int_YF(x,y)\,dy$ for $F\in L^2(\R^N\times Y;\mathcal S)$. The next identity expresses the weak-$*$ convergence of $\beta(\cdot/\eps)$ to its mean in $L^\infty(\R^N)$. For $a\in L^1(\R^N)$ and $\beta\in L^\infty_\#(Y)$,
\begin{equation}\label{eq:periodic-averaging}
 \lim_{\eps\to0}\int_{\R^N}a(x)\beta(x/\eps)\,dx
 =\langle\beta\rangle\int_{\R^N}a\,dx .
\end{equation}
For $a\in C_c(\R^N)$ and $0<\eps\le1$, cover the support of $a$ by the cells $\eps(k+Y)$, $k\in\mathbb Z^N$, that meet it; there are at most $C\eps^{-N}$ of them. On each such cell,
\[
 \Bigl|\int_{\eps(k+Y)}a(x)\beta(x/\eps)\,dx-\eps^Na(\eps k)\langle\beta\rangle\Bigr|
 \le \eps^N\|\beta\|_\infty\,\varpi_a(\sqrt N\eps),
\]
where $\varpi_a$ is the modulus of continuity of $a$. Summing over $k$ bounds the error by $C\|\beta\|_\infty\varpi_a(\sqrt N\eps)\to0$, and $\sum_k\eps^Na(\eps k)$ is a Riemann sum converging to $\int a$. For $a\in L^1(\R^N)$ and $\tilde a\in C_c(\R^N)$, both sides of \eqref{eq:periodic-averaging} change by at most $\|\beta\|_\infty\|a-\tilde a\|_{L^1}$ when $a$ is replaced by $\tilde a$, and density concludes.

\begin{lemma}[Admissible tests]\label{lem:admissible}
Let $T,U\in L^2(\R^N;C_\#(Y;\mathcal S))$. For every $\eps>0$, the function $T^\eps$ is measurable and
\begin{equation}\label{eq:test-bound}
 \|T^\eps\|_{L^2(\R^N)}\le\|T\|_{L^2(\R^N;C_\#(Y))}.
\end{equation}
Moreover, for every $b\in L^\infty_\#(Y;L(\mathcal S+i\mathcal S))$,
\begin{equation}\label{eq:test-norm}
 \lim_{\eps\to0}\int_{\R^N}b(x/\eps)T^\eps:U^\eps\,dx=\int_{\R^N}\int_Y b(y)T(x,y):U(x,y)\,dy\,dx .
\end{equation}
\end{lemma}

\begin{proof}
\emph{Measurability and \eqref{eq:test-bound}.} As in \cite[Theorem~1]{LNW}, there is a null set $E\subset\R^N$ such that $T(x,\cdot)$ is continuous for $x\notin E$ and $T(\cdot,y)$ is measurable for every $y$. Such a Carath\'eodory function composed with the measurable map $x\mapsto(x,x/\eps)$ is measurable. Moreover, $|T^\eps(x)|\le\sup_{y\in Y}|T(x,y)|$ for $x\notin E$; squaring and integrating proves \eqref{eq:test-bound}.

\emph{Finite Fourier sums.} Let $T=\sum_{q\in K}a_q(x)e^{iq\cdot y}$ and $U=\sum_{r\in K}c_r(x)e^{ir\cdot y}$, where $K\subset2\pi\mathbb Z^N$ is finite and $a_q,c_r\in C_c(\R^N;\mathcal S+i\mathcal S)$ are chosen so that $T$ and $U$ are real-valued. Writing $b_{ijkl}$ for the entries of $b$, so that $b T:U=\sum b_{ijkl}T_{kl}U_{ij}$, we have
\[
 b(x/\eps)T^\eps:U^\eps=\sum_{q,r\in K}\sum_{i,j,k,l}(a_q)_{kl}(c_r)_{ij}(x)\,\beta^{ijkl}_{q,r}(x/\eps),
 \qquad \beta^{ijkl}_{q,r}(y)=b_{ijkl}(y)e^{i(q+r)\cdot y}.
\]
Each amplitude lies in $L^1(\R^N)$, and each $\beta^{ijkl}_{q,r}$ lies in $L^\infty_\#(Y)$. Applying \eqref{eq:periodic-averaging} to real and imaginary parts yields the right-hand side of \eqref{eq:test-norm}.

\emph{Density.} Such sums are dense in $L^2(\R^N;C_\#(Y;\mathcal S))$: the Fej\'er means of $T(x,\cdot)$ converge uniformly for almost every $x$ and are bounded by $\sup_y|T(x,y)|$, so they converge in $L^2(\R^N;C_\#(Y))$ by dominated convergence, and $C_c$ amplitudes are dense in $L^2$. For tests $T,U,S,V$, the bound \eqref{eq:test-bound} implies, uniformly in $\eps$,
\[
 \Bigl|\int\bigl(b(x/\eps)T^\eps:U^\eps-b(x/\eps)S^\eps:V^\eps\bigr)dx\Bigr|
 \le\|b\|_\infty\bigl(\|T-S\|\,\|U\|+\|S\|\,\|U-V\|\bigr),
\]
with norms in $L^2(\R^N;C_\#(Y))$. The same bound holds for the right-hand side of \eqref{eq:test-norm}, since $\|\cdot\|_{L^2(\R^N\times Y)}\le\|\cdot\|_{L^2(\R^N;C_\#(Y))}$. Approximation of $T$ and $U$ by finite Fourier sums proves \eqref{eq:test-norm}.
\end{proof}

\begin{definition}[Weak and strong two-scale convergence]\label{def:two-scale}
A family $(F_\eps)_{\eps>0}$ in $L^2(\R^N;\mathcal S)$ converges weakly two-scale to $F\in L^2(\R^N\times Y;\mathcal S)$, written $F_\eps\twoweak F$, if
\begin{equation}\label{eq:weak-two-scale}
 \lim_{\eps\to0}\int_{\R^N} F_\eps:T^\eps\,dx
 =\int_{\R^N}\int_Y F:T\,dy\,dx
 \qquad\forall\,T\in L^2(\R^N;C_\#(Y;\mathcal S)).
\end{equation}
It converges strongly two-scale, written $F_\eps\twostrong F$, if moreover $\|F_\eps\|_{L^2(\R^N)}\to\|F\|_{L^2(\R^N\times Y)}$. The same definitions apply to vector fields and to full matrices with their Euclidean inner products.
\end{definition}

\begin{proposition}[Elementary properties]\label{prop:two-scale-basic}
Let $(F_\eps)_{\eps>0}$ be a family in $L^2(\R^N;\mathcal S)$.
\begin{enumerate}
\item If $F_\eps\twoweak F$, then $F_\eps\rightharpoonup\langle F\rangle$ weakly in $L^2(\R^N;\mathcal S)$, $\limsup_{\eps\to0}\|F_\eps\|_2<\infty$, and $\|F\|_{L^2(\R^N\times Y)}\le\liminf_{\eps\to0}\|F_\eps\|_2$.
\item Let $F\in L^2(\R^N\times Y;\mathcal S)$. If $\limsup_{\eps\to0}\|F_\eps\|_2<\infty$ and \eqref{eq:weak-two-scale} holds for every smooth test $T$, then $F_\eps\twoweak F$.
\item If $D\subset\R^N$ is measurable and $F_\eps\to F_D$ strongly in $L^2(D;\mathcal S)$, then $\lim_{\eps\to0}\int_DF_\eps:T^\eps\,dx=\int_D\int_YF_D:T\,dy\,dx$ for every test $T$.
\end{enumerate}
\end{proposition}

\begin{proof}
\emph{(1)} For $\varphi\in L^2(\R^N;\mathcal S)$, the function $T(x,y)=\varphi(x)$ is a test with $T^\eps=\varphi$, so
\[
 \lim_{\eps\to0}\int_{\R^N}F_\eps:\varphi\,dx=\int_{\R^N}\int_YF:\varphi\,dy\,dx=\int_{\R^N}\langle F\rangle:\varphi\,dx,
\]
that is, $F_\eps\rightharpoonup\langle F\rangle$ weakly in $L^2(\R^N;\mathcal S)$. If $\limsup_{\eps\to0}\|F_\eps\|_2=\infty$, there is a sequence $\eps_n\to0$ with $\|F_{\eps_n}\|_2\to\infty$; this contradicts the uniform boundedness principle, since $(F_{\eps_n})_n$ converges weakly. For the lower bound, let $T$ be a test. By \eqref{eq:test-norm} with $b$ the identity and $U=T$, $\|T^\eps\|_2\to\|T\|_{L^2(\R^N\times Y)}$; hence, by the Cauchy--Schwarz inequality,
\[
 \int_{\R^N}\int_YF:T\,dy\,dx=\lim_{\eps\to0}\int_{\R^N}F_\eps:T^\eps\,dx
 \le\Bigl(\liminf_{\eps\to0}\|F_\eps\|_2\Bigr)\|T\|_{L^2(\R^N\times Y)}.
\]
The tests are dense in $L^2(\R^N\times Y;\mathcal S)$. Taking tests $T_k\to F$ in this space gives $\|F\|^2_{L^2(\R^N\times Y)}\le\bigl(\liminf_{\eps\to0}\|F_\eps\|_2\bigr)\|F\|_{L^2(\R^N\times Y)}$.

\emph{(2)} Let $M=\limsup_{\eps\to0}\|F_\eps\|_2$, let $T$ be a test and $S$ a smooth test. Since $|Y|=1$, we have $\|\cdot\|_{L^2(\R^N\times Y)}\le\|\cdot\|_{L^2(\R^N;C_\#(Y))}$, and \eqref{eq:test-bound} applied to $T-S$ gives
\[
\begin{aligned}
 \Bigl|\int_{\R^N}F_\eps:T^\eps\,dx-\int_{\R^N}\int_YF:T\,dy\,dx\Bigr|
 &\le\bigl(\|F_\eps\|_2+\|F\|_{L^2(\R^N\times Y)}\bigr)\|T-S\|_{L^2(\R^N;C_\#(Y))}\\
 &\quad+\Bigl|\int_{\R^N}F_\eps:S^\eps\,dx-\int_{\R^N}\int_YF:S\,dy\,dx\Bigr|.
\end{aligned}
\]
The last term tends to zero by assumption, so the $\limsup$ of the left-hand side is at most $(M+\|F\|_{L^2(\R^N\times Y)})\|T-S\|_{L^2(\R^N;C_\#(Y))}$. Smooth tests are dense, so this bound can be made arbitrarily small.

\emph{(3)} Extend $F_D$ by zero outside $D$. For a test $T$,
\[
\begin{aligned}
 \int_DF_\eps:T^\eps\,dx-\int_D\int_YF_D:T\,dy\,dx
 &=\int_D(F_\eps-F_D):T^\eps\,dx\\
 &\quad+\Bigl(\int_{\R^N}T^\eps:\mathbf 1_DF_D\,dx-\int_{\R^N}\int_YT:\mathbf 1_DF_D\,dy\,dx\Bigr).
\end{aligned}
\]
By \eqref{eq:test-bound}, the first term is bounded by $\|F_\eps-F_D\|_{L^2(D)}\|T\|_{L^2(\R^N;C_\#(Y))}\to0$. The second term tends to zero by \eqref{eq:test-norm} with $b$ the identity and the $y$-independent second test $\mathbf 1_DF_D$.
\end{proof}

Definition~\ref{def:two-scale} uses the full class of tests $L^2(\R^N;C_\#(Y;\mathcal S))$ because, by \cite[Example~11]{LNW}, convergence against smooth tests alone does not control the $L^2$ norm; Proposition~\ref{prop:two-scale-basic}(2) recovers the full class under an $L^2$ bound. Part (3) of Proposition~\ref{prop:two-scale-basic} is used with sets $D\subset\Omega^c$. The next theorem is \cite[Theorem~14]{LNW}, stated there on bounded open sets. Its proof applies on $\R^N$: the bound \eqref{eq:test-bound} and the limit \eqref{eq:test-norm}, with $b$ the identity, replace \cite[Theorem~4]{LNW}, and $L^2(\R^N;C_\#(Y;\mathcal S))$ is separable, since $C_\#(Y;\mathcal S)$ is.

\begin{theorem}[Two-scale compactness]\label{thm:two-scale-compactness}
Let $(F_\eps)_{\eps>0}$ be a family in $L^2(\R^N;\mathcal S)$ that is bounded for small $\eps$, that is, $\limsup_{\eps\to0}\|F_\eps\|_{L^2(\R^N)}<\infty$. Every sequence $(\eps_n)_{n\in\mathbb N}$ tending to zero has a subsequence $(\eps_{n_k})_{k\in\mathbb N}$ for which there is $F\in L^2(\R^N\times Y;\mathcal S)$ with $F_{\eps_{n_k}}\twoweak F$.
\end{theorem}

If $F_\eps\twostrong F$, then for every test $T$, expanding the square and using \eqref{eq:test-norm} and \eqref{eq:weak-two-scale} gives
\begin{equation}\label{eq:approximation}
 \lim_{\eps\to0}\|F_\eps-T^\eps\|_{L^2(\R^N)}^2
 =\|F-T\|_{L^2(\R^N\times Y)}^2 .
\end{equation}
Thus tests approximating $F$ in $L^2(\R^N\times Y;\mathcal S)$ also approximate $F_\eps$ after evaluation at $y=x/\eps$: if $T_k\to F$ in this space, then $\lim_{k\to\infty}\lim_{\eps\to0}\|F_\eps-T_k^\eps\|_{L^2(\R^N)}=0$.

Section~\ref{sec:dynamic} applies the next lemma to complex fields, for which we use the definitions above on real and imaginary parts. Recall that $\CC$ denotes the complex numbers; $\Sc=\mathcal S+i\mathcal S$, $L(\Sc)$ is the space of linear maps on $\Sc$, and the colon denotes the bilinear extension of the Frobenius product. The Hermitian product is $F:\overline G$.
\begin{lemma}[Products of two-scale limits]\label{lem:products}
Let $(\Phi_\eps)_{\eps>0}$ and $(G_\eps)_{\eps>0}$ be families in $L^2(\R^N;\Sc)$ with $\Phi_\eps\twostrong\Phi$ and $G_\eps\twoweak G$.
\begin{enumerate}
\item $\int_{\R^N}\Phi_\eps:G_\eps\,dx\to\int_{\R^N}\int_Y\Phi:G\,dy\,dx$.
\item If $a\in L^\infty_\#(Y;L(\Sc))$, then $a(x/\eps)\Phi_\eps\twostrong a\Phi$.
\end{enumerate}
\end{lemma}

\begin{proof}
\emph{(1)} By Proposition~\ref{prop:two-scale-basic}(1), $M=\limsup_{\eps\to0}\|G_\eps\|_2$ is finite. For a test $T$, write $\Phi_\eps=(\Phi_\eps-T^\eps)+T^\eps$ and $\Phi=(\Phi-T)+T$. The Cauchy--Schwarz inequality gives
\[
\begin{aligned}
 \Bigl|\int_{\R^N}\Phi_\eps:G_\eps\,dx-\int_{\R^N}\int_Y\Phi:G\,dy\,dx\Bigr|
 &\le\|\Phi_\eps-T^\eps\|_2\|G_\eps\|_2+\Bigl|\int_{\R^N}T^\eps:G_\eps\,dx-\int_{\R^N}\int_YT:G\,dy\,dx\Bigr|\\
 &\quad+\|\Phi-T\|_{L^2(\R^N\times Y)}\|G\|_{L^2(\R^N\times Y)}.
\end{aligned}
\]
By \eqref{eq:approximation} and \eqref{eq:weak-two-scale}, applied to real and imaginary parts,
\[
 \limsup_{\eps\to0}\Bigl|\int_{\R^N}\Phi_\eps:G_\eps\,dx-\int_{\R^N}\int_Y\Phi:G\,dy\,dx\Bigr|
 \le\bigl(M+\|G\|_{L^2(\R^N\times Y)}\bigr)\|\Phi-T\|_{L^2(\R^N\times Y)}.
\]
The tests are dense in $L^2(\R^N\times Y;\Sc)$, so the right-hand side can be made arbitrarily small.

\emph{(2)} Let $a^*$ be the adjoint of $a$ for the Hermitian product, so that $|aT|^2=(a^*aT):\overline T$, and $a^{\mathsf T}$ its transpose for the bilinear product. All norms without index are in $L^2(\R^N\times Y)$.

We first treat oscillating tests multiplied by the weight. Let $T$ be a test; in general $aT$ is not a test. For every test $U$, \eqref{eq:test-norm} with $b=a$ and with $b=a^*a$, applied to real and imaginary parts, gives
\[
 \int_{\R^N}a(x/\eps)T^\eps:U^\eps\,dx\to\int_{\R^N}\int_YaT:U\,dy\,dx,
\]
\[
 \|a(x/\eps)T^\eps\|_2^2=\int_{\R^N}(a^*a)(x/\eps)T^\eps:\overline{T^\eps}\,dx\to\|aT\|^2 .
\]
Hence $a(x/\eps)T^\eps\twostrong aT$. The same holds with $a^{\mathsf T}$ in place of $a$.

We next identify the weak two-scale limit. For a test $U$, part (1) applied to $\Phi_\eps$ and to $a^{\mathsf T}(x/\eps)U^\eps\twoweak a^{\mathsf T}U$ gives
\[
 \int_{\R^N}a(x/\eps)\Phi_\eps:U^\eps\,dx=\int_{\R^N}\Phi_\eps:a^{\mathsf T}(x/\eps)U^\eps\,dx
 \to\int_{\R^N}\int_Y\Phi:a^{\mathsf T}U\,dy\,dx=\int_{\R^N}\int_Ya\Phi:U\,dy\,dx .
\]
Thus $a(x/\eps)\Phi_\eps\twoweak a\Phi$.

It remains to prove convergence of the norms. For a test $T$, the triangle inequality gives
\[
 \bigl|\|a(x/\eps)\Phi_\eps\|_2-\|a\Phi\|\bigr|
 \le\|a\|_\infty\|\Phi_\eps-T^\eps\|_2+\bigl|\|a(x/\eps)T^\eps\|_2-\|aT\|\bigr|+\|a\|_\infty\|T-\Phi\| .
\]
By \eqref{eq:approximation} and the convergence of $\|a(x/\eps)T^\eps\|_2$ proved above, the $\limsup$ of the right-hand side is at most $2\|a\|_\infty\|\Phi-T\|$. Density of the tests gives $\|a(x/\eps)\Phi_\eps\|_2\to\|a\Phi\|$, hence $a(x/\eps)\Phi_\eps\twostrong a\Phi$.
\end{proof}

By part (1), strong two-scale convergence is preserved under sums, since the cross terms of the squared norms converge.

\section{Two-scale calculus for symmetric fractional strains}\label{sec:periodic}

\subsection{Periodic Korn inequality and compatible strains}
For $a\in\CC^N$ and $q\in\R^N$, the squared Frobenius norm of $\sym(a\otimes q)$ is $\tfrac12(|a|^2|q|^2+|a\cdot q|^2)$, and Parseval's identity gives, for every $w\in\dot H^s_\#(Y;\CC^N)$,
\begin{equation}\label{eq:periodic-korn}
 \tfrac12\|w\|_{\dot H^s_\#}^2
 \le \|e_y^s w\|_{L^2(Y)}^2
 =\tfrac12\sum_{q\ne0}|q|^{2s-2}
        (|q|^2|\widehat w(q)|^2+|q\cdot\widehat w(q)|^2)
 \le\|w\|_{\dot H^s_\#}^2.
\end{equation}
The same argument at $s=1$ proves periodic Korn coercivity for $e_y$.

The multiplier $|q|^{s-1}$ for $q\ne0$ defines an isometric isomorphism in the homogeneous norms,
\begin{equation}\label{eq:periodic-iso}
 \eta=(-\Delta_y)^{(s-1)/2}w,\qquad
 \dot H^s_\#(Y;\R^N)\longrightarrow\dot H^1_\#(Y;\R^N).
\end{equation}
The isometry follows from
$\sum_{q\ne0}|q|^2|\widehat\eta(q)|^2=\|w\|_{\dot H^s_\#}^2$; the inverse is the multiplier $|q|^{1-s}$, and comparing the symbols gives $\gradys w=\nabla_y\eta$, hence $e_y^s w=e_y\eta$.
\begin{definition}[Compatible strains and equilibrated stresses]\label{def:compatible}
The space of compatible periodic strain fluctuations is
\[
 \mathcal E_\#=e_y^s\dot H^s_\#(Y;\R^N)=e_y\dot H^1_\#(Y;\R^N)
 \subset L^2(Y;\mathcal S)
\]
and is independent of $s$ by the preceding isomorphism. A stress $T\in L^2(Y;\mathcal S)$, extended periodically, is equilibrated when $\operatorname{div}_yT=0$ in periodic distributions, with divergence taken row by row. If $F=e_y^sw$ with $w\in\dot H^s_\#(Y;\R^N)$, we call $w$ a potential of $F$.
\end{definition}
The space $\mathcal E_\#$ is closed, since a Cauchy sequence of strains corresponds to a Cauchy sequence of potentials by \eqref{eq:periodic-korn}. Its elements have mean zero, and each has a unique potential, bounded in $\dot H^s_\#$ by $\sqrt2$ times its norm in $L^2(Y)$, by \eqref{eq:periodic-korn}. The isomorphism \eqref{eq:periodic-iso}, the strain map and this inverse act on fields depending on $x$, for almost every $x$; in particular, $\|w\|_{L^2(\Omega;\dot H^s_\#)}=\|\eta\|_{L^2(\Omega;\dot H^1_\#)}$.

\begin{proposition}\label{prop:periodic-strains}
For a nonzero frequency $q\in2\pi\mathbb Z^N$, let $P_q$ be the orthogonal projection onto $q^\perp$. A symmetric periodic $L^2$ field $F$ belongs to $\mathcal E_\#$ if and only if $\widehat F(0)=0$ and $P_q\widehat F(q)P_q=0$ for every $q\ne0$. The orthogonal complement of $\mathcal E_\#$ in $L^2(Y;\mathcal S)$ consists of the equilibrated stresses.
\end{proposition}

\begin{proof}
For $q\ne0$ put $n=q/|q|$, so that $P_q=I-n\otimes n$.

Necessity follows from the Fourier symbol: $P_q\sym(a\otimes n)P_q=0$, since $P_qn=0$. Conversely, if $B=B^{\mathsf T}$ and $P_q B P_q=0$, then in the decomposition along $n$ and $n^\perp$ one has
\[
 B=\sym\bigl((2Bn-(n\cdot Bn)n)\otimes n\bigr).
\]
Taking $B=\widehat F(q)$, the potential is therefore given by
\[
 \widehat w(q)=\frac{2\widehat F(q)n-(n\cdot\widehat F(q)n)n}{i|q|^s},
 \qquad \widehat w(0)=0.
\]
The coefficients have conjugate symmetry for real $F$ and satisfy
$\sum_{q\ne0}|q|^{2s}|\widehat w(q)|^2\le 2\|F\|_{L^2(Y)}^2$, since, by the decomposition above, $|B|^2=2|Bn|^2-|n\cdot Bn|^2$ and hence $|2Bn-(n\cdot Bn)n|^2=4|Bn|^2-3|n\cdot Bn|^2\le2|B|^2$. Hence the reconstruction belongs to $\dot H^s_\#$ and satisfies $e_y^s w=F$.

A symmetric stress $T\in L^2(Y;\mathcal S)$ lies in $\mathcal E_\#^\perp$ exactly when $\operatorname{div}_yT=0$ in periodic distributions: for smooth periodic $\varphi$,
\[
 \int_Y T:e_y\varphi\,dy=\int_Y T:\nabla_y\varphi\,dy
 =-\langle \operatorname{div}_yT,\varphi\rangle.
\]
Density extends the pairing to periodic $H^1$ fields. Equivalently, $\widehat T(q)q=0$ for every nonzero mode, with the constant stress unrestricted.
\end{proof}

At $s=1$, Proposition~\ref{prop:periodic-strains} is the classical Fourier characterization of compatible strain fields and equilibrated stresses \cite[Section~12.1 and (9.29)]{Milton}: the identity $B=\sym\bigl((2Bn-(n\cdot Bn)n)\otimes n\bigr)$ used in the proof states that $\Gamma_1(n)B=B$ for the projection $\Gamma_1(n)$ of \cite[(9.29)]{Milton}. For every $s$, the proposition is the periodic counterpart of the compatibility conditions of \cite{Silhavy}.

\subsection{Two-scale compactness of fractional strains}
The exterior part of the two-scale limit is identified by a localization estimate for the fractional gradient on $\Omega^c$. It requires no regularity of $\Omega$ and also covers $\partial\Omega$, whatever its measure. For $x\in\R^N$ and $r>0$, $B(x,r)$ denotes the open ball of radius $r$ centered at $x$, so that $B_r=B(0,r)$, and $|\mathbb S^{N-1}|$ the area of the unit sphere.

We first record the integral kernel of $\grads$ away from the support. For $0<s<1$, $\grads=\nabla(-\Delta)^{-(1-s)/2}$, and $(-\Delta)^{-(1-s)/2}$ is the Riesz potential with kernel $c_{N,1-s}|x-z|^{1-s-N}$, where $c_{N,\alpha}=\Gamma\bigl(\tfrac{N-\alpha}{2}\bigr)\big/\bigl(\pi^{N/2}2^{\alpha}\Gamma\bigl(\tfrac{\alpha}{2}\bigr)\bigr)$ for $0<\alpha<N$ \cite[Chapter~V, Section~1.1, (3), (4) and Lemma~1]{Stein}. Differentiation under the integral gives, for $\varphi\in C_c^\infty(\Omega;\R^N)$ and $x\notin\operatorname{supp}\varphi$,
\begin{equation}\label{eq:exterior-kernel}
 \grads\varphi(x)=(1-s-N)\,c_{N,1-s}\int_\Omega\varphi(z)\otimes\frac{x-z}{|x-z|^{N+s+1}}\,dz,
 \qquad
 |\grads\varphi(x)|\le C_{N,s}\int_\Omega\frac{|\varphi(z)|}{|x-z|^{N+s}}\,dz,
\end{equation}
with $C_{N,s}=(N+s-1)c_{N,1-s}$. If $X\subset\R^N$ is measurable with $\operatorname{dist}(X,\Omega)\ge\delta>0$, then $|x-z|\ge\delta$ for $x\in X$ and $z\in\Omega$, and Young's inequality, with
\[
 \int_{\{|w|\ge\delta\}}|w|^{-N-s}\,dw=\frac{|\mathbb S^{N-1}|}{s}\,\delta^{-s},
\]
gives
\begin{equation}\label{eq:exterior-bound}
 \|\grads\varphi\|_{L^2(X)}\le\frac{C_{N,s}|\mathbb S^{N-1}|}{s}\,\delta^{-s}\,\|\varphi\|_2 .
\end{equation}
Both sides of \eqref{eq:exterior-bound} are continuous on $\Ho$ for the norm of $H^s$, so \eqref{eq:exterior-bound} holds for every $\varphi\in\Ho$.

\begin{lemma}[Exterior localization]\label{lem:exterior}
Let $0<s<1$. There are measurable sets $\Sigma_m\subset\Omega^c$, $m\in\mathbb N$, with $|\Omega^c\setminus \Sigma_m|\le1/m$, such that, for every $m\in\mathbb N$ and every $\theta>0$, there is a constant $C_{m,\theta}$, depending also on $\Omega$, $N$ and $s$, with
\begin{equation}\label{eq:ext-local}
 \|\grads z\|_{L^2(\Sigma_m)}\le\theta\,\|\grads z\|_2+C_{m,\theta}\,\|z\|_2
 \qquad\forall\,z\in\Ho .
\end{equation}
In particular, if $v_\eps\rightharpoonup v$ in $\Ho$ and $v_\eps\to v$ in $L^2(\R^N;\R^N)$, then $\grads v_\eps\to\grads v$ in $L^2(\Sigma_m)$ for every $m\in\mathbb N$.
\end{lemma}

\begin{proof}
Let $K_0=\{x\in\Omega^c:\operatorname{dist}(x,\Omega)\le1\}$, a compact set. By \eqref{eq:exterior-bound} with $\delta=1$, $\|\grads z\|_{L^2(\Omega^c\setminus K_0)}\le C_{N,s}|\mathbb S^{N-1}|s^{-1}\|z\|_2$ for every $z\in\Ho$. Fix $m$. It is enough to find a compact set $K_m\subset K_0$ with $|K_0\setminus K_m|\le1/m$ on which \eqref{eq:ext-local} holds, and to put $\Sigma_m=(\Omega^c\setminus K_0)\cup K_m$. In the rest of the proof, $C$ denotes a constant that depends only on $N$ and $s$ and may change from line to line.

We first select points at which $\Omega^c$ has density at least $\frac12$ at all small scales. For $x\in K_0$ and $k\in\mathbb N$, let $\kappa_k(x)$ be the infimum of $|\Omega^c\cap B(x,r)|/|B(x,r)|$ over $0<r\le1/k$. This quotient is continuous in $(x,r)$, so the infimum may be taken over rational $r$, and $\kappa_k$ is measurable. By Lebesgue's density theorem, $\kappa_k\to1$ almost everywhere on $K_0$. Egorov's theorem and the inner regularity of Lebesgue measure give a compact set $K\subset K_0$, with $|K_0\setminus K|\le1/(2m)$, and a number $r_0\in(0,1]$ such that
\begin{equation}\label{eq:ext-density}
 |\Omega^c\cap B(x,r)|\ge\tfrac12|B(x,r)|
 \qquad\forall\,x\in K,\ 0<r\le r_0 .
\end{equation}
If $K=\emptyset$, we take $K_m=\emptyset$. Otherwise, put $d_K(t)=\operatorname{dist}(t,K)$, which is positive for $t\in\Omega$, and
\[
 I_r(x)=\int_{\Omega\cap B(x,r)}\frac{d_K(t)^s}{|x-t|^{N+s}}\,dt
 \qquad(x\in K,\ 0<r\le r_0).
\]
The integrand is nonnegative and measurable in $(x,t)$, so $I_r$ is measurable. Since $|x-t|\ge d_K(t)$ for $x\in K$, Tonelli's theorem gives
\[
 \int_KI_{r_0}(x)\,dx
 \le\int_\Omega d_K(t)^s\int_{\{|x-t|\ge d_K(t)\}}\frac{dx}{|x-t|^{N+s}}\,dt
 =\frac{|\mathbb S^{N-1}|}{s}\,|\Omega| .
\]
Hence $I_{r_0}(x)<\infty$ for almost every $x\in K$, and then $I_r(x)\to0$ as $r\downarrow0$, by dominated convergence, since $x\notin\Omega$. The map $r\mapsto I_r(x)$ is nondecreasing, so Egorov's theorem, applied to $(I_{r_0/k})_{k\in\mathbb N}$, yields a compact set $K_m\subset K$, with $|K\setminus K_m|\le1/(2m)$, such that
\[
 \varpi_m(r):=\sup_{x\in K_m}I_r(x)\longrightarrow0
 \qquad\text{as }r\downarrow0 .
\]

We next prove a Hardy-type bound. Let $z\in C_c^\infty(\Omega;\R^N)$, and let $t\in\Omega$ with $d=d_K(t)\le r_0$. Choose $x_0\in K$ with $|t-x_0|=d$. Every $x\in\Omega^c\cap B(x_0,d)$ satisfies $|x-t|<2d$, so \eqref{eq:ext-density} gives
\[
 \int_{\Omega^c}\frac{dx}{|x-t|^{N+2s}}
 \ge\frac{|\Omega^c\cap B(x_0,d)|}{(2d)^{N+2s}}
 \ge\frac{|B_1|\,d^N}{2(2d)^{N+2s}}
 =\frac{|B_1|}{2^{N+2s+1}}\,d^{-2s}.
\]
Since $z=0$ on $\Omega^c$, we obtain, with the Gagliardo seminorm $[z]^2=\int_{\R^N}\int_{\R^N}|z(t)-z(x)|^2|t-x|^{-N-2s}\,dx\,dt$,
\begin{equation}\label{eq:ext-hardy}
 \int_{\{t\in\Omega:\,d_K(t)\le r_0\}}\frac{|z(t)|^2}{d_K(t)^{2s}}\,dt
 \le\frac{2^{N+2s+1}}{|B_1|}\int_\Omega\int_{\Omega^c}\frac{|z(t)-z(x)|^2}{|t-x|^{N+2s}}\,dx\,dt
 \le C\,[z]^2\le C\,\|\grads z\|_2^2 .
\end{equation}
The last inequality holds because $[z]^2$ is a constant multiple, depending only on $N$ and $s$, of $\int_{\R^N}|\xi|^{2s}|\widehat z(\xi)|^2\,d\xi=\|\grads z\|_2^2$ \cite[Proposition~3.4]{DiNezzaPalatucciValdinoci}, applied to each component. Inequality \eqref{eq:ext-hardy} is a localized fractional Hardy inequality; Hardy-type inequalities with the whole-space seminorm, for exponents $q>p$, are proved in \cite[Theorem~1.6]{EdmundsHurriSyrjanenVahakangas}, and the whole-space seminorm is essential, since with the seminorm on $\Omega\times\Omega$ such inequalities fail on Lipschitz domains when $s\le1/2$ \cite[Theorem~1.1 and Section~2]{Dyda}.

We now estimate $\grads z$ on $K_m$. Let $z\in C_c^\infty(\Omega;\R^N)$, $x\in K_m$ and $0<r\le r_0$. Since $x\notin\operatorname{supp}z$, \eqref{eq:exterior-kernel} gives
\[
 |\grads z(x)|
 \le C_{N,s}\int_{\Omega\cap B(x,r)}\frac{|z(t)|}{|x-t|^{N+s}}\,dt
 +C_{N,s}\int_{\Omega\setminus B(x,r)}\frac{|z(t)|}{|x-t|^{N+s}}\,dt .
\]
As in the derivation of \eqref{eq:exterior-bound}, Young's inequality bounds the norm in $L^2(K_m)$ of the second term by $Cr^{-s}\|z\|_2$. For the first one, the Cauchy--Schwarz inequality yields
\[
 \int_{\Omega\cap B(x,r)}\frac{|z(t)|}{|x-t|^{N+s}}\,dt
 \le\Bigl(\int_{\Omega\cap B(x,r)}\frac{|z(t)|^2}{d_K(t)^s\,|x-t|^{N+s}}\,dt\Bigr)^{1/2}I_r(x)^{1/2}.
\]
We square this inequality and integrate it over $K_m$. If $x\in K_m$ and $|x-t|<r$, then $d_K(t)<r$; moreover, $\int_{K_m}|x-t|^{-N-s}\,dx\le|\mathbb S^{N-1}|s^{-1}d_K(t)^{-s}$, since $|x-t|\ge d_K(t)$ on $K_m$. Tonelli's theorem and \eqref{eq:ext-hardy} therefore give
\[
 \int_{K_m}\Bigl(\int_{\Omega\cap B(x,r)}\frac{|z(t)|}{|x-t|^{N+s}}\,dt\Bigr)^2dx
 \le\frac{|\mathbb S^{N-1}|}{s}\,\varpi_m(r)\int_{\{d_K\le r_0\}}\frac{|z(t)|^2}{d_K(t)^{2s}}\,dt
 \le C\,\varpi_m(r)\,\|\grads z\|_2^2 .
\]
Altogether,
\[
 \|\grads z\|_{L^2(K_m)}\le C\,\varpi_m(r)^{1/2}\|\grads z\|_2+Cr^{-s}\|z\|_2 ,
\]
first for $z\in C_c^\infty(\Omega;\R^N)$ and then for $z\in\Ho$ by density. Choosing $r\le r_0$ with $C\varpi_m(r)^{1/2}\le\theta$ gives \eqref{eq:ext-local} on $K_m$, hence on $\Sigma_m$, with $|\Omega^c\setminus \Sigma_m|=|K_0\setminus K_m|\le1/m$.

For the last assertion, \eqref{eq:ext-local} applied to $z=v_\eps-v$ gives
\[
 \limsup_{\eps\to0}\|\grads v_\eps-\grads v\|_{L^2(\Sigma_m)}
 \le\theta\,\limsup_{\eps\to0}\|\grads(v_\eps-v)\|_2 ,
\]
since $\|v_\eps-v\|_2\to0$. The right-hand side is finite, because a weakly convergent family is bounded along every sequence $\eps_n\to0$, and $\theta>0$ is arbitrary.
\end{proof}

\begin{remark}[Optimality of Lemma~\ref{lem:exterior}]\label{rem:ext-optimal}
For $0<s<1$, the exceptional sets $\Omega^c\setminus\Sigma_m$ cannot be removed, even when $\Omega=B_1$. Let $\phi\in C_c^\infty(B_1)$ be nonnegative and nonzero, let $e_1$ and $e_N$ be the first and last vectors of the canonical basis, and put $a_\eps=(1-2\eps)e_N$ and $v_\eps(x)=\eps^{s-N/2}\phi\bigl((x-a_\eps)/\eps\bigr)e_1$ for $0<\eps<1/4$. Then $v_\eps\in C_c^\infty(B_1;\R^N)$, since $|a_\eps|+\eps<1$, and $\|v_\eps\|_2=\eps^s\|\phi\|_2\to0$. The symbol of $\grads$ is homogeneous of degree $s$, so $\grads v_\eps(x)=\eps^{-N/2}(\grads(\phi e_1))\bigl((x-a_\eps)/\eps\bigr)$ and $\|\grads v_\eps\|_2=\|\grads(\phi e_1)\|_2$; hence $v_\eps\rightharpoonup0$ in $\Ho$. The change of variables $x=a_\eps+\eps y$ maps $\{x_N\ge1\}\subset\Omega^c$ onto $\{y_N\ge2\}$, so
\[
 \|\grads v_\eps\|_{L^2(\Omega^c)}^2\ge
 c_\phi:=\int_{\{y_N\ge2\}}|\grads(\phi e_1)(y)|^2\,dy .
\]
By \eqref{eq:exterior-kernel}, the entry $(1,N)$ of $\grads(\phi e_1)(y)$ equals $(1-s-N)c_{N,1-s}\int_{B_1}\phi(z)(y_N-z_N)|y-z|^{-N-s-1}\,dz$, which does not vanish when $y_N\ge2$, since then $y_N-z_N>1$ for $z\in B_1$. Thus $c_\phi>0$, and $\grads v_\eps$ does not tend to $0$ in $L^2(\Omega^c)$. In particular, \eqref{eq:ext-local} with $\Sigma_m$ replaced by $\Omega^c$ fails for $\theta<c_\phi^{1/2}/\|\grads(\phi e_1)\|_2$. Away from $\overline\Omega$, on the other hand, \eqref{eq:exterior-bound} gives $\grads v_\eps\to\grads v$ in $L^2(\{x:\operatorname{dist}(x,\Omega)\ge\delta\})$ for every $\delta>0$ whenever $v_\eps\to v$ in $L^2(\R^N;\R^N)$.
\end{remark}

\begin{proof}[Proof of the compactness assertion of Theorem~\ref{thm:strain}]
Let $(\eps_n)_{n\in\mathbb N}$ be the sequence of Theorem~\ref{thm:strain}, along which $e^s v_{\eps_n}\twoweak F$; to lighten notation, we write $\eps$ for $\eps_n$. The compact embedding into $L^2$ of $H^s$ functions supported in a fixed ball containing $\overline\Omega$ \cite[Theorem~7.1]{DiNezzaPalatucciValdinoci} (Rellich's theorem if $s=1$) implies $v_\eps\to v$ in $L^2(\R^N;\R^N)$. By Theorem~\ref{thm:two-scale-compactness}, along a subsequence of $(\eps_n)$, $G_\eps=\grads v_\eps\twoweak G$; here and below, Theorem~\ref{thm:two-scale-compactness} and Proposition~\ref{prop:two-scale-basic} are applied to fields with values in $\R^{N\times N}$, for which they hold with the same proofs. For a test $T$ with values in $\mathcal S$, $G_\eps:T^\eps=e^sv_\eps:T^\eps$, so $\int_{\R^N}\int_Y\sym G:T\,dy\,dx=\int_{\R^N}\int_YF:T\,dy\,dx$ for every such $T$, and $\sym G=F$ by density of the tests. Since $v_\eps\rightharpoonup v$ in $H^s$, we have $\grads v_\eps\rightharpoonup\grads v$ in $L^2$, and tests independent of $y$ show that $\int_Y G(x,y)\,dy=\grads v(x)$.

Each row of $G_\eps$ has zero distributional curl. Indeed, the Fourier transform of $G_\eps$ is $\widehat v_\eps(\xi)\otimes i\xi|\xi|^{s-1}$, so $\xi_j\widehat{(G_\eps)}_{ik}=\xi_k\widehat{(G_\eps)}_{ij}$, that is, $\partial_{x_j}(G_\eps)_{ik}=\partial_{x_k}(G_\eps)_{ij}$ in distributions. Let $\phi\in C_c^\infty(\R^N)$ and let $\psi$ be smooth and periodic. We test this identity with $\Psi_\eps(x)=\eps\phi(x)\psi(x/\eps)$, whose derivatives are
\[
 \partial_{x_j}\Psi_\eps(x)=\phi(x)(\partial_{y_j}\psi)(x/\eps)+\eps(\partial_j\phi)(x)\psi(x/\eps).
\]
This gives
\[
 \int_{\R^N}\phi(x)\Bigl((G_\eps)_{ik}(\partial_{y_j}\psi)(x/\eps)-(G_\eps)_{ij}(\partial_{y_k}\psi)(x/\eps)\Bigr)dx
 =-\eps\int_{\R^N}\Bigl((G_\eps)_{ik}\partial_j\phi-(G_\eps)_{ij}\partial_k\phi\Bigr)\psi(x/\eps)\,dx .
\]
The right-hand side is bounded by $2\eps\|G_\eps\|_2\|\nabla\phi\|_2\|\psi\|_\infty\to0$. On the left-hand side, $\phi(x)\partial_{y_j}\psi(y)$ is a smooth test in each entry, and passing to the limit gives
\[
 \int_{\R^N}\int_Y \phi(x)
 \bigl(G_{ik}\partial_{y_j}\psi-G_{ij}\partial_{y_k}\psi\bigr)\,dy\,dx=0.
\]
Take $\psi(y)=e^{-iq\cdot y}$ with $q\in2\pi\mathbb Z^N\setminus\{0\}$, using real and imaginary parts. Then $\partial_{y_j}\psi=-iq_j\psi$, and the last identity becomes
\[
 \int_{\R^N}\phi(x)\bigl(q_j\widehat G_{ik}(x,q)-q_k\widehat G_{ij}(x,q)\bigr)\,dx=0
 \qquad\forall\,\phi\in C_c^\infty(\R^N).
\]
Hence $q_j\widehat G_{ik}(x,q)=q_k\widehat G_{ij}(x,q)$ for almost every $x$. There are countably many frequencies, so these identities hold simultaneously outside a null set. Multiplying by $q_j$ and summing over $j$ gives
\[
 \widehat G_{ik}(x,q)=iq_k\,\widehat\eta_i(x,q),
 \qquad
 \widehat\eta_i(x,q)=\frac{\widehat G_i(x,q)\cdot q}{i|q|^2},
\]
where $\widehat G_i$ is the $i$th row of $\widehat G$. Set $\widehat\eta(x,0)=0$. Since $G$ is real, $\widehat G(x,-q)=\overline{\widehat G(x,q)}$, hence $\widehat\eta(x,-q)=\overline{\widehat\eta(x,q)}$ and $\eta$ is real-valued. Since $\widehat G(x,0)=\int_YG(x,y)\,dy=\grads v(x)$ and $|\widehat\eta(x,q)\otimes q|=|q||\widehat\eta(x,q)|$, Parseval's identity gives, for almost every $x$,
\[
 \sum_{q\ne0}|q|^2|\widehat\eta(x,q)|^2=\sum_{q\ne0}|\widehat G(x,q)|^2=\|G(x,\cdot)-\grads v(x)\|_{L^2(Y)}^2 .
\]
Since $|q|\ge2\pi$ for $q\ne0$, we also have $\sum_{q\ne0}|\widehat\eta(x,q)|^2\le(2\pi)^{-2}\|G(x,\cdot)-\grads v(x)\|_{L^2(Y)}^2$. The partial sums of the Fourier series of $\eta$ are measurable in $x$, and these two bounds, integrated over $\R^N$, show that they converge in $L^2(\R^N;H^1_\#(Y;\R^N))$. Hence $\eta\in L^2(\R^N;H^1_\#(Y;\R^N))$, $\eta(x,\cdot)$ has mean zero, and, comparing Fourier coefficients,
\[
 G=\grads v+\nabla_y\eta .
\]

To identify the exterior limit, let $D=\Omega^c$ if $s=1$, and $D=\Sigma_m$, for a fixed $m\in\mathbb N$, if $s<1$, where $\Sigma_m$ are the sets of Lemma~\ref{lem:exterior}. If $s=1$, then $G_\eps=\nabla v_\eps$ and $\nabla v$ vanish almost everywhere on $\Omega^c$ (Remark~\ref{rem:s-one}); if $s<1$, Lemma~\ref{lem:exterior} applies, since $v_\eps\to v$ in $L^2(\R^N;\R^N)$. In both cases $G_\eps\to\grads v$ in $L^2(D)$. For every test $T$, the function $\mathbf 1_DT$ is a test and $(\mathbf 1_DT)^\eps=\mathbf 1_DT^\eps$. The convergence $G_\eps\twoweak G$ and Proposition~\ref{prop:two-scale-basic}(3) give
\[
 \int_D\int_YG:T\,dy\,dx
 =\lim_{\eps\to0}\int_{\R^N}G_\eps:(\mathbf 1_DT)^\eps\,dx
 =\int_D\int_Y\grads v:T\,dy\,dx .
\]
Hence $G(x,y)=\grads v(x)$ for almost every $(x,y)\in D\times Y$. Since $|\Omega^c\setminus \Sigma_m|\le1/m$ for every $m$, this holds for almost every $(x,y)\in\Omega^c\times Y$. Comparing with $G=\grads v+\nabla_y\eta$, we obtain $\nabla_y\eta=0$ on $\Omega^c\times Y$, hence $\eta=0$ there, since $\eta(x,\cdot)$ has mean zero. Thus $G=\grads v+\mathbf 1_\Omega\nabla_y\eta$, without any condition on $\partial\Omega$. Taking symmetric parts, we obtain
\[
 F(x,y)= e^s v(x)+\mathbf 1_\Omega(x)e_y\eta(x,y).
\]
Put $w=(-\Delta_y)^{(1-s)/2}\eta$ on $\Omega$. By \eqref{eq:periodic-iso}, $w\in L^2(\Omega;\dot H^s_\#(Y;\R^N))$ and $e_y^sw=e_y\eta$, so that $F=e^sv+\mathbf 1_\Omega e_y^sw$. The uniqueness of $w$ for a prescribed $F$ follows from \eqref{eq:periodic-korn}, applied for almost every $x\in\Omega$.
\end{proof}

\subsection{Oscillating fields of amplitude \texorpdfstring{$\eps^s$}{epsilon to the power s}}
Fix $w\in L^2(\Omega;\dot H^s_\#(Y;\R^N))$. We truncate the periodic Fourier series of $w$ and approximate the finitely many amplitudes by smooth functions compactly supported in $\Omega$. This gives real finite sums $w_j$, with conjugate coefficients at opposite frequencies, converging to $w$ in $L^2(\Omega;\dot H^s_\#)$. Define $c_{\eps,j}=\eps^s w_j(x,x/\eps)$, extended by zero. These functions belong to $C_c^\infty(\Omega;\R^N)$.

Let $m(\xi)=i\xi|\xi|^{s-1}$ for $\xi\ne0$, with $m(0)=0$, so that $\widehat{\grads u}(\xi)=\widehat u(\xi)\otimes m(\xi)$ and $m(\lambda\xi)=\lambda^sm(\xi)$ for $\lambda>0$. Fix a mode $q\ne0$ and an amplitude $b\in C_c^\infty(\Omega;\CC^N)$, and set
\[
 \varphi_\eps(x)=\eps^sb(x)e^{iq\cdot x/\eps},
 \qquad
 \Theta_\eps(x)=b(x)\otimes m(q)\,e^{iq\cdot x/\eps}.
\]
Since $\widehat\varphi_\eps(\xi)=\eps^s\widehat b(\xi-q/\eps)$ and $m(q)=\eps^sm(q/\eps)$,
\[
 \widehat{\grads\varphi_\eps}(\xi)-\widehat\Theta_\eps(\xi)
 =\eps^s\,\widehat b(\xi-q/\eps)\otimes\bigl(m(\xi)-m(q/\eps)\bigr).
\]
By Plancherel's theorem, the substitution $\xi=q/\eps+\zeta$ and the homogeneity $\eps^s m(q/\eps+\zeta)=m(q+\eps\zeta)$,
\begin{equation}\label{eq:single-mode}
 \|\grads\varphi_\eps-\Theta_\eps\|_2^2
 =\int_{\R^N}|\widehat b(\zeta)|^2\,|m(q+\eps\zeta)-m(q)|^2\,d\zeta .
\end{equation}
We claim that, for $h\in\R^N$,
\[
 |m(q+h)-m(q)|\le C_s|q|^{s-1}|h|,\qquad C_s=2^{2-s}3^s .
\]
For $\xi\ne0$, $Dm(\xi)=i|\xi|^{s-1}\bigl(I+(s-1)\xi\otimes\xi/|\xi|^2\bigr)$, whose eigenvalues are $i|\xi|^{s-1}$ and $is|\xi|^{s-1}$, so $\|Dm(\xi)\|=|\xi|^{s-1}$. If $|h|\le|q|/2$, every point $\xi$ of the segment from $q$ to $q+h$ satisfies $|\xi|\ge|q|/2$, hence
\[
 |m(q+h)-m(q)|\le\sup_{\xi\in[q,q+h]}\|Dm(\xi)\|\,|h|\le2^{1-s}|q|^{s-1}|h| .
\]
If $|h|>|q|/2$, then $|q+h|\le3|h|$, $|q|<2|h|$ and $|h|^{s-1}\le2^{1-s}|q|^{s-1}$, hence
\[
 |m(q+h)-m(q)|\le|q+h|^s+|q|^s\le2\cdot3^s|h|^s\le2^{2-s}3^s|q|^{s-1}|h| .
\]
Inserting the claim with $h=\eps\zeta$ into \eqref{eq:single-mode} and using $\int|\zeta|^2|\widehat b(\zeta)|^2\,d\zeta=\|\nabla b\|_2^2$ gives
\[
 \|\grads\varphi_\eps-\Theta_\eps\|_2\le C_s\,\eps\,|q|^{s-1}\|\nabla b\|_2 .
\]
Write $w_j=\sum_{q\ne0}b_{j,q}(x)e^{iq\cdot y}$, a finite sum. Then $c_{\eps,j}=\sum_{q\ne0}\eps^sb_{j,q}(x)e^{iq\cdot x/\eps}$ and $(\gradys w_j)(x,x/\eps)=\sum_{q\ne0}b_{j,q}(x)\otimes m(q)e^{iq\cdot x/\eps}$, so the triangle inequality gives
\begin{equation}\label{eq:realization-error}
 \|\grads c_{\eps,j}-(\gradys w_j)(x,x/\eps)\|_2
 \le C_s\eps\sum_{q\ne0}|q|^{s-1}\|\nabla b_{j,q}\|_2.
\end{equation}
The sum is finite for each $j$. Since $(\gradys w_j)(x,x/\eps)$ vanishes on $\Omega^c$, \eqref{eq:realization-error} also bounds $\|\grads c_{\eps,j}\|_{L^2(\Omega^c)}$. Taking symmetric parts yields
\[
 \|e^sc_{\eps,j}-S_j(x,x/\eps)\|_2\to0,\qquad
 S_j=e_y^sw_j.
\]

\subsection{Diagonal realization and energy}
\begin{definition}[Realization of an interior strain potential]\label{def:corrector}
For $w\in L^2(\Omega;\dot H^s_\#)$, a realization of $w$ is a family $(c_\eps)_{\eps>0}$ with $c_\eps=\eps^s w_{j(\eps)}(x,x/\eps)$, extended by zero, where $w_j\to w$ in this space. Each $w_j$ is a finite sum, real-valued when $w$ is, of nonzero periodic Fourier modes with smooth amplitudes compactly supported in $\Omega$. The diagonal $j(\eps)\to\infty$ is chosen so that $c_\eps\to0$ in $L^2(\R^N)$ and $e^sc_\eps\twostrong \mathbf 1_\Omega e_y^sw$. Proposition~\ref{prop:elastic-realization} constructs such a diagonal. In the usual terminology, $v+c_\eps$ is, for every $v\in\Ho$, a recovery family for the two-scale limit $e^sv+\mathbf 1_\Omega e^s_yw$. When $w$ is built from the cell correctors $\chi_E$ of Section~\ref{sec:elastic}, we call $c_\eps$ a displacement corrector, to distinguish it from the cell corrector $\chi_E$.
\end{definition}
The diagonal families below are selected by the following elementary lemma, a variant, for a continuous parameter, of the diagonalization lemma of Attouch \cite[Corollary~1.16, p.~33]{Attouch}.

\begin{lemma}[Diagonal selection]\label{lem:diagonal}
For $\eps>0$ and $j\in\mathbb N$, let $a_{\eps,j}\ge0$ satisfy $\lim_{\eps\to0}a_{\eps,j}=0$ for every $j$. Then there is a map $\eps\mapsto j(\eps)\in\mathbb N$ with $j(\eps)\to\infty$ and $a_{\eps,j(\eps)}\to0$ as $\eps\to0$.
\end{lemma}

\begin{proof}
Choose $\tau_j\downarrow0$ with $\tau_{j+1}<\tau_j/2$ and $a_{\eps,j}\le1/j$ for $0<\eps\le\tau_j$. Put $j(\eps)=j$ for $\tau_{j+1}<\eps\le\tau_j$, and $j(\eps)=1$ for $\eps>\tau_1$. Then $j(\eps)\to\infty$ and $a_{\eps,j(\eps)}\le1/j(\eps)$ for $\eps\le\tau_1$.
\end{proof}

The next proposition proves the converse assertion of Theorem~\ref{thm:strain}, with a diagonal that does not depend on $v$.

\begin{proposition}\label{prop:elastic-realization}
Let $v\in\Ho$, $w\in L^2(\Omega;\dot H^s_\#(Y;\R^N))$ and $(w_j)_{j\in\mathbb N}$ as in Definition~\ref{def:corrector}. There is a map $\eps\mapsto j(\eps)$, depending only on $(w_j)$, with $j(\eps)\to\infty$ such that $c_\eps=\eps^sw_{j(\eps)}(x,x/\eps)$ satisfies, as $\eps\to0$, $c_\eps\to0$ in $L^2(\R^N;\R^N)$, $c_\eps\rightharpoonup0$ in $\Ho$, $e^s(v+c_\eps)\twostrong F=e^sv+\mathbf 1_\Omega e_y^sw$ and $\|\grads c_\eps\|_{L^2(\Omega^c)}\to0$. Moreover, for every $\mathbb C\in L^\infty_\#(Y;L(\mathcal S))$, in particular for every periodic tensor satisfying \eqref{eq:elastic-bounds},
\[
 \int_{\R^N}\mathbb C(x/\eps)e^s(v+c_\eps):e^s(v+c_\eps)\,dx\longrightarrow\int_{\R^N}\int_Y\mathbb C(y)F:F\,dy\,dx .
\]
\end{proposition}

\begin{proof}
Write $F=e^sv+\mathbf 1_{\Omega}e_y^sw$ and extend $S_j=e_y^sw_j$ by zero outside $\Omega$. Fix $j$ and let
\[
 F_{\eps,j}=e^s(v+c_{\eps,j}),\qquad F_j=e^sv+S_j,\qquad
 \delta_j(\eps)=C_s\eps\sum_{q\ne0}|q|^{s-1}\|\nabla b_{j,q}\|_2 .
\]
Since $\sym$ is a contraction, \eqref{eq:realization-error} gives
\begin{equation}\label{eq:fixed-j}
 F_{\eps,j}=F_j(x,x/\eps)+R_{\eps,j},\qquad\|R_{\eps,j}\|_2\le\delta_j(\eps)\to0 .
\end{equation}
The field $F_j$ is a test: $e^sv\in L^2(\R^N;\mathcal S)$ does not depend on $y$, and $S_j=\sum_{q\ne0}\sym\bigl(b_{j,q}\otimes m(q)\bigr)e^{iq\cdot y}$ is a smooth test. For every test $T$, \eqref{eq:test-bound}, \eqref{eq:test-norm} with the identity as periodic weight, and \eqref{eq:fixed-j} give
\[
\begin{aligned}
 \Bigl|\int_{\R^N}F_{\eps,j}:T^\eps\,dx-\int_{\R^N}\int_YF_j:T\,dy\,dx\Bigr|
 &\le\Bigl|\int_{\R^N}F_j(x,x/\eps):T^\eps\,dx-\int_{\R^N}\int_YF_j:T\,dy\,dx\Bigr|\\
 &\quad+\delta_j(\eps)\|T\|_{L^2(\R^N;C_\#(Y))}\longrightarrow0,
\end{aligned}
\]
and $\|F_{\eps,j}\|_2\to\|F_j\|_{L^2(\R^N\times Y)}$, since $\|F_j(x,x/\eps)\|_2\to\|F_j\|_{L^2(\R^N\times Y)}$ by \eqref{eq:test-norm}. Moreover, $\|c_{\eps,j}\|_2\le\eps^s\sum_{q\ne0}\|b_{j,q}\|_2\to0$. Finally, by \eqref{eq:periodic-korn},
\begin{equation}\label{eq:Fj-to-F}
 \|F_j-F\|_{L^2(\R^N\times Y)}=\|e_y^s(w_j-w)\|_{L^2(\Omega\times Y)}\le\|w_j-w\|_{L^2(\Omega;\dot H^s_\#)}\to0 .
\end{equation}

To choose the diagonal, let $(T_k)_{k\ge1}$ be smooth tests forming a dense subset of $L^2(\R^N\times Y;\mathcal S)$. In the rest of the proof, $\int$ is over $\R^N$ with $dx$, $\int\!\!\int$ is over $\R^N\times Y$ with $dy\,dx$, and norms without index are in $L^2(\R^N\times Y)$. Put
\begin{equation}\label{eq:aej}
 a_{\eps,j}=\max_{k\le j}\Bigl|\int F_{\eps,j}:T_k^\eps-\int\!\!\int F_j:T_k\Bigr|
 +\bigl|\|F_{\eps,j}\|_2^2-\|F_j\|^2\bigr|
 +\|c_{\eps,j}\|_2+\delta_j(\eps) .
\end{equation}
By the fixed-$j$ limits above, $a_{\eps,j}\to0$ as $\eps\to0$ for every $j$. Lemma~\ref{lem:diagonal} gives $j(\eps)\to\infty$ with $a_{\eps,j(\eps)}\to0$, and we set
\[
 c_\eps=c_{\eps,j(\eps)},\qquad F_\eps=e^s(v+c_\eps)=F_{\eps,j(\eps)} .
\]

To prove $F_\eps\twostrong F$, fix $k$. For $\eps$ small enough, $j(\eps)\ge k$, and \eqref{eq:aej} gives
\[
 \Bigl|\int F_\eps:T_k^\eps-\int\!\!\int F:T_k\Bigr|
 \le a_{\eps,j(\eps)}+\|F_{j(\eps)}-F\|\,\|T_k\|,
 \qquad
 \bigl|\|F_\eps\|_2^2-\|F\|^2\bigr|\le a_{\eps,j(\eps)}+\bigl|\|F_{j(\eps)}\|^2-\|F\|^2\bigr| .
\]
Both right-hand sides tend to zero by \eqref{eq:Fj-to-F}. In particular, $M=\limsup_{\eps\to0}\|F_\eps\|_2<\infty$. Let $T$ be a smooth test. For every $k$,
\[
 \Bigl|\int F_\eps:T^\eps-\int\!\!\int F:T\Bigr|
 \le\|F_\eps\|_2\|T^\eps-T_k^\eps\|_2+\Bigl|\int F_\eps:T_k^\eps-\int\!\!\int F:T_k\Bigr|+\|F\|\,\|T-T_k\| .
\]
By \eqref{eq:test-norm}, $\|T^\eps-T_k^\eps\|_2\to\|T-T_k\|$, so the $\limsup$ of the left-hand side is at most $(M+\|F\|)\|T-T_k\|$, which is arbitrarily small. Proposition~\ref{prop:two-scale-basic}(2) gives $F_\eps\twoweak F$, and the convergence of the norms gives $F_\eps\twostrong F$.

It remains to prove the other assertions. By \eqref{eq:aej}, $\|c_\eps\|_2\le a_{\eps,j(\eps)}\to0$. By Lemma~\ref{lem:korn-poincare},
\[
 \|c_\eps\|_{H^s}\le C_{\Omega,s}\|e^sc_\eps\|_2\le C_{\Omega,s}\bigl(\|F_\eps\|_2+\|e^sv\|_2\bigr),
\]
which is bounded for small $\eps$, so $c_\eps\rightharpoonup0$ in $\Ho$. Since $(\gradys w_j)(x,x/\eps)$ vanishes on $\Omega^c$, \eqref{eq:realization-error} and \eqref{eq:aej} give
\[
 \|\grads c_\eps\|_{L^2(\Omega^c)}\le\delta_{j(\eps)}(\eps)\le a_{\eps,j(\eps)}\to0 .
\]
The diagonal can be taken independent of $v$. Run the construction with $v=0$, so that $e^sc_\eps\twostrong\mathbf 1_\Omega e_y^sw$. For any $v\in\Ho$, the field $e^sv$ does not depend on $y$, so \eqref{eq:test-norm} gives $e^sv\twostrong e^sv$, and $e^s(v+c_\eps)\twostrong F$ because strong two-scale convergence is preserved under sums (Lemma~\ref{lem:products}(1)). The other assertions do not involve $v$.

Let $\mathbb C\in L^\infty_\#(Y;L(\mathcal S))$. Lemma~\ref{lem:products}(2) gives $\mathbb C(x/\eps)F_\eps\twostrong\mathbb CF$, and Lemma~\ref{lem:products}(1), applied with $G_\eps=F_\eps$, gives
\[
 \int_{\R^N}\mathbb C(x/\eps)F_\eps:F_\eps\,dx\to\int_{\R^N}\int_Y\mathbb C(y)F:F\,dy\,dx .
\]
\end{proof}

\section{Elliptic homogenization and correctors}\label{sec:elastic}
\subsection{The periodic problem and the elasticity cell}
The bilinear form $(u,\varphi)\mapsto\int_{\R^N}\mathbb C(x/\eps)e^su:e^s\varphi\,dx$ is continuous and coercive on $\Ho$ by \eqref{eq:elastic-bounds} and Lemma~\ref{lem:korn-poincare}. By Lax--Milgram, the Euler equation has a unique solution $u_\eps$, which is therefore the unique minimizer of $J_\eps$.
\begin{definition}[Cell corrector and effective tensors]\label{def:elastic-cell}
For $E\in\mathcal S$, the elastic cell corrector $\chi_E$ is the mean-zero periodic $H^1$ vector field solving
\[
 \int_Y\mathbb C(y)(E+e_y\chi_E):e_y\varphi\,dy=0
 \quad\forall\,\varphi\in H^1_\#(Y;\R^N).
\]
The homogenized tensor $\mathbb C^\mathrm{hom}$, which is the interior effective tensor, and the Voigt average $\overline{\mathbb C}$ of $\mathbb C$, that is, its arithmetic cell average, are defined by
\[
 \mathbb C^\mathrm{hom}E=\int_Y\mathbb C(y)(E+e_y\chi_E)\,dy,\qquad
 \overline{\mathbb C}=\int_Y\mathbb C(y)\,dy.
\]
\end{definition}
The cell bilinear form is coercive on $\dot H^1_\#(Y;\R^N)$ by \eqref{eq:elastic-bounds} and the periodic Korn inequality \eqref{eq:periodic-korn} at $s=1$. Lax--Milgram provides a linear map $E\mapsto\chi_E$, with $\|e_y\chi_E\|_{L^2(Y)}\le(\beta/\alpha)|E|$ by testing with $\chi_E$. Testing the equation for $E$ with $\chi_D$ yields the symmetric representation
\begin{equation}\label{eq:sym-rep}
 \mathbb C^\mathrm{hom}E:D=\int_Y\mathbb C(E+e_y\chi_E):(D+e_y\chi_D)\,dy.
\end{equation}
The cell energy $\varphi\mapsto\int_Y\mathbb C(E+e_y\varphi):(E+e_y\varphi)\,dy$ on $H^1_\#(Y;\R^N)$ is minimized at $\chi_E$, by completion of the square, and its minimum is $\mathbb C^\mathrm{hom}E:E$, by \eqref{eq:sym-rep} with $D=E$. This minimum is at least $\alpha|E|^2$, since $\int_Ye_y\chi_E\,dy=0$, and at most $\overline{\mathbb C}E:E$, by the zero trial field. We refer to this as the cell minimum principle and use it in Section~\ref{sec:structure} for every real self-adjoint tensor satisfying \eqref{eq:elastic-bounds}. Hence $\mathbb C^\mathrm{hom}\ge\alpha I_{\mathcal S}$; since also $\overline{\mathbb C}\ge\alpha I_{\mathcal S}$, Lemma~\ref{lem:korn-poincare} shows that $J_0$ is coercive on $\Ho$ and has a unique minimizer.

The fractional cell potential is $(-\Delta_y)^{(1-s)/2}\chi_E$; by \eqref{eq:periodic-iso} its fractional strain equals $e_y\chi_E$, so the fractional cell potential and the classical cell corrector produce the same stress, which is equilibrated in the sense of Definition~\ref{def:compatible}. The Euler equation of $J_0$ reads
\[
 \int_\Omega\mathbb C^\mathrm{hom}e^su_0:e^s\varphi\,dx+
 \int_{\Omega^c}\overline{\mathbb C}e^su_0:e^s\varphi\,dx
 =\langle g,\varphi\rangle\qquad\forall\,\varphi\in \Ho.
\]

\subsection{Energy lower bound and the effective exterior law}\label{sec:lower}
The proof of Theorem~\ref{thm:elastic} occupies Sections~\ref{sec:lower}--\ref{sec:correctors}. Let $(v_\eps)_{\eps>0}$ be a family in $\Ho$, or a sequence $(v_{\eps_n})_{n\in\mathbb N}$ with $\eps_n\to0$, such that $v_\eps\rightharpoonup v$ in $\Ho$, set $F_\eps=e^sv_\eps$, and define $A_\eps(v_\eps)=\int_{\R^N}\mathbb C(x/\eps)F_\eps:F_\eps\,dx$. Choose a sequence $\eps_n\to0$, extracted from the given one in the second case, along which $A_{\eps_n}(v_{\eps_n})\to\liminf_{\eps\to0}A_\eps(v_\eps)$. Since $v_{\eps_n}\rightharpoonup v$ in $\Ho$, the strains $F_{\eps_n}$ are bounded in $L^2(\R^N;\mathcal S)$, and Theorem~\ref{thm:two-scale-compactness} gives a subsequence, not relabeled, along which $F_{\eps_n}\twoweak F$; we write $\eps$ for $\eps_n$. By Theorem~\ref{thm:strain} and \eqref{eq:periodic-iso}, $F=e^sv+\mathbf 1_\Omega e_y\eta$ for $\eta\in L^2(\Omega;\dot H^1_\#(Y;\R^N))$.
We first prove
\begin{equation}\label{eq:liminf-twoscale}
 \liminf_{\eps\to0}A_\eps(v_\eps)\ge\int_{\R^N}\int_Y\mathbb C(y)F:F\,dy\,dx .
\end{equation}
By \eqref{eq:elastic-bounds}, $\mathbb C(y)$ is invertible and $\mathbb C(y)^{-1}G:G\le\alpha^{-1}|G|^2$ for $G\in\mathcal S$. Since $\mathbb C(y)$ is self-adjoint, expanding the last term shows that, for $G,T\in\mathcal S$,
\[
 \mathbb C(y)G:G=2G:T-\mathbb C(y)^{-1}T:T+\mathbb C(y)^{-1}(T-\mathbb C(y)G):(T-\mathbb C(y)G).
\]
The last term is nonnegative. Let $T$ be a smooth test. Applying the identity with $G=F_\eps(x)$, $T=T^\eps(x)$ and $y=x/\eps$, and integrating, we get
\[
 A_\eps(v_\eps)\ge
 2\int_{\R^N}F_\eps:T^\eps\,dx
 -\int_{\R^N}\mathbb C(x/\eps)^{-1}T^\eps:T^\eps\,dx .
\]
As $\eps\to0$, the first integral tends to $\int\!\!\int F:T$ by \eqref{eq:weak-two-scale}, and the second tends to $\int\!\!\int\mathbb C^{-1}T:T$ by \eqref{eq:test-norm} with $b=\mathbb C^{-1}$. Using the identity again, now with $G=F(x,y)$, we obtain
\[
 \liminf_{\eps\to0}A_\eps(v_\eps)
 \ge\int_{\R^N}\int_Y(2F:T-\mathbb C^{-1}T:T)\,dy\,dx
 \ge\int_{\R^N}\int_Y\mathbb CF:F\,dy\,dx-\frac1\alpha\|T-\mathbb CF\|_{L^2(\R^N\times Y)}^2 .
\]
Since $|\mathbb CF|\le\beta|F|$, the field $\mathbb CF$ lies in $L^2(\R^N\times Y;\mathcal S)$. Smooth tests are dense in this space, so taking smooth tests $T_k\to\mathbb CF$ proves \eqref{eq:liminf-twoscale}.

To evaluate the right-hand side of \eqref{eq:liminf-twoscale}, fix $x\in\Omega$ outside a null set and put $E=e^sv(x)$. The cell equation yields the identity
\[
 \int_Y\mathbb C(E+e_y\eta):(E+e_y\eta)\,dy
 =\mathbb C^\mathrm{hom}E:E+
   \int_Y\mathbb C e_y(\eta-\chi_E):e_y(\eta-\chi_E)\,dy .
\]
The cross term vanishes by the cell equation tested with $\eta(x,\cdot)-\chi_E$, and the last integral is nonnegative. On the exterior, $F=e^sv$ and the integral in $y$ produces $\overline{\mathbb C}$. Hence the right-hand side of \eqref{eq:liminf-twoscale} is at least $2J_0(v)+2\langle g,v\rangle$, and, since $g$ is weakly continuous on $\Ho$, $\liminf_{\eps\to0}J_\eps(v_\eps)\ge J_0(v)$.

\subsection{Recovery, minimizers and correctors}\label{sec:correctors}
We first construct a recovery family. Fix $v\in\Ho$ and put, for $x\in\Omega$,
\[
 w(x,\cdot)=(-\Delta_y)^{(1-s)/2}\chi_{e^s v(x)} .
\]
The map $E\mapsto\chi_E$ is linear, so $w$ is measurable. By the isometry \eqref{eq:periodic-iso}, the periodic Korn inequality \eqref{eq:periodic-korn} at $s=1$ and the cell bound $\|e_y\chi_E\|_{L^2(Y)}\le(\beta/\alpha)|E|$,
\[
 \|w\|_{L^2(\Omega;\dot H^s_\#)}^2
 =\int_\Omega\|\chi_{e^sv(x)}\|_{\dot H^1_\#}^2\,dx
 \le2\int_\Omega\|e_y\chi_{e^sv(x)}\|_{L^2(Y)}^2\,dx
 \le2\Bigl(\frac\beta\alpha\Bigr)^2\|e^sv\|_{L^2(\Omega)}^2 .
\]
Let $(c_\eps)_{\eps>0}$ be the realization of $w$ given by Proposition~\ref{prop:elastic-realization}. Since $e_y^sw=e_y\chi_{e^sv}$ by \eqref{eq:periodic-iso}, the two-scale limit of $e^s(v+c_\eps)$ is $F=e^sv+\mathbf 1_\Omega e_y\chi_{e^sv}$. For $x\in\Omega$ and $E=e^sv(x)$, the symmetric representation \eqref{eq:sym-rep} of $\mathbb C^\mathrm{hom}$ with $D=E$ gives $\int_Y\mathbb C(E+e_y\chi_E):(E+e_y\chi_E)\,dy=\mathbb C^\mathrm{hom}E:E$, and for $x\in\Omega^c$, $\int_Y\mathbb C(y)E:E\,dy=\overline{\mathbb C}E:E$. Proposition~\ref{prop:elastic-realization} therefore yields
\[
 \int_{\R^N}\mathbb C(x/\eps)e^s(v+c_\eps):e^s(v+c_\eps)\,dx
 \to\int_\Omega\mathbb C^\mathrm{hom}e^sv:e^sv\,dx+\int_{\Omega^c}\overline{\mathbb C}e^sv:e^sv\,dx .
\]
Since $c_\eps\rightharpoonup0$ in $\Ho$, $\langle g,v+c_\eps\rangle\to\langle g,v\rangle$. Hence
\begin{equation}\label{eq:recovery}
 \lim_{\eps\to0}J_\eps(v+c_\eps)=J_0(v).
\end{equation}

To bound the minimizers, we use $J_\eps(u_\eps)\le J_\eps(0)=0$: the lower bound in \eqref{eq:elastic-bounds} and Lemma~\ref{lem:korn-poincare} give
\[
 \frac\alpha2\|e^su_\eps\|_2^2\le\langle g,u_\eps\rangle
 \le\|g\|_{\Hdual}\|u_\eps\|_{H^s}
 \le C_{\Omega,s}\|g\|_{\Hdual}\|e^su_\eps\|_2 ,
\]
hence
\[
 \|u_\eps\|_{H^s}\le C_{\Omega,s}\|e^su_\eps\|_2\le\frac{2C_{\Omega,s}^2}{\alpha}\|g\|_{\Hdual}\qquad\text{for every }\eps>0 .
\]

We now identify the limit. Let $(\eps_n)_{n\in\mathbb N}$ be a sequence tending to zero. By the bound above, a subsequence, not relabeled, satisfies $u_{\eps_n}\rightharpoonup u_*$ in $\Ho$ for some $u_*\in\Ho$. Let $(c_\eps)_{\eps>0}$ be the recovery family of $u_0$. The lower bound of Section~\ref{sec:lower}, the minimality of $u_{\eps_n}$, \eqref{eq:recovery} with $v=u_0$ and the minimality of $u_0$ give
\[
 J_0(u_*)\le\liminf_{n\to\infty}J_{\eps_n}(u_{\eps_n})
 \le\limsup_{n\to\infty}J_{\eps_n}(u_{\eps_n})
 \le\lim_{n\to\infty}J_{\eps_n}(u_0+c_{\eps_n})
 =J_0(u_0)\le J_0(u_*) .
\]
All these quantities are therefore equal. Since $J_0$ has a unique minimizer, $u_*=u_0$, and $J_{\eps_n}(u_{\eps_n})\to J_0(u_0)$. Every sequence tending to zero thus has a subsequence along which $u_\eps\rightharpoonup u_0$ in $\Ho$ and $J_\eps(u_\eps)\to J_0(u_0)$, so these convergences hold for the whole family.

As in the proof of Theorem~\ref{thm:strain}, the compact embedding \cite[Theorem~7.1]{DiNezzaPalatucciValdinoci} turns the weak convergence in $\Ho$ into $u_\eps\to u_0$ strongly in $L^2(\R^N;\R^N)$.

For the correctors, take $z_\eps=u_0+c_\eps$ from recovery at $u_0$. Expanding the quadratic functional around $u_\eps$ and using its Euler equation with $z_\eps-u_\eps\in \Ho$ cancels the linear term, so that
\[
 J_\eps(z_\eps)-J_\eps(u_\eps)
 =\tfrac12\int_{\R^N}\mathbb C(x/\eps)
 e^s(z_\eps-u_\eps):e^s(z_\eps-u_\eps)\,dx.
\]
Both values converge to $J_0(u_0)$, by \eqref{eq:recovery} and the convergence of the minimum values proved above. With the constant $C_{\Omega,s}$ of Lemma~\ref{lem:korn-poincare},
\[
 \|z_\eps-u_\eps\|_{H^s}^2
 \le \frac{2C_{\Omega,s}^2}{\alpha}
 \bigl(J_\eps(z_\eps)-J_\eps(u_\eps)\bigr).
\]
Hence $\|u_\eps-u_0-c_\eps\|_{H^s}=\|z_\eps-u_\eps\|_{H^s}\to0$. For the exterior strains,
\[
 \|e^s(u_\eps-u_0)\|_{L^2(\Omega^c)}
 \le \|e^s(u_\eps-z_\eps)\|_2+
       \|\grads c_\eps\|_{L^2(\Omega^c)}\to0.
\]
By Proposition~\ref{prop:elastic-realization} with $v=u_0$, $e^sz_\eps\twostrong F_0$. Since $\|e^s(u_\eps-z_\eps)\|_2\le\|u_\eps-z_\eps\|_{H^s}\to0$, the bound \eqref{eq:test-bound} gives
\[
 \Bigl|\int_{\R^N}e^s(u_\eps-z_\eps):T^\eps\,dx\Bigr|
 \le\|e^s(u_\eps-z_\eps)\|_2\,\|T\|_{L^2(\R^N;C_\#(Y))}\longrightarrow0
\]
for every test $T$, and $\bigl|\|e^su_\eps\|_2-\|e^sz_\eps\|_2\bigr|\to0$. Hence $e^su_\eps\twostrong F_0$.

It remains to prove the convergence of the stresses and of the energies. Lemma~\ref{lem:products}(2) gives $\sigma_\eps=\mathbb C(x/\eps)e^su_\eps\twostrong\mathbb CF_0$. By Proposition~\ref{prop:two-scale-basic}(1), $\sigma_\eps\rightharpoonup\int_Y\mathbb CF_0\,dy$ weakly in $L^2(\R^N;\mathcal S)$. For $x\in\Omega$ and $E=e^su_0(x)$, Definition~\ref{def:elastic-cell} gives $\int_Y\mathbb C(E+e_y\chi_E)\,dy=\mathbb C^\mathrm{hom}E$, and for $x\in\Omega^c$, $\int_Y\mathbb CE\,dy=\overline{\mathbb C}E$; thus $\int_Y\mathbb CF_0\,dy=\sigma_0$. Let $\phi\in L^\infty(\R^N)$. For every test $T$, $\phi T$ is a test, so $\phi\,e^su_\eps\twoweak\phi F_0$, and Lemma~\ref{lem:products}(1) yields
\[
 \lim_{\eps\to0}\int_{\R^N}\phi\,\sigma_\eps:e^su_\eps\,dx
 =\int_{\R^N}\phi(x)\int_Y\mathbb C(y)F_0:F_0\,dy\,dx .
\]
By \eqref{eq:sym-rep} with $D=E=e^su_0(x)$, the inner integral equals $\mathbb C^\mathrm{hom}e^su_0:e^su_0=\sigma_0:e^su_0$ for $x\in\Omega$, and it equals $\overline{\mathbb C}e^su_0:e^su_0=\sigma_0:e^su_0$ for $x\in\Omega^c$. Since $\phi$ is arbitrary, $\sigma_\eps:e^su_\eps\rightharpoonup\sigma_0:e^su_0$ weakly in $L^1(\R^N)$, and the choices $\phi=\mathbf 1_\Omega$ and $\phi=\mathbf 1_{\Omega^c}$ give the two energy limits of Theorem~\ref{thm:elastic}.

\subsection{Strain directions on which the effective tensors agree}
\begin{proposition}\label{prop:contrast}
The gap $\overline{\mathbb C}-\mathbb C^\mathrm{hom}$ between the Voigt average and the homogenized tensor is positive semidefinite, with
\begin{equation}\label{eq:contrast}
 E:(\overline{\mathbb C}-\mathbb C^\mathrm{hom})E
 =\int_Y \mathbb C(y)e_y\chi_E:e_y\chi_E\,dy
 \qquad(E\in\mathcal S).
\end{equation}
For $E\in\mathcal S$, the following conditions are equivalent:
\begin{enumerate}
\item $(\overline{\mathbb C}-\mathbb C^\mathrm{hom})E=0$, or equivalently $E:(\overline{\mathbb C}-\mathbb C^\mathrm{hom})E=0$;
\item the cell corrector $\chi_E$ vanishes;
\item $\operatorname{div}_y(\mathbb C(y)E)=0$ in periodic distributions, that is, the stress $\mathbb C(y)E$ is equilibrated.
\end{enumerate}
In particular,
\begin{equation}\label{eq:contrast-kernel}
 \ker(\overline{\mathbb C}-\mathbb C^\mathrm{hom})
 =\{E\in\mathcal S:\operatorname{div}_y(\mathbb C(y)E)=0
       \text{ in periodic distributions}\}.
\end{equation}
\end{proposition}

\begin{proof}
Fix $E\in\mathcal S$ and write $\chi=\chi_E$. The symmetric representation \eqref{eq:sym-rep} with $D=E$ and the definition of $\overline{\mathbb C}$ give
\[
 \mathbb C^\mathrm{hom}E:E=\int_Y\mathbb C(E+e_y\chi):(E+e_y\chi)\,dy
 =\overline{\mathbb C}E:E+2\int_Y\mathbb CE:e_y\chi\,dy+\int_Y\mathbb Ce_y\chi:e_y\chi\,dy ,
\]
where we used that $\mathbb C(y)$ is self-adjoint. The cell equation with $\varphi=\chi$ reads $\int_Y\mathbb C(E+e_y\chi):e_y\chi\,dy=0$, that is,
\[
 \int_Y\mathbb CE:e_y\chi\,dy=-\int_Y\mathbb Ce_y\chi:e_y\chi\,dy .
\]
Substituting this into the previous identity gives \eqref{eq:contrast}. By the bounds \eqref{eq:elastic-bounds} on $\mathbb C$,
\begin{equation}\label{eq:contrast-bounds}
 \alpha\|e_y\chi_E\|_{L^2(Y)}^2\le E:(\overline{\mathbb C}-\mathbb C^\mathrm{hom})E\le\beta\|e_y\chi_E\|_{L^2(Y)}^2 ,
\end{equation}
so the gap is positive semidefinite. It is also self-adjoint, since $\overline{\mathbb C}$ is and $\mathbb C^\mathrm{hom}$ is by \eqref{eq:sym-rep}.

We now prove (1)$\Rightarrow$(2)$\Rightarrow$(3)$\Rightarrow$(1). Put $\mathbb G=\overline{\mathbb C}-\mathbb C^\mathrm{hom}$, and recall that, for a symmetric stress $T\in L^2(Y;\mathcal S)$ and $\varphi\in H^1_\#(Y;\R^N)$,
\[
 \int_YT:e_y\varphi\,dy=\int_YT:\nabla_y\varphi\,dy=-\langle\operatorname{div}_yT,\varphi\rangle .
\]

\emph{(1)$\Rightarrow$(2).} Since $\mathbb G$ is positive semidefinite and self-adjoint, $\mathbb GE=0$ if and only if $E:\mathbb GE=0$. If $E:\mathbb GE=0$, the lower bound in \eqref{eq:contrast-bounds} gives $\alpha\|e_y\chi_E\|_{L^2(Y)}^2\le0$, so $e_y\chi_E=0$. Since $\chi_E$ has mean zero, the periodic Korn inequality \eqref{eq:periodic-korn} at $s=1$ gives
\[
 \tfrac12\|\chi_E\|_{\dot H^1_\#}^2\le\|e_y\chi_E\|_{L^2(Y)}^2=0 ,
\]
hence $\chi_E=0$.

\emph{(2)$\Rightarrow$(3).} If $\chi_E=0$, the cell equation becomes
\[
 \int_Y\mathbb C(y)E:e_y\varphi\,dy=0\qquad\forall\,\varphi\in H^1_\#(Y;\R^N),
\]
that is, $\operatorname{div}_y(\mathbb C(y)E)=0$ in periodic distributions.

\emph{(3)$\Rightarrow$(1).} If $\operatorname{div}_y(\mathbb C(y)E)=0$, then the field $0$ solves the cell equation, which for this field reads $\int_Y\mathbb C(y)E:e_y\varphi\,dy=0$ for every $\varphi$. Uniqueness of its mean-zero solution gives $\chi_E=0$, and the definition of $\mathbb C^\mathrm{hom}$ gives
\[
 \mathbb C^\mathrm{hom}E=\int_Y\mathbb C(y)\bigl(E+e_y\chi_E\bigr)\,dy=\int_Y\mathbb C(y)E\,dy=\overline{\mathbb C}E ,
\]
that is, $\mathbb GE=0$. Formula \eqref{eq:contrast-kernel} restates the equivalence of (1) and (3).
\end{proof}

\section{The dynamic problem with memory}\label{sec:dynamic}

Fix $\nu>0$. For a complex Hilbert space $Z$, let $L^2_\nu(\R;Z)$ be the space of measurable $h:\R\to Z$ with
\[
 \|h\|_{L^2_\nu}^2=\int_\R\|h(t)\|_Z^2e^{-2\nu t}\,dt<\infty .
\]
Initially defined for $e^{-\nu t}h\in L^1$, the Fourier--Laplace transform
\[
 (\Lap h)(\omega)=\frac1{\sqrt{2\pi}}\int_\R e^{-(\nu+i\omega)t}h(t)\,dt
\]
extends to a unitary map from $L^2_\nu(\R;Z)$ onto $L^2(\R;Z)$, by Plancherel's theorem applied to $e^{-\nu t}h$, and it turns $\partial_t$ into multiplication by $\nu+i\omega$. Throughout we write $p=\nu+i\omega$, and $L^2_\omega(Z)=L^2(\R;Z)$ for functions of $\omega$; in the proofs, $L^2_x$, $L^2_{\omega,x}$, $L^2_{x,y}$ and $L^2_{\omega,x,y}$ denote the $L^2$ spaces over $\R^N$, $\R_\omega\times\R^N$, $\R^N\times Y$ and $\R_\omega\times\R^N\times Y$. For $k\in\mathbb N$, $H^k_\nu(\R;Z)$ is the space of $h\in L^2_\nu(\R;Z)$ with $p^k\Lap h\in L^2(\R;Z)$, normed by $\|p^k\Lap h\|_{L^2(\R;Z)}$. Equivalently, $\partial_t^jh\in L^2_\nu(\R;Z)$ for $j\le k$. Since $|p|\ge\nu$, $(1+|p|)^k\Lap h\in L^2$ for $h\in H^k_\nu$. From now on, a hat denotes this transform in time; periodic Fourier coefficients keep their frequency argument $q$.

For a complex Hilbert space $Z$, define $H^{-1}_\nu(\R;Z)$ as the completion of $L^2_\nu(\R;Z)$ for the norm $\|p^{-1}\Lap h\|_{L^2_\omega(Z)}$. Equivalently, $h=\partial_t m$ distributionally for a unique $m\in L^2_\nu(\R;Z)$. The map $h\mapsto p^{-1}\widehat h$ extends to an isometry onto $L^2_\omega(Z)$.

We complexify $\Ho$ and keep the notation $\Hdual$ for its antidual, normed dually to $\|\cdot\|_{H^s}$; the pairing $\langle g,\varphi\rangle$ is antilinear in $\varphi$. A real functional $f\in \Hdual$ is extended antilinearly. Theorem~\ref{thm:strain} and Proposition~\ref{prop:elastic-realization} apply to complex fields, part by part.

\subsection{Periodic constitutive laws}
\begin{definition}[Periodic constitutive law]\label{def:memory-law}
Let $\nu_0\ge0$ and $0<\alpha\le\beta$. A periodic constitutive law with abscissa $\nu_0$ is a map $(y,p)\mapsto\A(y,p)\in L(\Sc)$, defined for $y\in\R^N$ and $\operatorname{Re}p>\nu_0$, with the following properties, where (H2) and (H3) hold for almost every $y$ and every $p$ in the indicated half-plane.
\begin{enumerate}
\item[(H1)] For each $p$, $y\mapsto\A(y,p)$ is measurable and $Y$-periodic. For almost every $y$, $p\mapsto\A(y,p)$ is holomorphic and $\A(y,\overline p)\,\overline F=\overline{\A(y,p)F}$.
\item[(H2)] $|\A(y,p)|\le\beta(1+|p|)$.
\item[(H3)] $\operatorname{Re}\bigl[\,\overline p\,\A(y,p)F:\overline F\,\bigr]\ge\alpha\operatorname{Re}p\,|F|^2$ for $F\in\Sc$.
\end{enumerate}
The class includes the purely elastic laws $\A(y,p)=\mathbb C(y)$, with $\mathbb C$ as in \eqref{eq:elastic-bounds}, which do not depend on $p$.
\end{definition}

We call (H3) the rotated coercivity condition: the form becomes coercive after multiplication by $\overline p$. In the language of evolutionary equations, Definition~\ref{def:memory-law} describes material laws in the sense of \cite{PicardMcGhee}, written in the Laplace variable, and (H3) plays the role of their positive definiteness condition. It yields the weighted resolvent estimates below. By (H1), (H2) and Cauchy's estimates on small discs, the difference quotients of $p\mapsto\A(\cdot,p)$ converge uniformly in $y$, so $p\mapsto\A(\cdot,p)$ is holomorphic with values in $L^\infty(Y;L(\Sc))$.

The second family in the next proposition extends the Prony description of scalar viscoelasticity, in which a relaxation modulus and its Laplace symbol are
\[
 G(t)=G_\infty+\sum_{j=1}^m G_j e^{-r_jt},
 \qquad
 p\widetilde G(p)=G_\infty+\sum_{j=1}^mG_j\frac{p}{p+r_j},
\]
with $G_\infty>0$, $G_j\ge0$ and $r_j>0$. In that family, $\mathbb C$ plays the role of $G_\infty$, the relaxation measure $\mathbb M_y$ replaces $\sum_jG_j\delta_{r_j}$, and $\mathbb V$ adds a viscous term without memory.

\begin{proposition}[Families of constitutive laws]\label{prop:memory-examples}
\begin{enumerate}
\item Let $\mathbb C,\mathbb D:\R^N\to L(\mathcal S)$ be measurable, periodic and bounded, with $\mathbb D(y)$ self-adjoint and $\mathbb D(y)E:E\ge c|E|^2$ for some $c>0$, and let $\gamma\in(0,1]$. With the principal branch, $\A(y,p)=\mathbb C(y)+p^\gamma\mathbb D(y)$ is a periodic constitutive law. One may take $\alpha=1$, any $\nu_0$ with $c\sin(\gamma\pi/2)\nu_0^\gamma\ge\|\mathbb C\|_\infty+1$, and any $\beta\ge\max\{1,\|\mathbb C\|_\infty+\|\mathbb D\|_\infty\}$.
\item Let $\mathbb C$ satisfy \eqref{eq:elastic-bounds}, let $\mathbb V:\R^N\to L(\mathcal S)$ be measurable, periodic and self-adjoint with $0\le\mathbb V(y)\le\beta I_{\mathcal S}$, and let $(\mathbb M_y)_{y\in\R^N}$ be positive, locally finite tensor-valued Borel measures on $(0,\infty)$, that is, countably additive on relatively compact Borel sets, with values in the positive self-adjoint maps of $\mathcal S$; in particular, $B\mapsto\mathbb M_y(B)E:E$ is a positive, locally finite Borel measure for every $E\in\mathcal S$. We write $\operatorname{Tr}\mathbb M_y$ for the positive scalar measure $B\mapsto\operatorname{Tr}\mathbb M_y(B)$. Assume that they are periodic in $y$, with $y\mapsto\mathbb M_y(B)$ measurable for every relatively compact Borel set $B\subset(0,\infty)$ and, for almost every $y$,
\[
 \int_{(0,\infty)}(1+r)^{-1}\operatorname{Tr}\mathbb M_y(dr)\le\beta .
\]
Then
\begin{equation}\label{eq:bernstein-law}
 \A(y,p)=\mathbb C(y)+p\,\mathbb V(y)+\int_{(0,\infty)}\frac{p}{p+r}\,\mathbb M_y(dr)
\end{equation}
is a periodic constitutive law with $\nu_0=0$, coercivity constant $\alpha$ in (H3), with $\alpha$ from \eqref{eq:elastic-bounds}, and growth constant $3\beta$. We call it a Bernstein law, since for every $E\in\mathcal S$ the function $\lambda\mapsto\A(y,\lambda)E:E$ is a complete Bernstein function on $(0,\infty)$ \cite[Theorem~6.2]{SSV}.
\item Let $\mathbb C$ and $\mathbb V$ be as in (2), and let $(\mathbb D_y)_{y\in\R^N}$ be finite positive tensor-valued Borel measures on $(0,1)$, periodic in $y$, with $y\mapsto\mathbb D_y(B)$ measurable for every Borel set $B$ and $\operatorname*{ess\,sup}_y\operatorname{Tr}\mathbb D_y((0,1))<\infty$. Then $\mathbb C(y)+p\,\mathbb V(y)+\int_{(0,1)}p^\gamma\,\mathbb D_y(d\gamma)$ is a Bernstein law, after enlarging $\beta$ if necessary. In particular, for $\gamma\in(0,1]$ and $\mathbb D$ measurable, periodic, bounded, self-adjoint and positive semidefinite, $\mathbb C(y)+p^\gamma\mathbb D(y)$ is a Bernstein law.
\end{enumerate}
\end{proposition}

\begin{proof}
(1) Write $p=|p|e^{i\vartheta}$ with $|\vartheta|<\pi/2$. Then $\operatorname{Re}(\overline p\,p^\gamma)=|p|^{1+\gamma}\cos((1-\gamma)\vartheta)\ge\sin(\gamma\pi/2)|p|^{1+\gamma}$. Hence
\[
 \operatorname{Re}\bigl[\overline p\,\A F:\overline F\bigr]
 \ge|p|\bigl(c\sin(\gamma\pi/2)|p|^\gamma-\|\mathbb C\|_\infty\bigr)|F|^2
 \ge\operatorname{Re}p\,|F|^2
\]
when $|p|\ge\operatorname{Re}p>\nu_0$. Boundedness of the coefficients implies (H2), and the principal branch provides holomorphy and conjugation symmetry in (H1).

(2) For $\operatorname{Re}p>0$ and $r>0$, $|p+r|^2=|p|^2+2r\operatorname{Re}p+r^2\ge\max(|p|,r)^2$, so $|p/(p+r)|\le\min(1,|p|/r)\le2(1+|p|)/(1+r)$, and the operator norm of the integral is at most $2\beta(1+|p|)$. This proves (H2) with constant $3\beta$. Next, $\operatorname{Re}[\overline p\,\mathbb CF:\overline F]=\operatorname{Re}p\,\mathbb CF:\overline F$, $\overline pp=|p|^2$, and $\operatorname{Re}(\overline pp/(p+r))=|p|^2(\operatorname{Re}p+r)/|p+r|^2\ge0$, which proves (H3). Holomorphy follows by differentiation under the integral sign, since $|r/(p+r)^2|\le r/(\operatorname{Re}p+r)^2\le C_{\operatorname{Re}p}(1+r)^{-1}$ locally uniformly. Measurability in $y$ follows from the measurability of $y\mapsto\mathbb M_y(B)$ by approximation of the integrand with simple functions.

(3) For $0<\gamma<1$,
\[
 p^\gamma=\frac{\sin(\pi\gamma)}{\pi}\int_0^\infty\frac{p}{p+r}\,r^{\gamma-1}\,dr .
\]
By Fubini's theorem, $\int_{(0,1)}p^\gamma\,\mathbb D_y(d\gamma)$ equals $\int_{(0,\infty)}\frac{p}{p+r}\,\mathbb M_y(dr)$ for the positive measure $\mathbb M_y(dr)=\bigl(\int_{(0,1)}\pi^{-1}\sin(\pi\gamma)r^{\gamma-1}\,\mathbb D_y(d\gamma)\bigr)dr$, which is locally finite, since $\pi^{-1}\sin(\pi\gamma)\,r^{\gamma-1}\le\max(1,r^{-1})$ for $\gamma\in(0,1)$ and $r>0$, and $\mathbb D_y$ is finite. Since $\int_0^\infty r^{\gamma-1}(1+r)^{-1}dr=\pi/\sin(\pi\gamma)$, we have $\int(1+r)^{-1}\operatorname{Tr}\mathbb M_y(dr)=\operatorname{Tr}\mathbb D_y((0,1))$, which is essentially bounded, so (2) applies. For the particular case, take $\mathbb D_y=\delta_\gamma\mathbb D(y)$ if $\gamma<1$, and $\mathbb V=\mathbb D$ if $\gamma=1$.
\end{proof}

This covers phases with different orders and continuous distributions of orders. The viscosity $\mathbb V$ and the measures $\mathbb M_y$ may vanish on some phases, which then respond elastically.

\subsection{Laplace-domain problems}
For $\operatorname{Re}p>\nu_0$ and $u,\varphi\in\Ho$, put
\[
 b_\eps(p;u,\varphi)=p^2\int_\Omega\rho(x/\eps)u\cdot\overline\varphi\,dx
 +\int_{\R^N}\A(x/\eps,p)e^su:\overline{e^s\varphi}\,dx .
\]
Let $\mathbb B(x,p)$ be measurable in $x$ with $\operatorname{Re}[\overline p\,\mathbb B(x,p)F:\overline F]\ge\alpha\operatorname{Re}p|F|^2$ and $\sup_x|\mathbb B(x,p)|<\infty$, and let $\varrho(x)$ be a measurable symmetric matrix field with $\rho_0\le\varrho\le\rho_1$ on $\Omega$; only these values enter the form. We use the same notation $b$ for the corresponding form with $\varrho$ and $\mathbb B$ in place of $\rho(x/\eps)$ and $\A(x/\eps,p)$.

\begin{lemma}[Well-posedness and estimates]\label{lem:laplace}
Let $b$ be $b_\eps$ or the form with $\varrho$ and $\mathbb B$ above. For $\operatorname{Re}p>\nu_0$ and $g\in \Hdual$ there is a unique $\widehat u\in\Ho$ with $b(p;\widehat u,\varphi)=\langle g,\varphi\rangle$ for all $\varphi\in\Ho$. It satisfies
\[
 \|e^s\widehat u\|_2\le\frac{C_{\Omega,s}|p|}{\alpha\operatorname{Re}p}\,\|g\|_{\Hdual},
 \qquad
 \|\widehat u\|_2\le\frac{C_{\Omega,s}}{\operatorname{Re}p\,(\alpha\rho_0)^{1/2}}\,\|g\|_{\Hdual} .
\]
The solution operator $g\mapsto\widehat u$ depends holomorphically on $p$ whenever $p\mapsto\mathbb B(\cdot,p)$ is holomorphic in $L^\infty$.
\end{lemma}

\begin{proof}
The form is bounded on $\Ho$, since $\|e^s\varphi\|_2\le\|\varphi\|_{H^s}$. By the coercivity assumptions,
\[
 \operatorname{Re}\bigl[\overline p\,b(p;u,u)\bigr]
 \ge\operatorname{Re}p\bigl(\rho_0|p|^2\|u\|_2^2+\alpha\|e^su\|_2^2\bigr)
 \ge\frac{\alpha\operatorname{Re}p}{C_{\Omega,s}^2}\|u\|_{H^s}^2 .
\]
The Lax--Milgram theorem applied to $\overline p\,b$ yields existence and uniqueness. Testing with $\widehat u$ leads to
\[
 \alpha\operatorname{Re}p\,\|e^s\widehat u\|_2^2
 \le |p|\,C_{\Omega,s}\|g\|_{\Hdual}\|e^s\widehat u\|_2 .
\]
This proves the strain estimate. Applying it on the right-hand side of
\[
 \rho_0\operatorname{Re}p\,|p|^2\|\widehat u\|_2^2
 \le |p|\,C_{\Omega,s}\|g\|_{\Hdual}\|e^s\widehat u\|_2
\]
proves the displacement estimate. If $p\mapsto\mathbb B(\cdot,p)$ is holomorphic in $L^\infty$, the operators associated with $b(p;\cdot,\cdot)$ form a holomorphic family of isomorphisms, and so do their inverses.
\end{proof}

\begin{definition}[Solution in the Fourier--Laplace domain]\label{def:causal}
Let $\nu>\nu_0$ and let $f\in H^1_\nu(\R;\Hdual)$ vanish on $(-\infty,0)$. The solution $u_\eps\in L^2_\nu(\R;\Ho)$ is defined by requiring that, for almost every $\omega$, $(\Lap u_\eps)(\omega)$ be the solution of Lemma~\ref{lem:laplace} with $p=\nu+i\omega$ and $g=(\Lap f)(\omega)$.
\end{definition}

Let $\mathcal R(p):\Hdual\to \Ho$ be the solution operator of Lemma~\ref{lem:laplace}. By (H1), $(\omega,x)\mapsto\A(x/\eps,\nu+i\omega)$ is measurable in $x$ and continuous in $\omega$, hence jointly measurable. Since $p\mapsto \mathcal R(p)$ is continuous in operator norm (Lemma~\ref{lem:laplace}), $\omega\mapsto\widehat u_\eps(\omega)$ is measurable. By Lemma~\ref{lem:laplace}, $u_\eps\in L^2_\nu(\R;\Ho)$ and $\partial_t u_\eps\in L^2_\nu(\R;L^2(\Omega))$. Define the microscopic stress by $\widehat\sigma_\eps=\A(x/\eps,p)e^s\widehat u_\eps$. By (H2), $p^{-1}\widehat\sigma_\eps\in L^2_\omega(L^2(\R^N;\mathcal S))$ since $(1+|p|)/|p|\le1+\nu^{-1}$. Fourier--Laplace inversion of the variational equation yields
\[
 \rho(x/\eps)\partial_t^2 u_\eps-\operatorname{div}^s\sigma_\eps=f
 \qquad\text{in }H^{-1}_\nu(\R;\Hdual).
\]
In the complexified spaces, $\langle\operatorname{div}^sT,\varphi\rangle=-\int_{\R^N}T:\overline{e^s\varphi}\,dx$ for $\varphi\in \Ho$. We write $\A(x/\eps,\partial_t)e^s u_\eps$ for the distribution with the prescribed transform. Conversely, if $u\in L^2_\nu(\R;\Ho)$ satisfies the identity above in place of $u_\eps$, each term being understood through its transform, then for almost every $\omega$ the transform $\widehat u(\omega)$ solves the problem of Lemma~\ref{lem:laplace} with $p=\nu+i\omega$ and $g=\widehat f(\omega)$; by the uniqueness in that lemma and the injectivity of the transform, $u=u_\eps$.

For the law $\mathbb C+p^\gamma\mathbb D$ the multiplier $p^\gamma$ represents the causal fractional derivative \cite{PicardMcGhee,Waurick}, agreeing with the Riemann--Liouville and Caputo derivatives on smooth causal histories of zero initial trace. For a Bernstein law the distributional stress has the following convolution representation, with ordinary time integrals for smooth histories,
\[
 \sigma_\eps(t)=\mathbb C e^su_\eps(t)+\mathbb V\partial_te^su_\eps(t)
 +\int_{(0,\infty)}\mathbb M_{x/\eps}(dr)\int_0^te^{-r(t-\tau)}\partial_\tau e^su_\eps(\tau)\,d\tau ,
\]
where $\mathbb C$ and $\mathbb V$ are evaluated at $x/\eps$. We call $\mathbb M_y$ the relaxation measure at $y$, its support the relaxation spectrum at $y$, the integral against it the \emph{hereditary term}, and $\mathbb V$ the viscosity tensor; it multiplies the current strain rate and so acts without memory.

\begin{lemma}[Causality, independence of the weight, and reality]\label{lem:causality}
The solution of Definition~\ref{def:causal} vanishes for $t<0$. It does not depend on the weight, among all $\nu>\nu_0$ with $f\in H^1_\nu(\R;\Hdual)$, and it is real when $f$ is real.
\end{lemma}

\begin{proof}
Since $f$ vanishes on $(-\infty,0)$ and $e^{-\nu t}f\in L^2$, the transform $\widehat f(p)=(2\pi)^{-1/2}\int_0^\infty e^{-pt}f(t)\,dt$ is defined and holomorphic on $\operatorname{Re}p>\nu$, and for $\operatorname{Re}p=\nu$ it is the transform of Definition~\ref{def:causal}. For $\operatorname{Re}p\ge\nu$ put $U(p)=\mathcal R(p)\widehat f(p)\in\Ho$.

We first bound the resolvent. Lemma~\ref{lem:laplace} and Lemma~\ref{lem:korn-poincare} give, for $\operatorname{Re}p\ge\nu$ and $g\in\Hdual$,
\[
 \|\mathcal R(p)g\|_{H^s}\le C_{\Omega,s}\|e^s\mathcal R(p)g\|_2\le\frac{C_{\Omega,s}^2|p|}{\alpha\operatorname{Re}p}\|g\|_{\Hdual},
 \qquad\text{hence}\qquad
 \Bigl\|\frac{\mathcal R(p)}{p}\Bigr\|\le\frac{C_{\Omega,s}^2}{\alpha\nu}=:C_\nu .
\]
Next we bound the data. As $f\in H^1_\nu$ vanishes on $(-\infty,0)$, $f$ is continuous with $f(0)=0$, and $\partial_tf$ also vanishes on $(-\infty,0)$. Integration by parts gives $p\widehat f(p)=\widehat{\partial_tf}(p)$ for $\operatorname{Re}p\ge\nu$. By Plancherel's theorem, for every $\mu\ge\nu$,
\[
 \int_\R\|(\mu+i\omega)\widehat f(\mu+i\omega)\|_{\Hdual}^2\,d\omega
 =\int_0^\infty e^{-2\mu t}\|\partial_tf(t)\|_{\Hdual}^2\,dt\le\|\partial_tf\|_{L^2_\nu}^2 .
\]
Combining the two bounds, with $U(p)=\bigl(\mathcal R(p)/p\bigr)\,p\widehat f(p)$,
\begin{equation}\label{eq:PW-bound}
 \sup_{\mu\ge\nu}\int_\R\|U(\mu+i\omega)\|_{H^s}^2\,d\omega\le C_\nu^2\|\partial_tf\|_{L^2_\nu}^2 .
\end{equation}

We now show that $U(\nu+h+i\cdot)\to U(\nu+i\cdot)$ in $L^2_\omega(\Ho)$ as $h\downarrow0$. Put $p=\nu+i\omega$ and $p_h=\nu+h+i\omega$. Then
\[
 U(p_h)-U(p)=\frac{\mathcal R(p_h)}{p_h}\bigl(p_h\widehat f(p_h)-p\widehat f(p)\bigr)+\Bigl(\frac{\mathcal R(p_h)}{p_h}-\frac{\mathcal R(p)}{p}\Bigr)p\widehat f(p).
\]
The $L^2_\omega$ norm of the first term is at most $C_\nu\|e^{-(\nu+h)t}\partial_tf-e^{-\nu t}\partial_tf\|_{L^2(\R;\Hdual)}$, by the resolvent bound and Plancherel's theorem. This tends to zero by dominated convergence, with majorant $4e^{-2\nu t}\|\partial_tf\|^2_{\Hdual}$. The second term tends to zero for every $\omega$, since $p\mapsto\mathcal R(p)/p$ is continuous in operator norm by Lemma~\ref{lem:laplace}. Its norm is bounded by $2C_\nu\|p\widehat f(p)\|_{\Hdual}\in L^2_\omega$, so it tends to zero in $L^2_\omega$ by dominated convergence.

We now prove causality. The function $U$ is holomorphic on $\operatorname{Re}p>\nu$ with values in $\Ho$, and it satisfies \eqref{eq:PW-bound}. By the Hilbert-space Paley--Wiener theorem \cite[Corollary~8.1.3]{SeifertEtAl}, there is $u\in\bigcap_{\mu>\nu}L^2_\mu(\R;\Ho)$ vanishing on $(-\infty,0)$ with $\widehat u(\mu+i\cdot)=U(\mu+i\cdot)$ for every $\mu>\nu$. Since $u=0$ on $(-\infty,0)$ and $e^{-2\mu t}\uparrow e^{-2\nu t}$ on $(0,\infty)$ as $\mu\downarrow\nu$, monotone convergence, Plancherel's theorem and \eqref{eq:PW-bound} give $u\in L^2_\nu(\R;\Ho)$ with $\|u\|_{L^2_\nu(\R;H^s)}\le C_\nu\|\partial_tf\|_{L^2_\nu}$. As $\mu\downarrow\nu$, $\widehat u(\mu+i\cdot)\to\widehat u(\nu+i\cdot)$ in $L^2_\omega(\Ho)$, by Plancherel's theorem and dominated convergence, and $U(\mu+i\cdot)\to U(\nu+i\cdot)$ by the previous paragraph. Thus $\Lap u=U(\nu+i\cdot)=\Lap u_\eps$, and $u_\eps=u$ vanishes for $t<0$.

Independence of the weight follows similarly. Let $\nu<\nu'$ be two admissible weights, with solutions $u$ and $u'$. Both are causal, and by the construction above, for every $\mu>\nu'$,
\[
 \widehat u(\mu+i\cdot)=\mathcal R(\mu+i\cdot)\widehat f(\mu+i\cdot)=\widehat{u'}(\mu+i\cdot).
\]
The transform with weight $\mu$ is injective on $L^2_\mu(\R;\Ho)$, so $u=u'$.

Let now $f$ be real, so that $\langle\widehat f(\overline p),\overline\varphi\rangle=\overline{\langle\widehat f(p),\varphi\rangle}$. By (H1) and since $\rho$ is real,
\[
 \overline{b_\eps(p;u,\varphi)}=\overline p^{\,2}\int_\Omega\rho(x/\eps)\overline u\cdot\varphi\,dx+\int_{\R^N}\A(x/\eps,\overline p)e^s\overline u:e^s\varphi\,dx=b_\eps(\overline p;\overline u,\overline\varphi).
\]
Taking $u=U(p)$, the field $\overline{U(p)}$ solves the problem at $\overline p$ with datum $\widehat f(\overline p)$. Uniqueness in Lemma~\ref{lem:laplace} gives $U(\overline p)=\overline{U(p)}$, that is, $(\Lap u_\eps)(-\omega)=\overline{(\Lap u_\eps)(\omega)}$. This Hermitian symmetry of the Fourier transform of $e^{-\nu t}u_\eps$ means that $u_\eps$ is real.
\end{proof}

\subsection{The cell problem with a complex parameter}
For $\operatorname{Re}p>\nu_0$ and $E\in\Sc$, let $\chi_E(p)\in\dot H^1_\#(Y;\CC^N)$ solve
\begin{equation}\label{eq:complex-cell}
 \int_Y\A(y,p)\bigl(E+e_y\chi_E(p)\bigr):\overline{e_y\varphi}\,dy=0
 \qquad\forall\,\varphi\in H^1_\#(Y;\CC^N),
\end{equation}
and define
\[
 \Ahom(p)E=\int_Y\A(y,p)\bigl(E+e_y\chi_E(p)\bigr)\,dy,\qquad
 \Abar(p)=\int_Y\A(y,p)\,dy .
\]

\begin{lemma}[Complex cell problem]\label{lem:complex-cell}
Problem \eqref{eq:complex-cell} has a unique solution, linear in $E$ and holomorphic in $p$, with $\chi_{\overline E}(\overline p)=\overline{\chi_E(p)}$. With $F_E=E+e_y\chi_E(p)$,
\begin{equation}\label{eq:complex-energy}
 \Ahom(p)E:\overline E=\int_Y\A(y,p)F_E:\overline{F_E}\,dy ,
\end{equation}
and $\Ahom$ and $\Abar$ are holomorphic and satisfy (H1) and (H3) in the variable $p$; $\Ahom$ need not satisfy (H2) (Remark~\ref{rem:symbol-growth}). If $\A(y,\lambda)$ is real and self-adjoint for real $\lambda>\nu_0$, then $\A(\cdot,\lambda)$ satisfies \eqref{eq:elastic-bounds} with constants $\alpha$ and $\beta(1+\lambda)$, by (H2) and (H3), and $\Ahom(\lambda)$ is the tensor of Definition~\ref{def:elastic-cell} for $\A(\cdot,\lambda)$.
\end{lemma}

\begin{proof}
By (H3) and the periodic Korn inequality \eqref{eq:periodic-korn} at $s=1$, $\overline p$ times the form in \eqref{eq:complex-cell} is coercive on $\dot H^1_\#(Y;\CC^N)$, with constant $\alpha\operatorname{Re}p/2$. Lax--Milgram yields existence, uniqueness and linearity. The associated operators form a holomorphic family of isomorphisms, so $\chi_E(p)$ is holomorphic. The symmetry follows from (H1) and uniqueness. Testing \eqref{eq:complex-cell} with $\varphi=\chi_E(p)$ proves \eqref{eq:complex-energy}. Since $e_y\chi_E$ has mean zero, $\|F_E\|_{L^2(Y)}^2=|E|^2+\|e_y\chi_E\|_{L^2(Y)}^2$. Hence \eqref{eq:complex-energy} and (H3) imply
\[
 \operatorname{Re}\bigl[\overline p\,\Ahom(p)E:\overline E\bigr]\ge\alpha\operatorname{Re}p\,\|F_E\|_{L^2(Y)}^2\ge\alpha\operatorname{Re}p\,|E|^2 .
\]
For $\Abar$, (H3) is averaged. The last assertion holds because the complex cell problem with real data has a real solution.
\end{proof}

\begin{remark}[Growth of the homogenized symbol]\label{rem:symbol-growth}
Put $\Pi_1=e_1\otimes e_1$ and $\Pi_2=e_2\otimes e_2$. On symmetric matrices define $J\Pi_2=\Pi_1$, $J\Pi_1=-\Pi_2$, and let $J$ vanish on the orthogonal complement of $\{\Pi_1,\Pi_2\}$ in $\mathcal S$. Let $\zeta(y_1)$ take the values $1$ and $-1$ on equal half-periods. The symbol $\A(y,p)=I+p\,\zeta(y_1)J$ satisfies (H1)--(H3) with $\nu_0=0$. Indeed, $J^*=-J$, so
\[
 \operatorname{Re}\bigl[\bar p\,\A(y,p)F:\overline F\bigr]
       =(\operatorname{Re}p)|F|^2.
\]
For macroscopic strain $\Pi_2$, set $F=\Pi_2-p\zeta \Pi_1$. Then $F-\Pi_2=e_y(h e_1)$, where $h$ is the mean-zero periodic primitive of $-p\zeta$. Its stress is the constant $(1+p^2)\Pi_2$, which verifies the cell equation. Hence $\Ahom(p)\Pi_2=(1+p^2)\Pi_2$, so the effective modulus in the direction $\Pi_2$ is $1+p^2$. Thus homogenization can increase the growth of the symbol, and (H2) is not preserved; Proposition~\ref{prop:bernstein-structure} shows that Bernstein laws are preserved. Theorem~\ref{thm:dynamic} does not use (H2) for $\Ahom$: the bound on $\sigma_0$ follows from weak lower semicontinuity, and the effective law $\widehat\sigma_0=\Ahom(p)e^s\widehat u_0$ is understood through the Fourier--Laplace transform. In this example, a strain component $\phi\,\Pi_2$ contributes $(\phi+\partial_t^2\phi)\,\Pi_2$ to the interior stress, with the time derivative understood distributionally.
\end{remark}

\subsection{Homogenization at a fixed Laplace parameter}\label{sec:fixed-p}
For $\operatorname{Re}p>\nu_0$, let $b_0(p;\cdot,\cdot)$ be the form with $\varrho=\mathbf 1_\Omega\overline\rho$ and $\mathbb B=\mathbf 1_\Omega\Ahom(p)+\mathbf 1_{\Omega^c}\Abar(p)$. By Lemma~\ref{lem:complex-cell} it satisfies the assumptions of Lemma~\ref{lem:laplace}, and Lemma~\ref{lem:causality} applies to $b_0$ with the same proof. We denote by $u_0$ the solution of Definition~\ref{def:causal} with $b_0$ in place of $b_\eps$.

\begin{proposition}\label{prop:fixed-p}
Let $\operatorname{Re}p>\nu_0$, $g\in \Hdual$, for each $\eps>0$ let $\widehat u_\eps\in\Ho$ solve $b_\eps(p;\widehat u_\eps,\cdot)=\langle g,\cdot\rangle$, and let $\widehat u_0\in\Ho$ solve $b_0(p;\widehat u_0,\cdot)=\langle g,\cdot\rangle$. Then, as $\eps\to0$, the family $(\widehat u_\eps)_{\eps>0}$ converges to $\widehat u_0$ weakly in $\Ho$ and strongly in $L^2$. Moreover, $\|e^s(\widehat u_\eps-\widehat u_0)\|_{L^2(\Omega^c)}\to0$, and the family $(e^s\widehat u_\eps)_{\eps>0}$ converges strongly two-scale to $F_0$, defined by
\[
 F_0(x,y)=e^s\widehat u_0(x)+\mathbf 1_\Omega(x)\,e_y\chi_{e^s\widehat u_0(x)}(p)(y)
 \qquad\text{for a.e. }(x,y)\in\R^N\times Y.
\]
The stresses $\A(x/\eps,p)e^s\widehat u_\eps$ converge strongly two-scale to $\A(\cdot,p)F_0$ and weakly in $L^2(\R^N;\Sc)$ to $\bigl(\mathbf 1_\Omega\Ahom(p)+\mathbf 1_{\Omega^c}\Abar(p)\bigr)e^s\widehat u_0$, and, for every $\phi\in L^\infty(\R^N)$,
\[
 \int_{\R^N}\phi\,\A(x/\eps,p)e^s\widehat u_\eps:\overline{e^s\widehat u_\eps}\,dx
 \to\int_\Omega\phi\,\Ahom(p)e^s\widehat u_0:\overline{e^s\widehat u_0}\,dx
 +\int_{\Omega^c}\phi\,\Abar(p)e^s\widehat u_0:\overline{e^s\widehat u_0}\,dx .
\]
\end{proposition}

\begin{proof}
By Lemma~\ref{lem:laplace} and Lemma~\ref{lem:korn-poincare}, for every $\eps>0$,
\[
 \|\widehat u_\eps\|_{H^s}\le C_{\Omega,s}\|e^s\widehat u_\eps\|_2\le\frac{C_{\Omega,s}^2|p|}{\alpha\operatorname{Re}p}\|g\|_{\Hdual} .
\]
Let $(\eps_n)_{n\in\mathbb N}$ be a sequence tending to zero. By this bound, the compact embedding of $\Ho$ in $L^2$ \cite[Theorem~7.1]{DiNezzaPalatucciValdinoci}, used as in the proof of Theorem~\ref{thm:strain}, Theorem~\ref{thm:two-scale-compactness}, Theorem~\ref{thm:strain} and \eqref{eq:periodic-iso}, there are a subsequence, not relabeled, $v\in\Ho$ and $\eta\in L^2(\Omega;\dot H^1_\#(Y;\CC^N))$ such that, writing $\eps$ for $\eps_n$,
\[
 \widehat u_\eps\rightharpoonup v\ \text{in }\Ho,\qquad \widehat u_\eps\to v\ \text{in }L^2,\qquad
 e^s\widehat u_\eps\twoweak F_v:=e^sv+\mathbf 1_\Omega e_y\eta .
\]

We pass to the limit in the equation with oscillating test functions. Let $\varphi_0\in C_c^\infty(\Omega;\CC^N)$, let $\psi=\sum_{q}b_q(x)e^{iq\cdot y}$ be a finite sum with $q\ne0$ and $b_q\in C_c^\infty(\Omega;\CC^N)$, and put
\[
 \varphi_\eps=\varphi_0+\eps^s\psi(x,x/\eps)\in C_c^\infty(\Omega;\CC^N),\qquad
 F_\varphi=e^s\varphi_0+\mathbf 1_\Omega e^s_y\psi .
\]
By \eqref{eq:realization-error} and \eqref{eq:test-norm}, $e^s\varphi_\eps\twostrong F_\varphi$, so the norms $\|e^s\varphi_\eps\|_2$ converge and $(\varphi_\eps)_{\eps>0}$ is bounded in $\Ho$ by Lemma~\ref{lem:korn-poincare}. Since also $\|\varphi_\eps-\varphi_0\|_2\le\eps^s\sum_q\|b_q\|_2$, we get $\varphi_\eps\rightharpoonup\varphi_0$ in $\Ho$. For the inertial term,
\[
\begin{aligned}
 \int_\Omega\rho(x/\eps)\widehat u_\eps\cdot\overline{\varphi_\eps}\,dx-\int_\Omega\overline\rho\,v\cdot\overline{\varphi_0}\,dx
 &=\int_\Omega\rho(x/\eps)(\widehat u_\eps-v)\cdot\overline{\varphi_\eps}\,dx+\int_\Omega\rho(x/\eps)v\cdot\overline{(\varphi_\eps-\varphi_0)}\,dx\\
 &\quad+\int_\Omega\bigl(\rho(x/\eps)-\overline\rho\bigr)v\cdot\overline{\varphi_0}\,dx .
\end{aligned}
\]
The first two terms are bounded by $\rho_1\|\widehat u_\eps-v\|_2\|\varphi_\eps\|_2$ and $\rho_1\|v\|_2\|\varphi_\eps-\varphi_0\|_2$, which tend to zero. The third tends to zero by \eqref{eq:periodic-averaging}, applied entrywise with $a=v_i\overline{\varphi_{0,k}}\in L^1$. For the elastic term, write $\A^{\mathsf T}$ for the transpose of $\A$ for the bilinear product. Since $\overline{e^s\varphi_\eps}\twostrong\overline{F_\varphi}$, Lemma~\ref{lem:products}(2) with $a=\A(\cdot,p)^{\mathsf T}$ gives $\A(x/\eps,p)^{\mathsf T}\overline{e^s\varphi_\eps}\twostrong\A(\cdot,p)^{\mathsf T}\overline{F_\varphi}$, and Lemma~\ref{lem:products}(1) gives
\[
 \int_{\R^N}\A(x/\eps,p)e^s\widehat u_\eps:\overline{e^s\varphi_\eps}\,dx
 =\int_{\R^N}e^s\widehat u_\eps:\A(x/\eps,p)^{\mathsf T}\overline{e^s\varphi_\eps}\,dx
 \to\int_{\R^N}\int_Y\A(y,p)F_v:\overline{F_\varphi}\,dy\,dx .
\]
Since $\langle g,\varphi_\eps\rangle\to\langle g,\varphi_0\rangle$, the equation $b_\eps(p;\widehat u_\eps,\varphi_\eps)=\langle g,\varphi_\eps\rangle$ yields
\begin{equation}\label{eq:fixed-p-limit}
 p^2\!\int_\Omega\overline\rho\,v\cdot\overline{\varphi_0}\,dx
 +\int_{\R^N}\!\!\int_Y\A(y,p)\bigl(e^sv+\mathbf 1_\Omega e_y\eta\bigr):
 \overline{\bigl(e^s\varphi_0+\mathbf 1_\Omega e_y^s\psi\bigr)}\,dy\,dx
 =\langle g,\varphi_0\rangle .
\end{equation}

We now identify $\eta$. By \eqref{eq:periodic-iso}, $e^s_y\psi=e_y\zeta$ with $\zeta=(-\Delta_y)^{(s-1)/2}\psi$, and $\zeta$ ranges over all finite sums $\sum_{q\ne0}a_q(x)e^{iq\cdot y}$ with $a_q\in C_c^\infty(\Omega;\CC^N)$. Let $(\zeta_k)_{k\in\mathbb N}$ be the trigonometric polynomials with nonzero frequencies and coefficients in $\mathbb Q+i\mathbb Q$; they are dense in $\dot H^1_\#(Y;\CC^N)$. Taking $\varphi_0=0$ and $\zeta(x,y)=a(x)\zeta_k(y)$ in \eqref{eq:fixed-p-limit} gives
\[
 \int_\Omega\overline{a(x)}\,\Phi_k(x)\,dx=0\quad\forall\,a\in C_c^\infty(\Omega),
 \qquad
 \Phi_k(x)=\int_Y\A(y,p)\bigl(e^sv(x)+e_y\eta(x,y)\bigr):\overline{e_y\zeta_k(y)}\,dy .
\]
Since $\Phi_k\in L^1_\mathrm{loc}(\Omega)$, there is a null set $\mathcal N\subset\Omega$ with $\Phi_k(x)=0$ for every $k$ and every $x\in\Omega\setminus\mathcal N$. For such $x$, density of $(\zeta_k)$ and continuity of the form show that $\eta(x,\cdot)$ solves \eqref{eq:complex-cell} with $E=e^sv(x)$. By uniqueness in Lemma~\ref{lem:complex-cell}, $\eta(x,\cdot)=\chi_{e^sv(x)}(p)$.

We next identify $v$. Taking $\psi=0$ in \eqref{eq:fixed-p-limit} and using $\int_Y\A(y,p)(E+e_y\chi_E(p))\,dy=\Ahom(p)E$ on $\Omega$ and $\int_Y\A(y,p)\,dy=\Abar(p)$ on $\Omega^c$, we obtain
\[
 p^2\!\int_\Omega\overline\rho\,v\cdot\overline{\varphi_0}\,dx+\int_\Omega\Ahom(p)e^sv:\overline{e^s\varphi_0}\,dx+\int_{\Omega^c}\Abar(p)e^sv:\overline{e^s\varphi_0}\,dx=\langle g,\varphi_0\rangle ,
\]
that is, $b_0(p;v,\varphi_0)=\langle g,\varphi_0\rangle$. Both sides are continuous on $\Ho$ and $C_c^\infty(\Omega;\CC^N)$ is dense in $\Ho$, so this holds for every $\varphi_0\in\Ho$, and $v=\widehat u_0$ by uniqueness in Lemma~\ref{lem:laplace}. The limits $v=\widehat u_0$ and $F_v=F_0$ do not depend on the sequence $(\eps_n)$. The whole family therefore satisfies $\widehat u_\eps\rightharpoonup\widehat u_0$ in $\Ho$, $\widehat u_\eps\to\widehat u_0$ in $L^2$ and $e^s\widehat u_\eps\twoweak F_0$.

It remains to prove the strong convergences. Let $\widehat c_\eps$ be the realization of Proposition~\ref{prop:elastic-realization} for the pair $(\widehat u_0,w)$ with $w=(-\Delta_y)^{(1-s)/2}\chi_{e^s\widehat u_0(x)}(p)$, applied to real and imaginary parts, and put
\[
 \widehat z_\eps=\widehat u_0+\widehat c_\eps,\qquad d_\eps=\widehat u_\eps-\widehat z_\eps .
\]
By Proposition~\ref{prop:elastic-realization} and \eqref{eq:periodic-iso}, $e^s\widehat z_\eps\twostrong F_0$, $\widehat c_\eps\rightharpoonup0$ in $\Ho$ and $\widehat c_\eps\to0$ in $L^2$. Hence $d_\eps\rightharpoonup0$ in $\Ho$, $d_\eps\to0$ in $L^2$, and $e^sd_\eps\twoweak F_0-F_0=0$. Since $\widehat u_\eps$ solves the equation,
\[
 b_\eps(p;d_\eps,d_\eps)=\langle g,d_\eps\rangle-b_\eps(p;\widehat z_\eps,d_\eps).
\]
Multiplying by $\overline p$, taking real parts and using the coercivity estimate in the proof of Lemma~\ref{lem:laplace}, we get
\[
 \alpha\operatorname{Re}p\,\|e^sd_\eps\|_2^2\le
 \operatorname{Re}\bigl[\overline p\,\langle g,d_\eps\rangle\bigr]
 -\operatorname{Re}\bigl[\overline p\,b_\eps(p;\widehat z_\eps,d_\eps)\bigr].
\]
The first term tends to zero since $d_\eps\rightharpoonup0$. In the second,
\[
 |p|^2\Bigl|\int_\Omega\rho(x/\eps)\widehat z_\eps\cdot\overline{d_\eps}\,dx\Bigr|\le\rho_1|p|^2\|\widehat z_\eps\|_2\|d_\eps\|_2\to0,
\]
and $\int_{\R^N}\A(x/\eps,p)e^s\widehat z_\eps:\overline{e^sd_\eps}\,dx\to0$ by Lemma~\ref{lem:products}(1), since $\A(x/\eps,p)e^s\widehat z_\eps\twostrong\A(\cdot,p)F_0$ and $\overline{e^sd_\eps}\twoweak0$. Therefore $\|e^sd_\eps\|_2\to0$. Since $e^s\widehat u_\eps=e^s\widehat z_\eps+e^sd_\eps$, this gives $e^s\widehat u_\eps\twostrong F_0$, and
\[
 \|e^s(\widehat u_\eps-\widehat u_0)\|_{L^2(\Omega^c)}\le\|e^sd_\eps\|_2+\|\grads\widehat c_\eps\|_{L^2(\Omega^c)}\to0 .
\]
Finally, Lemma~\ref{lem:products}(2) gives $\A(x/\eps,p)e^s\widehat u_\eps\twostrong\A(\cdot,p)F_0$, and, by Proposition~\ref{prop:two-scale-basic}(1), the weak limit in $L^2(\R^N;\Sc)$ is $\int_Y\A(y,p)F_0\,dy$, which equals $\Ahom(p)e^s\widehat u_0$ on $\Omega$, where $F_0=e^s\widehat u_0+e_y\chi_{e^s\widehat u_0}(p)$, and $\Abar(p)e^s\widehat u_0$ on $\Omega^c$, where $F_0=e^s\widehat u_0$. For $\phi\in L^\infty(\R^N)$, $\phi\,\overline{e^s\widehat u_\eps}\twoweak\phi\,\overline{F_0}$, since $\phi T$ is a test for every test $T$. Lemma~\ref{lem:products}(1) gives
\[
 \int_{\R^N}\phi\,\A(x/\eps,p)e^s\widehat u_\eps:\overline{e^s\widehat u_\eps}\,dx\to\int_{\R^N}\phi(x)\int_Y\A(y,p)F_0:\overline{F_0}\,dy\,dx ,
\]
and the right-hand side is identified by \eqref{eq:complex-energy} with $E=e^s\widehat u_0(x)$ for $x\in\Omega$, and by the definition of $\Abar(p)$ for $x\in\Omega^c$.
\end{proof}

\subsection{Convergence of the evolution and correctors}
\begin{definition}[Dynamic corrector]\label{def:dynamic-corrector}
Fix $\nu>\nu_0$. For the homogenized displacement $u_0$ and $p=\nu+i\omega$, let
\[
 w(\omega,x,\cdot)=(-\Delta_y)^{(1-s)/2}
     \chi_{e^s\widehat u_0(\omega,x)}(p),\qquad x\in\Omega .
\]
A candidate corrector for this profile is the inverse Fourier--Laplace transform of
\[
 \widehat c_\eps(\omega,x)=\eps^s W_{j(\eps)}(\omega,x,x/\eps),
 \qquad j(\eps)\to\infty ,
\]
where the approximants $W_j$ are finite sums of nonzero periodic Fourier modes with amplitudes in $C_c^\infty(\R_\omega\times\Omega;\CC^N)$, extended by zero in $x$, converging to $w$ in $L^2(\R_\omega\times\Omega;\dot H^s_\#(Y;\CC^N))$, a space that contains $w$ by the proof of Theorem~\ref{thm:dynamic}. For a real load, $\widehat u_0(-\omega)=\overline{\widehat u_0(\omega)}$ and Lemma~\ref{lem:complex-cell} imply $w(-\omega)=\overline{w(\omega)}$, and we impose $W_j(-\omega)=\overline{W_j(\omega)}$. We write $Z_{\eps,k}=\eps^sW_k(\omega,x,x/\eps)$ for the fixed-$k$ realizations. The diagonal $j(\eps)$ is required to satisfy $\widehat c_\eps\to0$ in $L^2_{\omega,x}$; the proof of Theorem~\ref{thm:dynamic} selects a diagonal along which, in addition, the corrector estimate holds, and we call the result a dynamic corrector. The imposed symmetry makes the correctors real. Since the amplitudes have compact support in $\omega$, a nonzero corrector cannot vanish for $t<0$; Theorem~\ref{thm:dynamic} also provides the causal truncations $\mathbf 1_{t>0}c_\eps$.
\end{definition}
\begin{proof}[Proof of the convergence assertions of Theorem~\ref{thm:dynamic}]
Put $\Phi(\omega)=\|\widehat f(\omega)\|_{\Hdual}$ and $p=\nu+i\omega$. Since $\operatorname{Re}p=\nu$, Lemma~\ref{lem:laplace}, applied to $b_\eps$ and to $b_0$, gives for almost every $\omega$ and every $\eps\ge0$
\begin{equation}\label{eq:dyn-bounds}
 \|\widehat u_\eps(\omega)\|_2\le C_1\Phi(\omega),\qquad
 \|e^s\widehat u_\eps(\omega)\|_2\le C_2|p|\Phi(\omega),\qquad
 C_1=\frac{C_{\Omega,s}}{\nu(\alpha\rho_0)^{1/2}},\quad C_2=\frac{C_{\Omega,s}}{\alpha\nu} .
\end{equation}
Since $f\in H^1_\nu(\R;\Hdual)$ and $|p|\ge\nu$, both $\Phi$ and $|p|\Phi$ belong to $L^2_\omega$. By Proposition~\ref{prop:fixed-p}, for almost every $\omega$,
\[
 \|\widehat u_\eps(\omega)-\widehat u_0(\omega)\|_2\to0,\qquad
 \|e^s(\widehat u_\eps-\widehat u_0)(\omega)\|_{L^2(\Omega^c)}\to0 .
\]
By \eqref{eq:dyn-bounds}, the three functions
\[
 \|\widehat u_\eps-\widehat u_0\|_2,\qquad
 |p|\,\|\widehat u_\eps-\widehat u_0\|_2,\qquad
 \|e^s(\widehat u_\eps-\widehat u_0)\|_{L^2(\Omega^c)}
\]
are bounded by $2C_1\Phi$, $2C_1|p|\Phi$ and $2C_2|p|\Phi$, which belong to $L^2_\omega$, and all three tend to zero almost everywhere. Dominated convergence and Plancherel's theorem give $u_\eps\to u_0$ in $L^2_\nu(\R;L^2(\Omega))$, $\partial_tu_\eps\to\partial_tu_0$ in $L^2_\nu(\R;L^2(\Omega))$, and $e^su_\eps\to e^su_0$ in $L^2_\nu(\R;L^2(\Omega^c;\mathcal S))$. By \eqref{eq:dyn-bounds} and Lemma~\ref{lem:korn-poincare}, $(u_\eps)$ is bounded in $L^2_\nu(\R;\Ho)$; since its only possible weak limit is the strong $L^2$ limit $u_0$, $u_\eps\rightharpoonup u_0$ in $L^2_\nu(\R;\Ho)$.

Let $S=\mathbf 1_\Omega e_y^sw$ with $w$ from Definition~\ref{def:dynamic-corrector}, and let $F_0=e^s\widehat u_0+S$. Holomorphic dependence of each cell solution for a basis of $\Sc$ implies measurability of $w$. Since $e^s\widehat u_0$ does not depend on $y$ and $\int_YS\,dy=0$, the cross term vanishes and
\[
 \|F_0(\omega)\|_{L^2_{x,y}}^2=\|e^s\widehat u_0(\omega)\|_{L^2_x}^2+\|S(\omega)\|_{L^2_{x,y}}^2 .
\]
Since $e^s\widehat u_\eps(\omega)\twoweak F_0(\omega)$ by Proposition~\ref{prop:fixed-p}, Proposition~\ref{prop:two-scale-basic}(1) and \eqref{eq:dyn-bounds} give $\|F_0(\omega)\|_{L^2_{x,y}}\le C_2|p|\Phi(\omega)$. The same bound therefore holds for $\|S(\omega)\|_{L^2_{x,y}}$. The periodic Korn inequality \eqref{eq:periodic-korn} gives
\[
 \|w(\omega)\|_{L^2(\Omega;\dot H^s_\#)}^2\le2\|S(\omega)\|^2_{L^2_{x,y}},
\]
so $w\in L^2_{\omega,x}(\dot H^s_\#)$. Choose $W_j\to w$ as in the definition by density, imposing reality by averaging $W_j(\omega)$ with $\overline{W_j(-\omega)}$. Write $S_j=\mathbf 1_\Omega e_y^s W_j$. For each fixed $j$, \eqref{eq:realization-error} and periodic averaging yield strong two-scale convergence $e^s Z_{\eps,j}(\omega)\twostrong S_j(\omega)$ and, by \eqref{eq:test-bound} and \eqref{eq:realization-error}, the bound $\|e^sZ_{\eps,j}(\omega)\|_{L^2_x}\le\ell_j(\omega)$ for $0<\eps\le1$, where, with $W_j=\sum_qb_{j,q}(\omega,x)e^{iq\cdot y}$,
\[
 \ell_j(\omega)=\|S_j(\omega)\|_{L^2(\Omega;C_\#(Y))}+C_s\sum_{q\ne0}|q|^{s-1}\|\nabla_xb_{j,q}(\omega)\|_2 .
\]
The function $\ell_j$ is bounded and has compact support. Also $\|Z_{\eps,j}\|_{L^2_{\omega,x}}\to0$.

Fix $j$. For almost every $\omega$, $e^s\widehat u_\eps(\omega)\twostrong F_0(\omega)$ by Proposition~\ref{prop:fixed-p}; the field $e^s\widehat u_0(\omega)$ does not depend on $y$, so it is a test and $e^s\widehat u_0(\omega)\twostrong e^s\widehat u_0(\omega)$ by Lemma~\ref{lem:admissible}; and $e^sZ_{\eps,j}(\omega)\twostrong S_j(\omega)$. Strong two-scale convergence is preserved under sums (Lemma~\ref{lem:products}(1)), so
\[
 \|e^s(\widehat u_\eps-\widehat u_0-Z_{\eps,j})(\omega)\|_{L^2_x}^2\to\|F_0-e^s\widehat u_0-S_j\|_{L^2_{x,y}}^2=\|(S-S_j)(\omega)\|_{L^2_{x,y}}^2 .
\]
By \eqref{eq:dyn-bounds}, the left-hand side is bounded by $(2C_2|p|\Phi+\ell_j)^2\in L^1_\omega$, and dominated convergence yields
\[
 \lim_{\eps\to0}\|e^s(\widehat u_\eps-\widehat u_0-Z_{\eps,j})\|_{L^2_{\omega,x}}
   =\|S-S_j\|_{L^2_{\omega,x,y}} .
\]
For fixed $j,k$ and almost every $\omega$, $Z_{\eps,j}-Z_{\eps,k}$ is the fixed-profile realization of $W_j-W_k$, so \eqref{eq:realization-error} and \eqref{eq:test-norm} give $e^s(Z_{\eps,j}-Z_{\eps,k})(\omega)\twostrong(S_j-S_k)(\omega)$, and in particular $\|e^s(Z_{\eps,j}-Z_{\eps,k})(\omega)\|_{L^2_x}\to\|(S_j-S_k)(\omega)\|_{L^2_{x,y}}$. These norms are bounded by $\ell_j+\ell_k$, which is bounded with compact support in $\omega$, and dominated convergence gives $\|e^s(Z_{\eps,j}-Z_{\eps,k})\|_{L^2_{\omega,x}}\to\|S_j-S_k\|_{L^2_{\omega,x,y}}$.

We choose the diagonal from the profiles only. Put
\[
 a_{\eps,j}=\|Z_{\eps,j}\|_{L^2_{\omega,x}}+\max_{k\le j}\Bigl(\|e^s(Z_{\eps,j}-Z_{\eps,k})\|_{L^2_{\omega,x}}-\|S_j-S_k\|_{L^2_{\omega,x,y}}\Bigr)_+ .
\]
By the preceding limits, $a_{\eps,j}\to0$ as $\eps\to0$ for every $j$. Lemma~\ref{lem:diagonal} gives $j(\eps)\to\infty$ with $a_{\eps,j(\eps)}\to0$, and we set $\widehat c_\eps=Z_{\eps,j(\eps)}$. For fixed $k$ and $\eps$ small enough, $j(\eps)\ge k$, hence
\[
 \|e^s(\widehat c_\eps-Z_{\eps,k})\|_{L^2_{\omega,x}}\le\|S_{j(\eps)}-S_k\|_{L^2_{\omega,x,y}}+a_{\eps,j(\eps)},
\]
whose limit is $\|S-S_k\|_{L^2_{\omega,x,y}}$, since $S_j\to S$. By the triangle inequality with this fixed $k$,
\[
 \limsup_{\eps\to0}
 \|e^s(\widehat u_\eps-\widehat u_0-\widehat c_\eps)\|_{L^2_{\omega,x}}
 \le 2\|S-S_k\|_{L^2_{\omega,x,y}}\longrightarrow0 .
\]
Lemma~\ref{lem:korn-poincare} and Plancherel's theorem then prove the strong corrector estimate. The correctors converge strongly to zero in $L^2_\nu(\R;L^2)$, since $\|\widehat c_\eps\|_{L^2_{\omega,x}}\le a_{\eps,j(\eps)}$. With $d_\eps=u_\eps-u_0-c_\eps$, we have $\|e^s\widehat c_\eps\|_{L^2_{\omega,x}}\le\|e^s\widehat d_\eps\|_{L^2_{\omega,x}}+2C_2\||p|\Phi\|_{L^2_\omega}$, so Lemma~\ref{lem:korn-poincare} bounds $c_\eps$ in $L^2_\nu(\R;\Ho)$ for small $\eps$, which yields the claimed weak convergence. Since $u_\eps-u_0$ vanishes for $t<0$,
\[
 \|u_\eps-u_0-\mathbf 1_{t>0}c_\eps\|_{L^2_\nu(\R;H^s)}\le\|u_\eps-u_0-c_\eps\|_{L^2_\nu(\R;H^s)} .
\]
Multiplication by $\mathbf 1_{t>0}$ is a contraction on $L^2_\nu(\R;\Ho)$ and on $L^2_\nu(\R;L^2)$, so the truncations are real, causal, converge weakly to zero in $L^2_\nu(\R;\Ho)$ and strongly in $L^2_\nu(\R;L^2)$.

For the stresses, fix $\omega$ in the set of full measure on which Proposition~\ref{prop:fixed-p} applies with $g=\widehat f(\omega)$. By that proposition, $\widehat\sigma_\eps(\omega)\rightharpoonup\widehat\sigma_0(\omega)$ weakly in $L^2(\R^N;\Sc)$. By (H2), \eqref{eq:dyn-bounds} and weak lower semicontinuity,
\[
 \|p^{-1}\widehat\sigma_\eps(\omega)\|_{L^2(\R^N)}+
 \|p^{-1}\widehat\sigma_0(\omega)\|_{L^2(\R^N)}
 \le2\beta\frac{1+|p|}{|p|}C_2|p|\Phi(\omega)=2\beta C_2(1+|p|)\Phi(\omega),
\]
and the right-hand side belongs to $L^2_\omega$. For $G\in L^2_\omega(L^2(\R^N;\mathcal S))$,
\[
 \int_\R\bigl\langle p^{-1}(\widehat\sigma_\eps-\widehat\sigma_0)(\omega),G(\omega)\bigr\rangle_{L^2(\R^N)}\,d\omega\to0
\]
by dominated convergence, since the integrand tends to zero for almost every $\omega$ and is bounded by $2\beta C_2(1+|p|)\Phi\|G(\omega)\|_2\in L^1_\omega$. As $h\mapsto p^{-1}\widehat h$ is an isometry from $H^{-1}_\nu$ onto $L^2_\omega$, this is the weak convergence $\sigma_\eps\rightharpoonup\sigma_0$ in $H^{-1}_\nu(\R;L^2(\R^N;\mathcal S))$. If $f\in H^2_\nu(\R;\Hdual)$, then $|p|(1+|p|)\Phi\in L^2_\omega$, the same argument without the factor $p^{-1}$ applies, and Plancherel's theorem gives weak convergence in $L^2_\nu(\R;L^2(\R^N;\mathcal S))$.

For almost every $\omega$, $\widehat u_0(\omega)$ satisfies
\[
 p^2\int_\Omega\overline\rho\,\widehat u_0\cdot\overline\varphi\,dx+\int_{\R^N}\widehat\sigma_0:\overline{e^s\varphi}\,dx=\langle\widehat f(\omega),\varphi\rangle\qquad\forall\,\varphi\in\Ho .
\]
By \eqref{eq:dyn-bounds}, $p^{-1}\cdot p^2\widehat u_0=p\widehat u_0\in L^2_\omega(L^2(\Omega))$, and $p^{-1}\widehat\sigma_0\in L^2_\omega(L^2(\R^N;\mathcal S))$. Hence $\overline\rho\,\partial_t^2u_0$ and $\operatorname{div}^s\sigma_0$ belong to $H^{-1}_\nu(\R;\Hdual)$, and inverting the transform gives $\overline\rho\,\partial_t^2u_0-\operatorname{div}^s\sigma_0=f$ in $H^{-1}_\nu(\R;\Hdual)$. The effective displacement $u_0$ is causal by Lemma~\ref{lem:causality} applied to $b_0$.
\end{proof}

\begin{proposition}[Integrated kinetic energy]\label{prop:kinetic}
Under the assumptions of Theorem~\ref{thm:dynamic}, as $\eps\to0$,
\[
 \int_\R e^{-2\nu t}\int_\Omega
 \rho(x/\eps)\partial_tu_\eps\cdot \partial_tu_\eps\,dx\,dt
 \longrightarrow
 \int_\R e^{-2\nu t}\int_\Omega
 \overline\rho \partial_tu_0\cdot \partial_tu_0\,dx\,dt.
\]
\end{proposition}
\begin{proof}
The bound $\rho\le\rho_1$ and the strong convergence of the velocities (Theorem~\ref{thm:dynamic}) give
\[
\begin{aligned}
 &\left|\int_\R e^{-2\nu t}\int_\Omega
 \bigl[\rho(x/\eps)\partial_tu_\eps\cdot \partial_tu_\eps-\rho(x/\eps)\partial_tu_0\cdot \partial_tu_0\bigr]\,dx\,dt\right|\\
 &\qquad\le\rho_1\|\partial_tu_\eps-\partial_tu_0\|_{L^2_\nu(L^2(\Omega))}
 \bigl(\|\partial_tu_\eps\|_{L^2_\nu(L^2(\Omega))}+\|\partial_tu_0\|_{L^2_\nu(L^2(\Omega))}\bigr),
\end{aligned}
\]
and the right-hand side tends to zero. For each matrix entry, apply periodic averaging to the $L^1(\Omega)$ function $\int_\R e^{-2\nu t}(\partial_tu_0)_i(t,x)(\partial_tu_0)_j(t,x)\,dt$. Summing the entries proves the energy limit.
\end{proof}

\subsection{Stress reconstruction and square-integrable loads}
\begin{proposition}[Stress reconstruction]\label{prop:stress-reconstruction}
Under the assumptions of Theorem~\ref{thm:dynamic}, let $c_\eps$ be the dynamic corrector of that theorem and define the reconstructed stress by
\[
 \widehat\sigma_\eps^\mathrm{rec}(\omega,x)
 =\A(x/\eps,p)e^s(\widehat u_0+\widehat c_\eps)(\omega,x),
 \qquad p=\nu+i\omega .
\]
It satisfies
\[
 \|\sigma_\eps-\sigma_\eps^\mathrm{rec}\|_{H^{-1}_\nu(\R;L^2(\R^N;\mathcal S))}\longrightarrow0.
\]
If $f\in H^2_\nu(\R;\Hdual)$, the finite Fourier sums $W_j$ and the diagonal of Definition~\ref{def:dynamic-corrector} can be chosen so that the corrector $c_\eps$ satisfies the conclusions of Theorem~\ref{thm:dynamic} and, in addition,
\[
 \|\sigma_\eps-\sigma_\eps^\mathrm{rec}\|_{L^2_\nu(\R;L^2(\R^N;\mathcal S))}\longrightarrow0.
\]
On the exterior, one can omit the corrector:
\[
 \|\sigma_\eps-\A(x/\eps,\partial_t)e^su_0\|_{H^{-1}_\nu(\R;L^2(\Omega^c;\mathcal S))}\longrightarrow0,
\]
and, if $f\in H^2_\nu(\R;\Hdual)$, also $\|\sigma_\eps-\A(x/\eps,\partial_t)e^su_0\|_{L^2_\nu(\R;L^2(\Omega^c;\mathcal S))}\to0$.
\end{proposition}
\begin{proof}
We use the notation of the proof of Theorem~\ref{thm:dynamic}, in particular $\Phi$, $C_2$, the bounds \eqref{eq:dyn-bounds}, $S$, $W_j$, $S_j$, $Z_{\eps,j}$ and $\ell_j$. Write $d_\eps=u_\eps-u_0-c_\eps$. For almost every $\omega$, by definition of the two stresses and by (H2),
\[
 \widehat\sigma_\eps-\widehat\sigma_\eps^\mathrm{rec}=\A(x/\eps,p)e^s\widehat d_\eps,
 \qquad
 \|(\widehat\sigma_\eps-\widehat\sigma_\eps^\mathrm{rec})(\omega)\|_{L^2(\R^N)}\le\beta(1+|p|)\|e^s\widehat d_\eps(\omega)\|_{L^2(\R^N)} .
\]
Since $|p|\ge\nu$, we have $(1+|p|)/|p|\le1+\nu^{-1}$. Integrating in $\omega$ and using $\|e^s\varphi\|_2\le\|\varphi\|_{H^s}$, we obtain
\[
 \|p^{-1}(\widehat\sigma_\eps-\widehat\sigma_\eps^\mathrm{rec})\|_{L^2_{\omega,x}}
 \le\beta(1+\nu^{-1})\|e^s\widehat d_\eps\|_{L^2_{\omega,x}}
 \le\beta(1+\nu^{-1})\|d_\eps\|_{L^2_\nu(\R;H^s)}\longrightarrow0
\]
by Theorem~\ref{thm:dynamic}. Since $p^{-1}\widehat\sigma_\eps\in L^2_\omega(L^2(\R^N;\mathcal S))$, this also shows that the reconstructed stress belongs to $H^{-1}_\nu(\R;L^2(\R^N;\mathcal S))$, and it proves the first assertion.

For the second assertion, let $f\in H^2_\nu(\R;\Hdual)$, so that $|p|^2\Phi\in L^2_\omega$. By the proof of Theorem~\ref{thm:dynamic}, $\|S(\omega)\|_{L^2_{x,y}}\le C_2|p|\Phi(\omega)$, and by \eqref{eq:periodic-korn},
\[
 \||p|w(\omega)\|_{L^2(\Omega;\dot H^s_\#)}^2\le2|p|^2\|S(\omega)\|_{L^2_{x,y}}^2\le2C_2^2|p|^4\Phi(\omega)^2 ,
\]
so $|p|w\in L^2_{\omega,x}(\dot H^s_\#)$. By truncation in $\omega$ and in the periodic frequencies, and by density of smooth compactly supported amplitudes, we choose the finite Fourier sums $W_j$ of Definition~\ref{def:dynamic-corrector}, with the conjugation symmetry, such that $\||p|(w-W_j)\|_{L^2_{\omega,x}(\dot H^s_\#)}\to0$. By \eqref{eq:periodic-iso}, and since taking the symmetric part does not increase the norm,
\[
 \||p|(S-S_j)\|_{L^2_{\omega,x,y}}\le\||p|(w-W_j)\|_{L^2_{\omega,x}(\dot H^s_\#)}\to0 .
\]

For fixed $j$ and almost every $\omega$, the proof of Theorem~\ref{thm:dynamic} gives
\[
 |p|^2\|e^s(\widehat u_\eps-\widehat u_0-Z_{\eps,j})(\omega)\|_{L^2_x}^2\to|p|^2\|(S-S_j)(\omega)\|_{L^2_{x,y}}^2 ,
\]
and the left-hand side is bounded by $|p|^2(2C_2|p|\Phi+\ell_j)^2$. This majorant belongs to $L^1_\omega$, since $|p|^2\Phi\in L^2_\omega$ and $\ell_j$ is bounded with compact support. Similarly, for fixed $j,k$, the squared weighted norm of $e^s(Z_{\eps,j}-Z_{\eps,k})(\omega)$ tends to $|p|^2\|(S_j-S_k)(\omega)\|^2_{L^2_{x,y}}$, with the majorant $|p|^2(\ell_j+\ell_k)^2$, which is bounded with compact support. Dominated convergence gives
\[
 \lim_{\eps\to0}\||p|e^s(\widehat u_\eps-\widehat u_0-Z_{\eps,j})\|_{L^2_{\omega,x}}=\||p|(S-S_j)\|_{L^2_{\omega,x,y}},
\]
\[
 \lim_{\eps\to0}\||p|e^s(Z_{\eps,j}-Z_{\eps,k})\|_{L^2_{\omega,x}}=\||p|(S_j-S_k)\|_{L^2_{\omega,x,y}} .
\]
Also, $\||p|Z_{\eps,j}\|_{L^2_{\omega,x}}\le\eps^s\||p|W_j\|_{L^2_\omega(L^2(\Omega;C_\#(Y)))}\to0$.

We then apply Lemma~\ref{lem:diagonal} to
\[
 a_{\eps,j}=\||p|Z_{\eps,j}\|_{L^2_{\omega,x}}+\max_{k\le j}\Bigl(\||p|e^s(Z_{\eps,j}-Z_{\eps,k})\|_{L^2_{\omega,x}}-\||p|(S_j-S_k)\|_{L^2_{\omega,x,y}}\Bigr)_+ ,
\]
which tends to zero as $\eps\to0$ for every $j$ by the weighted limits above, and set $\widehat c_\eps=Z_{\eps,j(\eps)}$. For fixed $k$ and $\eps$ small enough, $j(\eps)\ge k$, and the triangle inequality gives
\[
 \||p|e^s\widehat d_\eps\|_{L^2_{\omega,x}}
 \le\||p|e^s(\widehat u_\eps-\widehat u_0-Z_{\eps,k})\|_{L^2_{\omega,x}}+\||p|(S_{j(\eps)}-S_k)\|_{L^2_{\omega,x,y}}+a_{\eps,j(\eps)} ,
\]
hence $\limsup_{\eps\to0}\||p|e^s\widehat d_\eps\|_{L^2_{\omega,x}}\le2\||p|(S-S_k)\|_{L^2_{\omega,x,y}}$, which tends to zero as $k\to\infty$. Since $\nu\le|p|$, every norm above dominates $\nu$ times the corresponding unweighted norm, so this diagonal also satisfies the conclusions of Theorem~\ref{thm:dynamic}. By (H2) and $1+|p|\le(1+\nu^{-1})|p|$,
\[
 \|\widehat\sigma_\eps-\widehat\sigma_\eps^\mathrm{rec}\|_{L^2_{\omega,x}}
 \le\beta(1+\nu^{-1})\||p|e^s\widehat d_\eps\|_{L^2_{\omega,x}}\longrightarrow0 ,
\]
and Plancherel's theorem gives the $L^2_\nu$ assertion.

It remains to treat the exterior. On $\Omega^c$, the transform of $\sigma_\eps-\A(x/\eps,\partial_t)e^su_0$ is $\A(x/\eps,p)e^s(\widehat u_\eps-\widehat u_0)$, and by (H2)
\[
 \|p^{-1}\A(x/\eps,p)e^s(\widehat u_\eps-\widehat u_0)(\omega)\|_{L^2(\Omega^c)}
 \le\beta(1+\nu^{-1})\|e^s(\widehat u_\eps-\widehat u_0)(\omega)\|_{L^2(\Omega^c)} .
\]
The right-hand side tends to zero for almost every $\omega$ by Proposition~\ref{prop:fixed-p}, and it is bounded by $2\beta(1+\nu^{-1})C_2|p|\Phi\in L^2_\omega$, by \eqref{eq:dyn-bounds}. Dominated convergence gives the $H^{-1}_\nu$ assertion on $\Omega^c$. If $f\in H^2_\nu(\R;\Hdual)$, the same argument without the factor $p^{-1}$ uses the majorant $2\beta(1+\nu^{-1})C_2|p|^2\Phi\in L^2_\omega$ and gives the $L^2_\nu$ assertion on $\Omega^c$.
\end{proof}

The first assertion of Proposition~\ref{prop:stress-reconstruction} also holds for the causal truncations $\mathbf 1_{t>0}c_\eps$, with the same proof, since the strain error decreases under truncation. The truncation can create a jump at $t=0$, so the second assertion uses the corrector without truncation.

\begin{corollary}[Spatially square-integrable loads]\label{cor:L2-loads}
Let $\nu>\nu_0$, and let $f\in L^2_\nu(\R;L^2(\Omega))$ be real-valued and vanish for $t<0$. Then Definition~\ref{def:causal} extends to $f$, the solution is causal, and the displacement, exterior strain and corrector assertions of Theorem~\ref{thm:dynamic} hold. The stresses converge weakly in $H^{-1}_\nu(\R;L^2(\R^N;\mathcal S))$, and in $L^2_\nu(\R;L^2(\R^N;\mathcal S))$ if $f\in H^1_\nu(\R;L^2(\Omega))$. Proposition~\ref{prop:kinetic} and the $H^{-1}_\nu$ assertions of Proposition~\ref{prop:stress-reconstruction} hold for such loads. The $L^2_\nu$ assertions of Proposition~\ref{prop:stress-reconstruction}, on $\R^N$ and on $\Omega^c$, hold if $f\in H^1_\nu(\R;L^2(\Omega))$, which replaces the assumption $f\in H^2_\nu(\R;\Hdual)$.
\end{corollary}

\begin{proof}
We first improve the estimates of Lemma~\ref{lem:laplace} for $g\in L^2(\Omega;\CC^N)$, regarded as an element of $\Hdual$ through $\langle g,\varphi\rangle=\int_\Omega g\cdot\overline\varphi\,dx$. Let $\operatorname{Re}p\ge\nu$, and let $\widehat u$ solve $b(p;\widehat u,\cdot)=\langle g,\cdot\rangle$, where $b$ is $b_\eps$ or $b_0$. Taking $\varphi=\widehat u$, multiplying by $\overline p$ and using the coercivity in the proof of Lemma~\ref{lem:laplace} and $|\langle g,\widehat u\rangle|\le\|g\|_2\|\widehat u\|_2$, we get
\[
 \nu\bigl(\rho_0|p|^2\|\widehat u\|_2^2+\alpha\|e^s\widehat u\|_2^2\bigr)
 \le\operatorname{Re}\bigl[\overline p\,b(p;\widehat u,\widehat u)\bigr]
 =\operatorname{Re}\bigl[\overline p\,\langle g,\widehat u\rangle\bigr]
 \le|p|\,\|g\|_2\|\widehat u\|_2 .
\]
Keeping the first term on the left gives $\rho_0\nu|p|^2\|\widehat u\|_2^2\le|p|\,\|g\|_2\|\widehat u\|_2$. Inserting the resulting bound into the second term gives $\alpha\nu\|e^s\widehat u\|_2^2\le|p|\,\|g\|_2\|\widehat u\|_2\le\|g\|_2^2/(\rho_0\nu)$. Hence, with Lemma~\ref{lem:korn-poincare},
\begin{equation}\label{eq:L2-load-bounds}
 |p|\,\|\widehat u\|_2\le C_3\|g\|_2,\qquad
 \|e^s\widehat u\|_2\le C_4\|g\|_2,\qquad
 \|\widehat u\|_{H^s}\le C_{\Omega,s}C_4\|g\|_2,
\end{equation}
with $C_3=1/(\rho_0\nu)$ and $C_4=1/(\nu(\alpha\rho_0)^{1/2})$.

We next extend Definition~\ref{def:causal}. For $f\in L^2_\nu(\R;L^2(\Omega))$, put $\widehat u_\eps(\omega)=\mathcal R(p)\widehat f(\omega)$. By \eqref{eq:L2-load-bounds}, $\|\widehat u_\eps(\omega)\|_{H^s}\le C_{\Omega,s}C_4\|\widehat f(\omega)\|_2$, so $u_\eps\in L^2_\nu(\R;\Ho)$. Lemma~\ref{lem:causality} holds with the same proof, in which $\mathcal R(p)/p$ and $p\widehat f(p)$ are replaced by $\mathcal R(p)$ and $\widehat f(p)$. The uniform bound \eqref{eq:PW-bound} becomes
\[
 \sup_{\mu\ge\nu}\int_\R\|U(\mu+i\omega)\|_{H^s}^2\,d\omega\le C_{\Omega,s}^2C_4^2\|f\|_{L^2_\nu(\R;L^2(\Omega))}^2 ,
\]
and the convergence on the boundary line uses $e^{-(\nu+h)t}f\to e^{-\nu t}f$ in $L^2(\R;L^2(\Omega))$. This gives causality, independence of the weight and reality of the solution.

For the limit, we rerun the proofs of Theorem~\ref{thm:dynamic} and Propositions~\ref{prop:kinetic} and \ref{prop:stress-reconstruction}, with the bounds \eqref{eq:dyn-bounds} replaced by \eqref{eq:L2-load-bounds}. Concretely, with $\Psi(\omega)=\|\widehat f(\omega)\|_{L^2(\Omega)}\in L^2_\omega$, the majorants become:
\begin{itemize}\renewcommand{\labelitemi}{\raisebox{0.2ex}{\scriptsize$\bullet$}}
\item $2C_3\nu^{-1}\Psi$ for $\|\widehat u_\eps-\widehat u_0\|_2$, and $2C_3\Psi$ for $|p|\,\|\widehat u_\eps-\widehat u_0\|_2$;
\item $2C_4\Psi$ for the strain errors, in particular on $\Omega^c$, and $\|S(\omega)\|_{L^2_{x,y}}\le C_4\Psi(\omega)$ for the profile;
\item $2\beta(1+\nu^{-1})C_4\Psi$ for $p^{-1}(\widehat\sigma_\eps-\widehat\sigma_0)$, which belongs to $L^2_\omega$;
\item $2\beta(1+|p|)C_4\Psi$ for $\widehat\sigma_\eps-\widehat\sigma_0$, which belongs to $L^2_\omega$ when $f\in H^1_\nu(\R;L^2(\Omega))$.
\end{itemize}
The pointwise limits are those of Proposition~\ref{prop:fixed-p}, since $L^2(\Omega)\subset\Hdual$. All majorants of the first three kinds belong to $L^2_\omega$ for $f\in L^2_\nu(\R;L^2(\Omega))$, so the displacement, velocity, exterior strain, corrector and $H^{-1}_\nu$ stress assertions hold, and so does Proposition~\ref{prop:kinetic}. The balance law follows as before, since $p\widehat u_0\in L^2_\omega(L^2(\Omega))$ by \eqref{eq:L2-load-bounds}. If $f\in H^1_\nu(\R;L^2(\Omega))$, the last majorant belongs to $L^2_\omega$, which gives weak stress convergence in $L^2_\nu(\R;L^2(\R^N;\mathcal S))$. In the proof of Proposition~\ref{prop:stress-reconstruction}, $\||p|w(\omega)\|_{L^2(\Omega;\dot H^s_\#)}\le2^{1/2}C_4|p|\Psi(\omega)\in L^2_\omega$, and the weighted majorants $|p|(2C_4\Psi+\ell_j)$ belong to $L^2_\omega$, which gives its $L^2_\nu$ assertions on $\R^N$ and on $\Omega^c$ in this case.
\end{proof}

\section{Structure of the effective constitutive laws}\label{sec:structure}
Throughout this section, $\A$ is a Bernstein law \eqref{eq:bernstein-law}. Theorem~\ref{thm:structure} follows from Propositions~\ref{prop:bernstein-structure} and \ref{prop:eff-visc} and Theorem~\ref{thm:memory-criterion}.

\subsection{Spectral representation and effective viscosity}
\begin{proposition}\label{prop:bernstein-structure}
Let $\A$ be a Bernstein law \eqref{eq:bernstein-law}. The homogenized symbol $\Ahom$ extends holomorphically to the slit plane $\CC\setminus(-\infty,0]$, and there are a self-adjoint $\mathbb V_*$ with $0\le\mathbb V_*\le\overline{\mathbb V}$ and a positive, locally finite tensor-valued Borel measure $\mathbb M_\mathrm{int}$ on $(0,\infty)$ with $\int(1+r)^{-1}\operatorname{Tr}\mathbb M_\mathrm{int}(dr)<\infty$, such that, for every $p\in\CC\setminus(-\infty,0]$,
\[
 \Ahom(p)=\mathbb C^\mathrm{hom}+p\,\mathbb V_*+\int_{(0,\infty)}\frac{p}{p+r}\,\mathbb M_\mathrm{int}(dr),
\]
where $\mathbb C^\mathrm{hom}$ is the tensor of Definition~\ref{def:elastic-cell} for $\mathbb C$. The exterior law is $\Abar(p)=\overline{\mathbb C}+p\overline{\mathbb V}+\int\frac{p}{p+r}\overline{\mathbb M}(dr)$, where $\overline{\mathbb M}$ is the positive, locally finite tensor-valued measure with $\overline{\mathbb M}(B)=\int_Y\mathbb M_y(B)\,dy$ for relatively compact Borel sets $B\subset(0,\infty)$. For $\lambda>0$, $\Abar(\lambda)-\Ahom(\lambda)\ge0$. By the above representation, $\Ahom$ is itself a Bernstein law, with constant data $\mathbb C^\mathrm{hom}$, $\mathbb V_*$ and $\mathbb M_\mathrm{int}$, after enlarging $\beta$ if necessary. The data $\mathbb V_*$ and $\mathbb M_\mathrm{int}$ are unique.
\end{proposition}

\begin{proof}
Formula \eqref{eq:bernstein-law} defines $\A(y,p)$ for $p\in\CC\setminus(-\infty,0]$. Write $p=|p|e^{i\vartheta}$ with $|\vartheta|<\pi$, and let $F\in\Sc$.

We first bound the denominators. We have $|p+r|^2=|p|^2+2r|p|\cos\vartheta+r^2$. If $\cos\vartheta\ge0$, then $|p+r|^2\ge|p|^2+r^2$. If $\cos\vartheta<0$, then $2r|p|\le|p|^2+r^2$ gives $2r|p|\cos\vartheta\ge(|p|^2+r^2)\cos\vartheta$, hence $|p+r|^2\ge(1+\cos\vartheta)(|p|^2+r^2)=2\cos^2(\vartheta/2)(|p|^2+r^2)$. In both cases, since $(|p|+r)^2\le2(|p|^2+r^2)$,
\[
 |p+r|^2\ge\cos^2(\vartheta/2)\,(|p|^2+r^2)\ge c_p^2(1+r)^2,
 \qquad c_p=2^{-1/2}\cos(\vartheta/2)\min(1,|p|).
\]
Since $|\vartheta|<\pi$, the constant $c_p$ is positive and locally uniform on $\CC\setminus(-\infty,0]$. Hence $|p/(p+r)|\le|p|c_p^{-1}(1+r)^{-1}$ and $|\partial_p(p/(p+r))|=r|p+r|^{-2}\le c_p^{-2}(1+r)^{-1}$. Since $\int(1+r)^{-1}\operatorname{Tr}\mathbb M_y(dr)\le\beta$, the tensor $\A(\cdot,p)$ is bounded, and differentiation under the integral shows that it is holomorphic on $\CC\setminus(-\infty,0]$ with values in $L^\infty(Y;L(\Sc))$.

We next prove sector coercivity. Let $\vartheta\ge0$; the case $\vartheta<0$ is symmetric. For $r>0$, $\arg(p+r)\in[0,\vartheta]$, so $\arg(p/(p+r))\in[0,\vartheta]$ and $|\arg(p/(p+r))-\vartheta/2|\le\vartheta/2<\pi/2$. Since $\mathbb C$, $\mathbb V$ and $\mathbb M_y$ are real and self-adjoint, $\mathbb CF:\overline F$, $\mathbb VF:\overline F$ and $\mathbb M_y(B)F:\overline F$ are real and nonnegative, and term by term
\[
\begin{aligned}
 \operatorname{Re}\bigl[e^{-i\vartheta/2}\mathbb CF:\overline F\bigr]&=\cos(\vartheta/2)\,\mathbb CF:\overline F\ge\alpha\cos(\vartheta/2)|F|^2,\\
 \operatorname{Re}\bigl[e^{-i\vartheta/2}p\,\mathbb VF:\overline F\bigr]&=|p|\cos(\vartheta/2)\,\mathbb VF:\overline F\ge0,\\
 \operatorname{Re}\Bigl[e^{-i\vartheta/2}\frac p{p+r}\Bigr]&=\Bigl|\frac p{p+r}\Bigr|\cos\Bigl(\arg\frac p{p+r}-\frac\vartheta2\Bigr)\ge0 .
\end{aligned}
\]
Integrating the last line against $\mathbb M_y(dr)F:\overline F$ and adding,
\[
 \operatorname{Re}\bigl[e^{-i\vartheta/2}\A(y,p)F:\overline F\bigr]\ge\alpha\cos(\vartheta/2)|F|^2 .
\]

As in Lemma~\ref{lem:complex-cell}, the cell problem is uniquely solvable there, and $\Ahom$ is holomorphic on $\CC\setminus(-\infty,0]$, with \eqref{eq:complex-energy} still valid.

For real $E\in\mathcal S$ put $Q_E(p)=\Ahom(p)E:E$. If $\operatorname{Im}p>0$, then $\operatorname{Im}(p/(p+r))=r\operatorname{Im}p/|p+r|^2\ge0$, and \eqref{eq:complex-energy} gives
\[
 \operatorname{Im}Q_E(p)=\int_Y\Bigl(\operatorname{Im}p\,\mathbb VF_E:\overline{F_E}
 +\int\frac{r\operatorname{Im}p}{|p+r|^2}\,\mathbb M_y(dr)F_E:\overline{F_E}\Bigr)dy\ge0 .
\]
We study $Q_E$ on $(0,\infty)$; in this step, $\|\cdot\|_2$ denotes the norm of $L^2(Y)$. For $\lambda>0$, $\A(y,\lambda)\ge\mathbb C(y)$ is a real self-adjoint tensor bounded below by $\alpha$, so $Q_E(\lambda)\ge\alpha|E|^2$. For $0<\lambda\le1$ and $r>0$ we have $\lambda r\le\lambda+2r$, that is, $\lambda/(\lambda+r)\le2/(1+r)$. Hence, for almost every $y$,
\[
 |\A(y,\lambda)-\mathbb C(y)|\le\lambda\|\mathbb V\|_\infty+\int_{(0,\infty)}\frac{\lambda}{\lambda+r}\operatorname{Tr}\mathbb M_y(dr)\longrightarrow0\qquad(\lambda\downarrow0)
\]
by dominated convergence with the majorant $2(1+r)^{-1}$, and $\|\A(\cdot,\lambda)\|_\infty\le \beta_0:=\|\mathbb C\|_\infty+\|\mathbb V\|_\infty+2\beta$ for $0<\lambda\le1$. Let $\chi^{\mathbb C}_E$ be the cell corrector of $\mathbb C$, and put $\delta_\lambda=\chi_E(\lambda)-\chi_E^{\mathbb C}$, $F_E(\lambda)=E+e_y\chi_E(\lambda)$ and $F_E^{\mathbb C}=E+e_y\chi_E^{\mathbb C}$. Subtracting the two cell equations gives
\[
 \int_Y\A(y,\lambda)e_y\delta_\lambda:e_y\varphi\,dy=-\int_Y\bigl(\A(y,\lambda)-\mathbb C(y)\bigr)F_E^{\mathbb C}:e_y\varphi\,dy
 \qquad\forall\,\varphi\in H^1_\#(Y;\R^N).
\]
Testing with $\varphi=\delta_\lambda$ and using the Cauchy--Schwarz inequality,
\[
 \alpha\|e_y\delta_\lambda\|_2\le\|(\A(\cdot,\lambda)-\mathbb C)F_E^{\mathbb C}\|_2\longrightarrow0,
\]
by dominated convergence with the majorant $(\beta_0+\|\mathbb C\|_\infty)^2|F_E^{\mathbb C}|^2\in L^1(Y)$. By \eqref{eq:complex-energy} for real $\lambda$, the symmetric representation \eqref{eq:sym-rep} of $\mathbb C^\mathrm{hom}$, and the symmetry of $\A(y,\lambda)$,
\[
 Q_E(\lambda)-\mathbb C^\mathrm{hom}E:E=\int_Y\A(y,\lambda)\bigl(F_E(\lambda)-F_E^{\mathbb C}\bigr):\bigl(F_E(\lambda)+F_E^{\mathbb C}\bigr)\,dy+\int_Y\bigl(\A(y,\lambda)-\mathbb C\bigr)F_E^{\mathbb C}:F_E^{\mathbb C}\,dy .
\]
The first integral is bounded by $\beta_0\|e_y\delta_\lambda\|_2\bigl(\|F_E(\lambda)\|_2+\|F_E^{\mathbb C}\|_2\bigr)$, and $\|F_E(\lambda)\|_2\le\|F_E^{\mathbb C}\|_2+\|e_y\delta_\lambda\|_2$ is bounded. The second tends to zero by dominated convergence. This gives $Q_E(0+)=\mathbb C^\mathrm{hom}E:E$. The function $Q_E$ is nonnegative on $(0,\infty)$, has a holomorphic continuation to $\CC\setminus(-\infty,0]$ with $\operatorname{Im}p\cdot\operatorname{Im}Q_E(p)\ge0$ (by the identity above and $Q_E(\overline p)=\overline{Q_E(p)}$), and has a finite limit $Q_E(0+)$. Hence $Q_E$ has the representation
\[
 Q_E(p)=a_E+b_Ep+\int_{(0,\infty)}\frac{p}{p+r}\,\mu_E(dr),\qquad
 a_E=Q_E(0+),\quad b_E=\lim_{\lambda\to\infty}\frac{Q_E(\lambda)}{\lambda}\ge0,
\]
with a positive measure $\mu_E$ satisfying $\int(1+r)^{-1}\mu_E(dr)<\infty$, and the triple $(a_E,b_E,\mu_E)$ is unique, $\mu_E$ being recovered by the inversion formula (6.6) of \cite{SSV}; see \cite[Theorem~6.2, (v)$\Rightarrow$(vi), Corollary~6.3 and Remark~6.4]{SSV}. Functions of this form are the complete Bernstein functions.

Define the finite measures $\tilde\mu_E(dr)=(1+r)^{-1}\mu_E(dr)$. Their masses are $\tilde\mu_E((0,\infty))=Q_E(1)-a_E-b_E\le Q_E(1)\le \|\A(\cdot,1)\|_\infty |E|^2$, using the zero trial field. Since $Q_{E+D}+Q_{E-D}$ and $2Q_E+2Q_D$ are the same complete Bernstein function, and the representing triple of a sum is the sum of the triples, uniqueness implies $\mu_{E+D}+\mu_{E-D}=2\mu_E+2\mu_D$ and the same identity for $b_E$; moreover $\mu_{tE}=t^2\mu_E$ and $b_{tE}=t^2b_E$. Fix a Borel set $B$ and let $\phi(E)$ denote $b_E$ or $\tilde\mu_E(B)$. Then, for $E,D\in\mathcal S$ and $t\in\R$,
\[
 \phi(E+D)+\phi(E-D)=2\phi(E)+2\phi(D),\qquad\phi(tE)=t^2\phi(E),\qquad0\le\phi(E)\le \beta_1|E|^2,
\]
with $\beta_1=\|\A(\cdot,1)\|_\infty$. Put
\[
 \Phi(E,D)=\tfrac14\bigl(\phi(E+D)-\phi(E-D)\bigr).
\]
Then $\Phi(E,E)=\tfrac14\phi(2E)=\phi(E)$, and $\Phi$ is symmetric since $\phi(-X)=\phi(X)$. By the Jordan--von Neumann argument, the parallelogram identity implies $\Phi(E_1+E_2,D)=\Phi(E_1,D)+\Phi(E_2,D)$, so $\Phi(\cdot,D)$ is $\mathbb Q$-linear. Also, $|\Phi(E,D)|\le\tfrac14\bigl(\phi(E+D)+\phi(E-D)\bigr)\le\tfrac12\beta_1(|E|^2+|D|^2)$, so $\Phi(\cdot,D)$ is bounded on the unit ball, hence continuous, hence $\R$-linear. Thus $\Phi$ is a symmetric bilinear form with diagonal $\phi\ge0$, and there is a unique self-adjoint positive semidefinite tensor $\mathbb P$ with $\Phi(E,D)=\mathbb PE:D$. For $\phi(E)=b_E$ this defines $\mathbb V_*$, with $\mathbb V_*E:E=b_E$. For $\phi(E)=\tilde\mu_E(B)$ it defines $\mathbb T(B)$, with $\mathbb T(B)E:E=\tilde\mu_E(B)$. Since $\mathbb T(B)E:D=\tfrac14\bigl(\tilde\mu_{E+D}(B)-\tilde\mu_{E-D}(B)\bigr)$ is a difference of finite measures in $B$, each entry of $\mathbb T$ is countably additive, and $\mathbb T$ is a finite positive tensor-valued measure. Set $\mathbb M_\mathrm{int}(dr)=(1+r)\mathbb T(dr)$. This positive, locally finite tensor measure has finite weighted trace and recovers every $\mu_E$ by contraction with $E$.

Symmetry of $\Ahom(p)$ follows from the bilinear identity $\Ahom(p)E:D=\int_Y\A(E+e_y\chi_E):(D+e_y\chi_D)\,dy$, obtained by testing \eqref{eq:complex-cell} for $E$ with $\overline{\chi_D}$. Both sides of the asserted formula are holomorphic on $\CC\setminus(-\infty,0]$, the right-hand side by the bound $|p/(p+r)|\le|p|c_p^{-1}(1+r)^{-1}$; for real $E$ and $D=E$ they agree on $(0,\infty)$, hence on the slit plane. They are symmetric bilinear in $(E,D)$, so by polarization and complex linearity they coincide, which proves the formula for $\Ahom(p)$.

We turn to the exterior law. The measures $\mathbb T_y(dr)=(1+r)^{-1}\mathbb M_y(dr)$ are finite and positive, with $\operatorname{Tr}\mathbb T_y((0,\infty))\le\beta$. The map $y\mapsto\mathbb T_y(B)$ is measurable for relatively compact Borel sets $B$, since on such a set $(1+r)^{-1}$ is a uniform limit of simple functions built on Borel subsets of $B$ and $\operatorname{Tr}\mathbb M_y(B)$ is essentially bounded. The relatively compact Borel sets form a class closed under finite intersections that generates the Borel sets of $(0,\infty)$, with $(0,\infty)=\bigcup_n[1/n,n]$; since the measures $\mathbb T_y$ are finite, the monotone class theorem extends measurability to every Borel set $B$, and hence to $y\mapsto\int g\,d\mathbb T_y$ for bounded Borel $g$. Thus $\overline{\mathbb T}(B)=\int_Y\mathbb T_y(B)\,dy$ defines a finite positive tensor-valued measure on all Borel sets. Then $\overline{\mathbb M}(dr)=(1+r)\overline{\mathbb T}(dr)$ is positive and locally finite, and it coincides with $\int_Y\mathbb M_y(B)\,dy$ on relatively compact Borel sets. The formula for $\Abar$ follows from Fubini's theorem applied to $\overline{\mathbb T}$ and the bounded integrand $p(1+r)/(p+r)$.

For $\lambda>0$, Proposition~\ref{prop:contrast} applied to the real tensor $\A(\cdot,\lambda)$ shows $\Abar(\lambda)-\Ahom(\lambda)\ge0$. For $E\in\mathcal S$, dominated convergence gives, as $\lambda\to\infty$,
\[
\begin{aligned}
 \lambda^{-1}\Abar(\lambda)E:E&=\lambda^{-1}\overline{\mathbb C}E:E+\overline{\mathbb V}E:E+\int_{(0,\infty)}\frac1{\lambda+r}\,\overline{\mathbb M}(dr)E:E\longrightarrow\overline{\mathbb V}E:E,\\
 \lambda^{-1}\Ahom(\lambda)E:E&=\lambda^{-1}a_E+b_E+\int_{(0,\infty)}\frac1{\lambda+r}\,\mu_E(dr)\longrightarrow b_E=\mathbb V_*E:E .
\end{aligned}
\]
Dividing $(\Abar(\lambda)-\Ahom(\lambda))E:E\ge0$ by $\lambda$ and letting $\lambda\to\infty$ yields $\mathbb V_*\le\overline{\mathbb V}$.

Finally, the data $\mathbb C^\mathrm{hom}$, $\mathbb V_*$ and $\mathbb M_\mathrm{int}$ do not depend on $y$. The tensor $\mathbb C^\mathrm{hom}$ satisfies \eqref{eq:elastic-bounds}, since $\alpha I_{\mathcal S}\le\mathbb C^\mathrm{hom}\le\overline{\mathbb C}\le\beta I_{\mathcal S}$ by the cell minimum principle after Definition~\ref{def:elastic-cell}; moreover $0\le\mathbb V_*\le\overline{\mathbb V}\le\beta I_{\mathcal S}$, and $\int(1+r)^{-1}\operatorname{Tr}\mathbb M_\mathrm{int}(dr)<\infty$. Hence the assumptions of Proposition~\ref{prop:memory-examples}(2) hold for these data once $\beta$ is replaced by the maximum of $\beta$ and this integral, and $\Ahom$ is a Bernstein law.

For uniqueness, let $E\in\mathcal S$. The function $\lambda\mapsto\Ahom(\lambda)E:E$ determines $\mathbb V_*E:E$ and the measure $\mathbb M_\mathrm{int}(\cdot)E:E$, by uniqueness of the representing triple \cite[Theorem~6.2 and Remark~6.4]{SSV}. Since self-adjoint maps are determined by their quadratic forms, $\mathbb V_*$ and $\mathbb M_\mathrm{int}(B)$, for every relatively compact Borel set $B\subset(0,\infty)$, are unique.
\end{proof}

For strain histories that are smooth on $\R$ and vanish for $t<0$ (so that $e^su_0(0)=0$), and $t>0$, the interior stress is
\[
 \sigma_0=\mathbb C^\mathrm{hom}e^su_0+\mathbb V_*\partial_te^su_0
 +\int_{(0,\infty)}\mathbb M_\mathrm{int}(dr)\int_0^te^{-r(t-\tau)}\partial_\tau e^su_0(\tau)\,d\tau ,
\]
and for the solutions of Definition~\ref{def:causal} it holds in the sense of time distributions. Indeed, the kernel $K(t)=\int_{(0,\infty)}e^{-rt}\,\mathbb M_\mathrm{int}(dr)$, $t>0$, satisfies $\int_0^TK(t)\,dt\le2\max(1,T)\int_{(0,\infty)}(1+r)^{-1}\,\mathbb M_\mathrm{int}(dr)$, since $(1-e^{-rT})/r\le\min(T,1/r)\le2\max(1,T)(1+r)^{-1}$, and its Laplace transform is $\int_{(0,\infty)}(p+r)^{-1}\mathbb M_\mathrm{int}(dr)$ for $\operatorname{Re}p>0$; the hereditary term is $K*\partial_te^su_0$.

\begin{remark}[Interpretation of the exterior law]\label{rem:exterior}
For every open interval $I\subset(0,\infty)$, monotone convergence along $I\cap[1/n,n]$ gives $\operatorname{Tr}\overline{\mathbb M}(I)=\int_Y\operatorname{Tr}\mathbb M_y(I)\,dy$ in $[0,\infty]$; by positivity, $\overline{\mathbb M}$ vanishes on $I$ if and only if $\mathbb M_y$ vanishes on $I$ for almost every $y$. Averaging thus creates no relaxation rate in an interval absent from almost all microscopic relaxation spectra, whereas $\mathbb M_\mathrm{int}$ may give positive mass to such an interval.
\end{remark}

\begin{proposition}[Effective viscosity]\label{prop:eff-visc}
Let $\A$ be a Bernstein law and let $\mathbb V_*$ be the tensor of Proposition~\ref{prop:bernstein-structure}. For every $E\in\mathcal S$,
\begin{equation}\label{eq:visc-cell}
 \mathbb V_* E:E =
 \inf_{\varphi\in\dot H^1_\#(Y;\R^N)}
 \int_Y \mathbb V(y)(E+e_y\varphi):(E+e_y\varphi)\,dy .
\end{equation}
\end{proposition}

\begin{proof}
For real $\lambda\ge1$, set
\[
 B_\lambda(y)=\lambda^{-1}\A(y,\lambda)
 =\mathbb V(y)+\lambda^{-1}\mathbb C(y)
 +\int_{(0,\infty)}(\lambda+r)^{-1}\mathbb M_y(dr).
\]
Positivity of $\mathbb C$ and $\mathbb M_y$ implies $B_\lambda\ge\mathbb V$. For $\lambda\ge1$ and $r>0$, $(\lambda+r)^{-1}\le(1+r)^{-1}$, so for almost every $y$, dominated convergence against the finite measure $(1+r)^{-1}\operatorname{Tr}\mathbb M_y(dr)$ yields $B_\lambda(y)\to\mathbb V(y)$, and
\[
 \|B_\lambda\|_{L^\infty(Y)}\le\|\mathbb V\|_\infty+\|\mathbb C\|_\infty+\beta=:\beta_2\qquad(\lambda\ge1).
\]
Write $F_\varphi=E+e_y\varphi$. By the cell minimum principle and $B_\lambda\ge\mathbb V$,
\[
 \lambda^{-1}\Ahom(\lambda)E:E=\inf_{\varphi}\int_YB_\lambda F_\varphi:F_\varphi\,dy\ge\inf_{\varphi}\int_Y\mathbb VF_\varphi:F_\varphi\,dy ,
\]
with infima over $\varphi\in\dot H^1_\#(Y;\R^N)$. For each fixed trial field $\varphi$, dominated convergence with majorant $\beta_2|F_\varphi|^2$ gives $\limsup_{\lambda\to\infty}\lambda^{-1}\Ahom(\lambda)E:E\le\lim_{\lambda\to\infty}\int_YB_\lambda F_\varphi:F_\varphi=\int_Y\mathbb V F_\varphi:F_\varphi$. Taking the infimum over the trial fields and using $\lambda^{-1}\Ahom(\lambda)E:E\to\mathbb V_*E:E$ from Proposition~\ref{prop:bernstein-structure} proves the formula.
\end{proof}

\subsection{Creation of a hereditary term in Kelvin--Voigt composites}
We now take $\A=\mathbb C+p\,\mathbb V$, so that $\mathbb M_y=0$, and determine in which strain directions homogenization creates a nonzero relaxation measure. Proposition~\ref{prop:contrast} tests the uncorrected elastic stress $\mathbb CE$; the criterion below tests the viscous stress of the corrected strain $E+e_y\chi_E^{\mathbb C}$.

\begin{theorem}[Criterion for a hereditary term]\label{thm:memory-criterion}
Let $\A=\mathbb C+p\,\mathbb V$, where $\mathbb C$ satisfies \eqref{eq:elastic-bounds} and $\mathbb V$ is measurable, bounded, periodic, self-adjoint and positive semidefinite, and let $\mathbb M_\mathrm{int}$ be its interior relaxation measure (Proposition~\ref{prop:bernstein-structure}). For $E\in\mathcal S$, let $\chi_E^{\mathbb C}$ be the elastic cell corrector and put $F_E^{\mathbb C}=E+e_y\chi_E^{\mathbb C}$. The following statements are equivalent:
\begin{enumerate}
\item The measure $\mathbb M_\mathrm{int}(\cdot)E:E$ vanishes.
\item The function $\lambda\mapsto\Ahom(\lambda)E:E$ is affine on $(0,\infty)$.
\item The elastic cell corrector $\chi_E^{\mathbb C}$ also minimizes
\[
 \varphi\longmapsto\int_Y\mathbb V(y)(E+e_y\varphi):(E+e_y\varphi)\,dy
 \quad\text{on }\dot H^1_\#(Y;\R^N).
\]
\item $\operatorname{div}_y(\mathbb V F_E^{\mathbb C})=0$ in periodic distributions, that is, the viscous stress $\mathbb V F_E^{\mathbb C}$ is equilibrated.
\end{enumerate}
When these conditions hold, $\chi_E(p)=\chi_E^{\mathbb C}$ for every $\operatorname{Re}p>0$. The tensor measure $\mathbb M_\mathrm{int}$ vanishes if and only if these conditions hold for every $E\in\mathcal S$. The set of $E\in\mathcal S$ satisfying these conditions is the linear subspace $\bigcap_B\ker\mathbb M_\mathrm{int}(B)$, the intersection being over relatively compact Borel sets $B\subset(0,\infty)$. If they fail for $E$, then
\[
 \Ahom(\lambda)E:E>
 \mathbb C^\mathrm{hom}E:E+\lambda\mathbb V_*E:E
 \qquad(\lambda>0),
\]
and $\lambda\mapsto\Ahom(\lambda)E:E$ is strictly concave. The exterior law is always $\overline{\mathbb C}+p\overline{\mathbb V}$ and has no hereditary term.
\end{theorem}

\begin{proof}
Fix $E\in\mathcal S$ and write
\[
 \mathcal E(\varphi)=\int_Y\mathbb C(E+e_y\varphi):(E+e_y\varphi)\,dy,\qquad
 \mathcal D(\varphi)=\int_Y\mathbb V(E+e_y\varphi):(E+e_y\varphi)\,dy
\]
for $\varphi\in\dot H^1_\#(Y;\R^N)$. Set $\mathcal E_0=\min\mathcal E=\mathbb C^\mathrm{hom}E:E$, attained only at $\chi_E^{\mathbb C}$, and $\mathcal D_0=\inf\mathcal D=\mathbb V_*E:E$, where the second identity is Proposition~\ref{prop:eff-visc}. For $\lambda>0$, the tensor $\mathbb C+\lambda\mathbb V$ is real, self-adjoint and bounded below by $\alpha$, so the cell minimum principle gives
\[
 Q_E(\lambda):=\Ahom(\lambda)E:E=\min_\varphi\bigl\{\mathcal E(\varphi)+\lambda\mathcal D(\varphi)\bigr\},
\]
with the unique minimizer $\chi_E(\lambda)$. By Proposition~\ref{prop:bernstein-structure},
\begin{equation}\label{eq:qE-repr}
 Q_E(\lambda)=\mathcal E_0+\lambda\mathcal D_0+
 \int_{(0,\infty)}\frac{\lambda}{\lambda+r}\,\mu_E(dr),
 \qquad \mu_E=\mathbb M_\mathrm{int}(\cdot)E:E ,
\end{equation}
where $\mathcal E_0=Q_E(0+)$ and $\mathcal D_0=\lim_{\lambda\to\infty}Q_E(\lambda)/\lambda$.

\emph{(1)$\Rightarrow$(2).} If $\mu_E=0$, then \eqref{eq:qE-repr} reads $Q_E(\lambda)=\mathcal E_0+\lambda\mathcal D_0$, which is affine.

\emph{(2)$\Rightarrow$(3).} Let $Q_E(\lambda)=a+b\lambda$ on $(0,\infty)$. By \eqref{eq:qE-repr}, $a=Q_E(0+)=\mathcal E_0$ and $b=\lim_{\lambda\to\infty}Q_E(\lambda)/\lambda=\mathcal D_0$. Fix $\lambda>0$. At the minimizer $\chi_E(\lambda)$,
\[
 0=Q_E(\lambda)-\mathcal E_0-\lambda\mathcal D_0
 =\bigl[\mathcal E(\chi_E(\lambda))-\mathcal E_0\bigr]
 +\lambda\bigl[\mathcal D(\chi_E(\lambda))-\mathcal D_0\bigr].
\]
Both brackets are nonnegative, so both vanish. The first gives $\chi_E(\lambda)=\chi_E^{\mathbb C}$, since $\chi_E^{\mathbb C}$ is the only minimizer of $\mathcal E$. The second then gives $\mathcal D(\chi_E^{\mathbb C})=\mathcal D_0$, that is, $\chi_E^{\mathbb C}$ minimizes $\mathcal D$, which is (3).

\emph{(3)$\Rightarrow$(4).} Let $\psi\in\dot H^1_\#(Y;\R^N)$ and $t\in\R$. Since $\mathbb V$ is self-adjoint,
\[
 \mathcal D(\chi_E^{\mathbb C}+t\psi)=\mathcal D(\chi_E^{\mathbb C})+2t\int_Y\mathbb VF_E^{\mathbb C}:e_y\psi\,dy+t^2\int_Y\mathbb Ve_y\psi:e_y\psi\,dy .
\]
By (3), this quadratic function of $t$ is minimal at $t=0$, so its derivative there vanishes:
\begin{equation}\label{eq:visc-stationary}
 \int_Y\mathbb V F_E^{\mathbb C}:e_y\psi\,dy=0
 \qquad\forall\,\psi\in\dot H^1_\#(Y;\R^N).
\end{equation}
Since $\int_YT:e_y\psi\,dy=-\langle\operatorname{div}_yT,\psi\rangle$ for symmetric $T$, as in the proof of Proposition~\ref{prop:contrast}, this is (4).

\emph{(4)$\Rightarrow$(1).} By (4), \eqref{eq:visc-stationary} holds. Let $\operatorname{Re}p>0$ and $\varphi\in H^1_\#(Y;\CC^N)$. Applying the elastic cell equation and \eqref{eq:visc-stationary} to the real and imaginary parts of $\varphi$,
\[
 \int_Y(\mathbb C+p\mathbb V)F_E^{\mathbb C}:\overline{e_y\varphi}\,dy
 =\int_Y\mathbb CF_E^{\mathbb C}:\overline{e_y\varphi}\,dy+p\int_Y\mathbb VF_E^{\mathbb C}:\overline{e_y\varphi}\,dy=0 .
\]
Thus $\chi_E^{\mathbb C}$ solves \eqref{eq:complex-cell} for $\A=\mathbb C+p\mathbb V$, and uniqueness in Lemma~\ref{lem:complex-cell} gives $\chi_E(p)=\chi_E^{\mathbb C}$. Since $F_E^{\mathbb C}$ is real, \eqref{eq:complex-energy} gives
\[
 Q_E(p)=\int_Y(\mathbb C+p\mathbb V)F_E^{\mathbb C}:F_E^{\mathbb C}\,dy=\mathcal E_0+p\,\mathcal D(\chi_E^{\mathbb C})\qquad(\operatorname{Re}p>0).
\]
This is a complete Bernstein function with representing triple $(\mathcal E_0,\mathcal D(\chi_E^{\mathbb C}),0)$. By uniqueness of the representing triple \cite[Theorem~6.2 and Remark~6.4]{SSV}, comparison with \eqref{eq:qE-repr} gives $\mathcal D(\chi_E^{\mathbb C})=\mathcal D_0$ and $\mu_E=0$, which is (1). This also proves the assertion on $\chi_E(p)$.

We turn to the tensor measure. Let $(E_k)$ be an orthonormal basis of $\mathcal S$. For every relatively compact Borel set $B\subset(0,\infty)$, $\mathbb M_\mathrm{int}(B)$ is a positive semidefinite tensor and
\[
 \operatorname{Tr}\mathbb M_\mathrm{int}(B)=\sum_k\mathbb M_\mathrm{int}(B)E_k:E_k=\sum_k\mu_{E_k}(B).
\]
If the conditions hold for every $E$, all $\mu_{E_k}$ vanish, so $\operatorname{Tr}\mathbb M_\mathrm{int}(B)=0$ and $\mathbb M_\mathrm{int}(B)=0$ for every such $B$. Since $(0,\infty)$ is the increasing union of the relatively compact sets $[1/n,n]$, this gives $\mathbb M_\mathrm{int}=0$. The converse is immediate. Since each $\mathbb M_\mathrm{int}(B)$ is positive semidefinite, $\mu_E(B)=\mathbb M_\mathrm{int}(B)E:E$ vanishes if and only if $\mathbb M_\mathrm{int}(B)E=0$, which identifies the set of directions satisfying the conditions with $\bigcap_B\ker\mathbb M_\mathrm{int}(B)$.

If the conditions fail for $E$, then $\mu_E\ne0$, and since $\lambda/(\lambda+r)>0$,
\[
 Q_E(\lambda)-\mathcal E_0-\lambda\mathcal D_0=\int_{(0,\infty)}\frac{\lambda}{\lambda+r}\,\mu_E(dr)>0\qquad(\lambda>0),
\]
which is the strict inequality. Let $0<\lambda_0<\lambda_1$. For $\lambda\in[\lambda_0,\lambda_1]$ and $r>0$,
\[
 \frac{\partial}{\partial\lambda}\frac{\lambda}{\lambda+r}=\frac r{(\lambda+r)^2}\le\frac{C}{1+r},\qquad
 \Bigl|\frac{\partial^2}{\partial\lambda^2}\frac{\lambda}{\lambda+r}\Bigr|=\frac{2r}{(\lambda+r)^3}\le\frac{C}{1+r},
\]
with $C$ depending only on $\lambda_0$, and $(1+r)^{-1}$ is integrable against $\mu_E$. Differentiation under the integral is therefore justified, and
\[
 Q_E''(\lambda)=-2\int_{(0,\infty)}\frac{r}{(\lambda+r)^3}\,\mu_E(dr)<0 ,
\]
which proves strict concavity. For the exterior law, $\Abar(p)=\int_Y(\mathbb C+p\mathbb V)\,dy=\overline{\mathbb C}+p\overline{\mathbb V}$, so the exterior law has no hereditary term.
\end{proof}

For example, if $\mathbb V(y)=\kappa\,\mathbb C(y)$ for a constant $\kappa\ge0$, every elastic cell corrector also minimizes the viscous energy, and $\Ahom(p)=(1+\kappa p)\mathbb C^\mathrm{hom}$; for proportional coefficients the absence of a hereditary term was observed in \cite[Chapter~6, Remark~4.3]{SanchezPalencia}.

\begin{remark}[Semidefinite viscosity]\label{rem:semidefinite}
For semidefinite $\mathbb V$, the viscous cell energy need not attain its infimum. Condition (3) of Theorem~\ref{thm:memory-criterion} asks whether the elastic cell corrector attains it; if the infimum is not attained, this condition fails and homogenization creates a hereditary term in the direction $E$. For instance, let $\mathbb V(y)=v(y_1)I_{\mathcal S}$, where $v$ is the periodic extension of $t\mapsto|t-\frac12|$ on $(0,1)$, and $E=e_1\otimes e_1$. For $0<\delta<\frac12$, put $\lambda_\delta^{-1}=\int_0^1\max(v,\delta)^{-1}\,dt$ and let $h_\delta$ be the mean-zero periodic primitive of $\lambda_\delta/\max(v,\delta)-1$. The trial field $h_\delta(y_1)e_1$ has viscous energy $\int_0^1v\,\lambda_\delta^2\max(v,\delta)^{-2}\,dt\le\lambda_\delta$, which tends to zero since $\int_0^1v^{-1}\,dt=\infty$. The infimum is therefore zero, but it is not attained: since $v>0$ almost everywhere, a minimizer $\varphi$ would satisfy $E+e_y\varphi=0$ almost everywhere, which contradicts $\int_Ye_y\varphi\,dy=0$. Hence condition (3) fails, and Theorem~\ref{thm:memory-criterion} gives $\mathbb M_\mathrm{int}(\cdot)E:E\ne0$ for every $\mathbb C$ satisfying \eqref{eq:elastic-bounds}.
\end{remark}

The relaxation rates created in Theorem~\ref{thm:memory-criterion} lie between the extremal local elastic-to-viscous ratios $r_-$ and $r_+$ defined below. The following proposition is the analogue, for Kelvin--Voigt composites, of the support property of the limit kernel in \cite[Theorem~1.2]{Tartar}, recalled in Section~\ref{sec:motivation}. Below we keep the notation $\mathcal E$, $\mathcal D$, $\mathcal E_0$, $\mathcal D_0$, $Q_E$, $\chi_E(\lambda)$ and $\mu_E=\mathbb M_\mathrm{int}(\cdot)E:E$ of the proof of Theorem~\ref{thm:memory-criterion}, and $K$ is the kernel of the hereditary term defined after Proposition~\ref{prop:bernstein-structure}.

\begin{proposition}[Range of the created relaxation rates]\label{prop:rate-range}
In the setting of Theorem~\ref{thm:memory-criterion}, put
\[
 r_-=\operatorname*{ess\,inf}_{y\in Y}\sup\{r\ge0:\ \mathbb C(y)\ge r\,\mathbb V(y)\},\qquad
 r_+=\operatorname*{ess\,sup}_{y\in Y}\inf\{r\ge0:\ \mathbb C(y)\le r\,\mathbb V(y)\},
\]
with $\inf\emptyset=+\infty$. Then $\mathbb M_\mathrm{int}$ vanishes on $(0,r_-)$ and on $(r_+,\infty)$; in particular, $\mathbb M_\mathrm{int}=0$ if $r_-=+\infty$. Moreover, $r_-\ge\alpha/\|\mathbb V\|_\infty$, with $\alpha/0=+\infty$, and $r_+\le\beta/c$ if $\mathbb V\ge c\,I_{\mathcal S}$ almost everywhere for some $c>0$. In particular, if $r_-<\infty$, the kernel $K(t)=\int_{(0,\infty)}e^{-rt}\,\mathbb M_\mathrm{int}(dr)$ satisfies
\[
 0\le K(t)\le e^{r_-}\Bigl(\int_{(0,\infty)}(1+r)^{-1}\operatorname{Tr}\mathbb M_\mathrm{int}(dr)\Bigr)e^{-r_-t}\,I_{\mathcal S}\qquad(t\ge1).
\]
\end{proposition}

\begin{proof}
If $r_-=\infty$, then $\mathbb V=0$ almost everywhere, so $\Ahom(p)=\mathbb C^\mathrm{hom}$ and there is nothing to prove. Let $r_-<\infty$. For almost every $y$ the set $\{r\ge0:\mathbb C(y)\ge r\mathbb V(y)\}$ is a closed interval containing $[0,r_-]$, so $\mathbb C(y)\ge r_-\mathbb V(y)$. If $\operatorname{Re}p>-r_-$, then for $F\in\Sc$, since $\mathbb C$ and $\mathbb V$ are real and self-adjoint,
\[
 \operatorname{Re}\bigl[(\mathbb C+p\mathbb V)F:\overline F\bigr]=\mathbb CF:\overline F+\operatorname{Re}p\,\mathbb VF:\overline F
 \ge\Bigl(1-\frac{(\operatorname{Re}p)_-}{r_-}\Bigr)\mathbb CF:\overline F\ge\Bigl(1-\frac{(\operatorname{Re}p)_-}{r_-}\Bigr)\alpha|F|^2 .
\]
By the periodic Korn inequality and Lax--Milgram, the cell problem \eqref{eq:complex-cell} with $\A=\mathbb C+p\mathbb V$ is uniquely solvable on the half-plane $\{\operatorname{Re}p>-r_-\}$, and its solution is holomorphic in $p$. On the intersection with $\CC\setminus(-\infty,0]$ it coincides with the solution used in Proposition~\ref{prop:bernstein-structure}, by uniqueness there. Hence, for real $E$, $Q_E(p)=\Ahom(p)E:E$ extends holomorphically to $\CC\setminus(-\infty,-r_-]$, and it is real on $(-r_-,0]$, because the cell problem with real data and real $p$ has a real solution.
Similarly, if $r_+<\infty$, then $\mathbb V(y)\ge r_+^{-1}\mathbb C(y)$ almost everywhere, and for $\operatorname{Re}p<-r_+$,
\[
 \operatorname{Re}\bigl[(\mathbb C+p\mathbb V)F:\overline F\bigr]\le\Bigl(1-\frac{|\operatorname{Re}p|}{r_+}\Bigr)\mathbb CF:\overline F\le-\Bigl(\frac{|\operatorname{Re}p|}{r_+}-1\Bigr)\alpha|F|^2 ,
\]
so the cell problem is uniquely solvable on $\{\operatorname{Re}p<-r_+\}$, and $Q_E$ extends holomorphically across $(-\infty,-r_+)$, where it is real.

Let $0<z_1<z_2$ with $[z_1,z_2]\subset(0,r_-)$ or $[z_1,z_2]\subset(r_+,\infty)$. For $z>0$ and $\eta>0$, the representation \eqref{eq:qE-repr}, valid on the slit plane by Proposition~\ref{prop:bernstein-structure}, gives
\[
 \operatorname{Im}Q_E(-z+i\eta)=\eta\,\mathcal D_0+\int_{(0,\infty)}\frac{r\eta}{(r-z)^2+\eta^2}\,\mu_E(dr).
\]
Integrating over $z\in[z_1,z_2]$,
\[
 \frac1\pi\int_{z_1}^{z_2}\operatorname{Im}Q_E(-z+i\eta)\,dz=\frac{\eta(z_2-z_1)}\pi\,\mathcal D_0+\int_{(0,\infty)}r\,g_\eta(r)\,\mu_E(dr),
\]
with $g_\eta(r)=\pi^{-1}\bigl(\arctan\frac{z_2-r}\eta-\arctan\frac{z_1-r}\eta\bigr)\in[0,1]$. As $\eta\downarrow0$, $g_\eta\to\mathbf 1_{(z_1,z_2)}+\frac12\mathbf 1_{\{z_1,z_2\}}$ pointwise. For $0<\eta\le1$ we have $r\,g_\eta(r)\le2z_2$ for $r\le2z_2$, and $r\,g_\eta(r)\le\pi^{-1}r(z_2-z_1)(r-z_2)^{-2}\le C(1+r)^{-1}$ for $r>2z_2$, which is $\mu_E$-integrable. The left-hand side tends to zero, since $Q_E$ is continuous on a neighborhood of $[-z_2,-z_1]$ and real there. Hence $\int_{(z_1,z_2)}r\,\mu_E(dr)=0$, so $\mu_E((z_1,z_2))=0$. Exhausting $(0,r_-)$ and $(r_+,\infty)$ by such intervals, $\mu_E$ vanishes on both sets for every $E$, and the trace argument of the proof of Theorem~\ref{thm:memory-criterion} gives the same for $\mathbb M_\mathrm{int}$.

The bounds on $r_\pm$ follow from $\mathbb C\ge\alpha I_{\mathcal S}\ge(\alpha/\|\mathbb V\|_\infty)\mathbb V$ and $\mathbb C\le\beta I_{\mathcal S}\le(\beta/c)\mathbb V$. Finally, for $r\ge r_-$ and $t\ge1$, $e^{-rt}=e^{-r(t-1)}e^{-r}\le e^{-r_-(t-1)}(1+r)^{-1}$, since $(1+r)e^{-r}\le1$; integrating against $\mathbb M_\mathrm{int}$, which is carried by $[r_-,\infty)$, gives the bound on $K$.
\end{proof}

\begin{remark}[Inverse-rate moment of the created relaxation measure]\label{rem:first-moment}
In the setting of Theorem~\ref{thm:memory-criterion}, for every $E\in\mathcal S$,
\[
 \int_{(0,\infty)}\frac{\mathbb M_\mathrm{int}(dr)E:E}{r}=\mathcal D(\chi^{\mathbb C}_E)-\mathbb V_*E:E .
\]
Indeed, by \eqref{eq:qE-repr} and monotone convergence, $\lambda^{-1}(Q_E(\lambda)-\mathcal E_0)=\mathcal D_0+\int_{(0,\infty)}(\lambda+r)^{-1}\mu_E(dr)$ tends to $\mathcal D_0+\int r^{-1}\mu_E(dr)$ as $\lambda\downarrow0$. On the other hand, the minimum principle gives
\[
 \mathcal D(\chi_E(\lambda))\le\lambda^{-1}\bigl(Q_E(\lambda)-\mathcal E_0\bigr)\le\mathcal D(\chi^{\mathbb C}_E),
\]
the left inequality because $\mathcal E(\chi_E(\lambda))\ge\mathcal E_0$, the right one by the trial field $\chi^{\mathbb C}_E$. By the proof of Proposition~\ref{prop:bernstein-structure}, $e_y\chi_E(\lambda)\to e_y\chi^{\mathbb C}_E$ in $L^2(Y)$ as $\lambda\downarrow0$, so $\mathcal D(\chi_E(\lambda))\to\mathcal D(\chi^{\mathbb C}_E)$. In particular, this moment is finite, equal to $\int_0^\infty K(t)\,dt\,E:E$, and it vanishes if and only if $\chi^{\mathbb C}_E$ minimizes $\mathcal D$, which gives a direct proof of (1)$\Leftrightarrow$(3) in Theorem~\ref{thm:memory-criterion}. In the relaxation time $\tau=1/r$, this moment is the first moment of the relaxation spectrum considered in \cite{GallicanBrennerSuquet}.
\end{remark}

\begin{remark}[Mass of the created relaxation measure]\label{rem:mass}
Assume in Theorem~\ref{thm:memory-criterion} that $\mathbb V\ge c_V I_{\mathcal S}$ for some $c_V>0$, and let $\chi^{\mathbb V}_E$ be the unique minimizer of $\mathcal D$ on $\dot H^1_\#(Y;\R^N)$. Then
\[
 \mathbb M_\mathrm{int}((0,\infty))E:E=\int_Y\mathbb C\,e_y(\chi^{\mathbb V}_E-\chi^{\mathbb C}_E):e_y(\chi^{\mathbb V}_E-\chi^{\mathbb C}_E)\,dy .
\]
Indeed, for $\lambda>0$, $\mathcal E(\chi_E(\lambda))+\lambda\mathcal D_0\le Q_E(\lambda)\le\mathcal E(\chi^{\mathbb V}_E)+\lambda\mathcal D_0$, so $\lambda(\mathcal D(\chi_E(\lambda))-\mathcal D_0)\le\mathcal E(\chi^{\mathbb V}_E)-\mathcal E_0$. Since $\mathcal D(\varphi)-\mathcal D_0=\int_Y\mathbb Ve_y(\varphi-\chi^{\mathbb V}_E):e_y(\varphi-\chi^{\mathbb V}_E)\,dy\ge c_V\|e_y(\varphi-\chi^{\mathbb V}_E)\|_{L^2(Y)}^2$, we get $e_y\chi_E(\lambda)\to e_y\chi^{\mathbb V}_E$ in $L^2(Y)$, hence $\mathcal E(\chi_E(\lambda))\to\mathcal E(\chi^{\mathbb V}_E)$ and $Q_E(\lambda)-\lambda\mathcal D_0\to\mathcal E(\chi^{\mathbb V}_E)$ as $\lambda\to\infty$. By \eqref{eq:qE-repr} and monotone convergence, the same limit equals $\mathcal E_0+\mu_E((0,\infty))$. The identity follows from $\mathcal E(\varphi)-\mathcal E_0=\int_Y\mathbb Ce_y(\varphi-\chi^{\mathbb C}_E):e_y(\varphi-\chi^{\mathbb C}_E)\,dy$, which is the elastic cell equation. In particular, $\mathbb M_\mathrm{int}$ is a finite measure, the kernel $K$ is bounded with $K(0^+)=\mathbb M_\mathrm{int}((0,\infty))$, and the mass vanishes exactly when the elastic and viscous cell correctors coincide. This identity can also be read off from \cite[(3.5) and (3.7)]{FrancfortSuquet} at $t=0$.
\end{remark}

\begin{remark}[Comparison with the classical Kelvin--Voigt theory]\label{rem:FS}
For $s=1$, quasistatic loading and uniformly coercive $\mathbb V$, Francfort and Suquet \cite[(3.3), (3.12) and Theorem~3.1]{FrancfortSuquet} obtained the effective law $\mathbb C^\mathrm{hom}e+\mathbb V^\mathrm{hom}\dot e+K*\dot e$, with $\mathbb V^\mathrm{hom}$ the homogenized viscosity and an exponentially decaying kernel $K$; see also \cite{FrancfortLeguillonSuquet,SanchezPalencia}. For uniformly coercive $\mathbb V$, formula~\eqref{eq:visc-cell} gives $\mathbb V_*=\mathbb V^\mathrm{hom}$. In that case condition (3) of Theorem~\ref{thm:memory-criterion} says that the elastic and viscous cell correctors coincide, that is, the dissipative corrector of \cite[(3.5)]{FrancfortSuquet} has zero initial value. The sufficiency of this condition can thus be read off from \cite{FrancfortSuquet}, and, in this coercive case, its necessity follows from the identity of Remark~\ref{rem:mass}, which can also be read off from \cite{FrancfortSuquet}. Theorem~\ref{thm:memory-criterion} adds the divergence form (4) and the semidefinite case (Remark~\ref{rem:semidefinite}). Gallican, Brenner and Suquet \cite[(41) and (43)]{GallicanBrennerSuquet} derived, by stationary principles, exact relations for the first moment and the mass of the effective relaxation spectrum of Kelvin--Voigt mixtures; Remarks~\ref{rem:first-moment} and \ref{rem:mass} prove them in the present setting, the first one also for semidefinite viscosity.
\end{remark}

\section{Layered materials}\label{sec:layered}

The laminate symbols below are independent of $s$. The exterior law contributes to the effective problem for $0<s<1$, since the exterior strain vanishes at $s=1$. The layers are normal to $n=e_1$, the coefficients depend on $y_1$ only, and $\langle\cdot\rangle$ is the cell average of Section~\ref{sec:two-scale}. We first compute the constitutive laws of laminates, then the effective elasticity of layered isotropic materials.

\subsection{Viscoelastic laws of layered materials}
We compute the homogenized symbol for a law of the form $\A(y,p)E=a(y_1,p)E$, where $a(\cdot,p)$ is one-periodic and satisfies (H1)--(H3) as a scalar. By (H3), $\operatorname{Re}(\overline p\,a)\ge\alpha\operatorname{Re}p>0$, so $|a|\ge\alpha\operatorname{Re}p/|p|$ and $a(\cdot,p)^{-1}$ is bounded. Since $p/a=p\overline a/|a|^2$ and $\operatorname{Re}(p\overline a)=\operatorname{Re}(\overline p\,a)$,
\[
 \operatorname{Re}\frac p{a(y_1,p)}=\frac{\operatorname{Re}(\overline p\,a(y_1,p))}{|a(y_1,p)|^2}>0,
 \qquad\text{hence}\qquad
 \operatorname{Re}\bigl(p\,\langle a(\cdot,p)^{-1}\rangle\bigr)>0
\]
and $\langle a(\cdot,p)^{-1}\rangle\ne0$.

\begin{proposition}\label{prop:laminate-memory}
Let $\A(y,p)E=a(y_1,p)E$, where $a(\cdot,p)$ is one-periodic and satisfies (H1)--(H3) as a scalar, and put $P=I-n\otimes n$. For $\operatorname{Re}p>\nu_0$ and $E\in\Sc$,
\[
 \Ahom(p)E=\langle a(\cdot,p)^{-1}\rangle^{-1}(E-PEP)+\langle a(\cdot,p)\rangle\,PEP,
\]
whereas $\Abar(p)E=\langle a(\cdot,p)\rangle E$. In particular, $\Ahom(p)(n\otimes n)=\langle a(\cdot,p)^{-1}\rangle^{-1}\,n\otimes n$, and $\Ahom(p)D=\langle a(\cdot,p)\rangle D$ if $Dn=0$.
\end{proposition}

\begin{proof}
Put $a_h=\langle a^{-1}\rangle^{-1}$. Since $n=e_1$, the matrix $E-PEP$ has nonzero entries only in the first row and column, and
\[
 E-PEP=En\otimes n+n\otimes En-(n\cdot En)\,n\otimes n .
\]
The function $a_h/a-1$ is bounded and $\langle a_h/a-1\rangle=a_h\langle a^{-1}\rangle-1=0$, so it has a mean-zero periodic primitive $h$, which is Lipschitz. Put $w=2En-(n\cdot En)n$ and $\chi=h(y_1)w\in H^1_\#(Y;\CC^N)$. Then $\nabla_y\chi=h'(y_1)\,w\otimes n$, and
\[
 e_y\chi=\tfrac12h'\,(w\otimes n+n\otimes w)=h'\,(E-PEP),\qquad
 E+e_y\chi=PEP+\frac{a_h}{a}\,(E-PEP),
\]
so that the stress is $a(E+e_y\chi)=a\,PEP+a_h(E-PEP)$. For $\varphi\in H^1_\#(Y;\CC^N)$, the constant part gives $\int_Ya_h(E-PEP):\overline{e_y\varphi}\,dy=0$, since $\int_Ye_y\varphi\,dy=0$. For the other part, $D=PEP$ satisfies $Dn=0$, so $D_{i1}=D_{1i}=0$ for every $i$; integrating in $y_j$ for $j\ge2$ and using that $a$ does not depend on $y_j$,
\[
 \int_Ya(y_1,p)D:\overline{e_y\varphi}\,dy=\sum_i\sum_{j\ge2}D_{ij}\int_Ya(y_1,p)\,\overline{\partial_{y_j}\varphi_i}\,dy=0 .
\]
Thus $\chi$, which has mean zero, solves \eqref{eq:complex-cell}, so $\chi_E(p)=\chi$ and $\Ahom(p)E=\langle a\rangle PEP+a_h(E-PEP)$. The exterior formula is the definition of $\Abar$.
\end{proof}

\paragraph{An elastic layer and a Kelvin--Voigt layer.}
Take $a_1(p)=c_1$ on a fraction $0<\theta<1$ of the cell and $a_2(p)=c_2+vp$ on the remainder, with $c_1,c_2,v>0$. For normal extension $E=n\otimes n$, Proposition~\ref{prop:laminate-memory} gives
\[
 \Ahom(\lambda)E:E =
 \left(\frac{\theta}{c_1}+\frac{1-\theta}{c_2+v\lambda}\right)^{-1}
 \longrightarrow \frac{c_1}{\theta}
 \qquad(\lambda\to+\infty).
\]
The modulus stays bounded as $\lambda\to\infty$, so $\lambda^{-1}\Ahom(\lambda)E:E\to0$ and $\mathbb V_*E:E=0$, while the exterior law for $s<1$ has viscosity $\overline{\mathbb V}E:E=(1-\theta)v$. The same conclusion follows directly from \eqref{eq:visc-cell}, where the normal strain can be concentrated in the elastic layer: take $\varphi=h(y_1)n$ with $1+h'=1/\theta$ in that layer and $1+h'=0$ elsewhere. Then $\langle h'\rangle=\theta(1/\theta-1)-(1-\theta)=0$, so $h$ is periodic, and the viscous energy of $E+e_y\varphi$ is zero.

This laminate also illustrates Theorem~\ref{thm:memory-criterion}. Set $c_\theta=\theta c_2+(1-\theta)c_1$ and $r=c_\theta/(\theta v)$. Then, since $c_\theta-\theta c_2=(1-\theta)c_1$, a partial fraction decomposition gives
\[
 \Ahom(p)E:E=\Bigl(\frac\theta{c_1}+\frac{1-\theta}{c_2+vp}\Bigr)^{-1}
 =\frac{c_1c_2}{c_\theta}+\frac{(1-\theta)c_1^2}{\theta c_\theta}\,\frac{p}{p+r}.
\]
The normal relaxation measure $\mathbb M_\mathrm{int}(\cdot)(n\otimes n):(n\otimes n)$ is $\frac{(1-\theta)c_1^2}{\theta c_\theta}\delta_r$, while $\mathbb M_y=0$. Let $c(y_1)$ be the elastic modulus, equal to $c_1$ in the elastic layer and to $c_2$ in the Kelvin--Voigt layer. By Proposition~\ref{prop:laminate-memory} with $a=c$, the elastically corrected strain is $F_E^{\mathbb C}=(k_0/c)\,n\otimes n$ with $k_0=(\theta/c_1+(1-\theta)/c_2)^{-1}=c_1c_2/c_\theta$; it equals $(c_2/c_\theta)\,n\otimes n$ in the elastic layer and $(c_1/c_\theta)\,n\otimes n$ in the Kelvin--Voigt layer. Its viscous energy $\int_Y\mathbb VF_E^{\mathbb C}:F_E^{\mathbb C}\,dy=(1-\theta)vc_1^2/c_\theta^2$ is positive, whereas the infimum in \eqref{eq:visc-cell} is zero, so condition (3) of Theorem~\ref{thm:memory-criterion} fails in this direction. Equivalently, the viscous stress $\mathbb VF_E^{\mathbb C}$ vanishes in the elastic layer and equals $(vc_1/c_\theta)\,n\otimes n$ in the viscous layer, so its normal component jumps across the interfaces and condition (4) fails. Here $r_-=c_2/v$ and $r_+=\infty$ in Proposition~\ref{prop:rate-range}, and the created rate $r=c_2/v+(1-\theta)c_1/(\theta v)$ exceeds $r_-$, as that proposition requires. Since $\mathbb V_*E:E=0$, the inverse-rate moment of the normal relaxation measure is $\frac{(1-\theta)c_1^2}{\theta c_\theta}\,r^{-1}=\frac{(1-\theta)vc_1^2}{c_\theta^2}$, the viscous energy of $F_E^{\mathbb C}$ computed above, as Remark~\ref{rem:first-moment} predicts.

\paragraph{Direction-dependent growth exponents.} Fix $0<\theta<1$ and let the two phases have volume fractions $\theta$ and $1-\theta$ and moduli
\[
 a_1(p)=c_1+d_1p^{\gamma_1},\qquad a_2(p)=c_2+d_2p^{\gamma_2},\qquad
 c_i,d_i>0,\quad 0<\gamma_1<\gamma_2\le1 .
\]
This is a Bernstein law by Proposition~\ref{prop:memory-examples}(3). Since $\gamma_1<\gamma_2$, as $\lambda\to+\infty$,
\[
 \frac\theta{a_1(\lambda)}+\frac{1-\theta}{a_2(\lambda)}=\frac\theta{d_1}\lambda^{-\gamma_1}\bigl(1+o(1)\bigr),
\]
\[
 \langle a(\cdot,\lambda)\rangle=(1-\theta)d_2\lambda^{\gamma_2}\bigl(1+o(1)\bigr).
\]
By Proposition~\ref{prop:laminate-memory}, therefore,
\[
 \Ahom(\lambda)(n\otimes n):(n\otimes n)=\Bigl(\frac{\theta}{a_1(\lambda)}+\frac{1-\theta}{a_2(\lambda)}\Bigr)^{-1}\sim\frac{d_1}{\theta}\lambda^{\gamma_1},
 \qquad
 \Ahom(\lambda)D:D\sim(1-\theta)d_2\lambda^{\gamma_2}|D|^2
\]
for $Dn=0$, $D\ne0$, while $\Abar(\lambda)E:E\sim(1-\theta)d_2\lambda^{\gamma_2}|E|^2$ for every $E\ne0$. More generally, $\Ahom(\lambda)E:E\sim\frac{d_1}{\theta}\lambda^{\gamma_1}|E|^2$ for every nonzero $E$ with $PEP=0$, which includes the transverse shears. The interior law thus has direction-dependent large-$\lambda$ growth exponents, although each phase has a single time-fractional Kelvin--Voigt order $\gamma_i$. By contrast, for a law $\mathbb C+p^\gamma\mathbb D$ as in Proposition~\ref{prop:memory-examples}(1), with $\mathbb C$ satisfying \eqref{eq:elastic-bounds}, the cell minimum principle gives
\[
 c\,\lambda^\gamma|E|^2\le\Ahom(\lambda)E:E\le\bigl(\|\mathbb C\|_\infty+\lambda^\gamma\|\mathbb D\|_\infty\bigr)|E|^2\qquad(\lambda>0),
\]
the lower bound because $\int_Y|E+e_y\varphi|^2\,dy\ge|E|^2$ and the upper bound by the zero trial field, so the growth exponent is $\gamma$ in every direction.

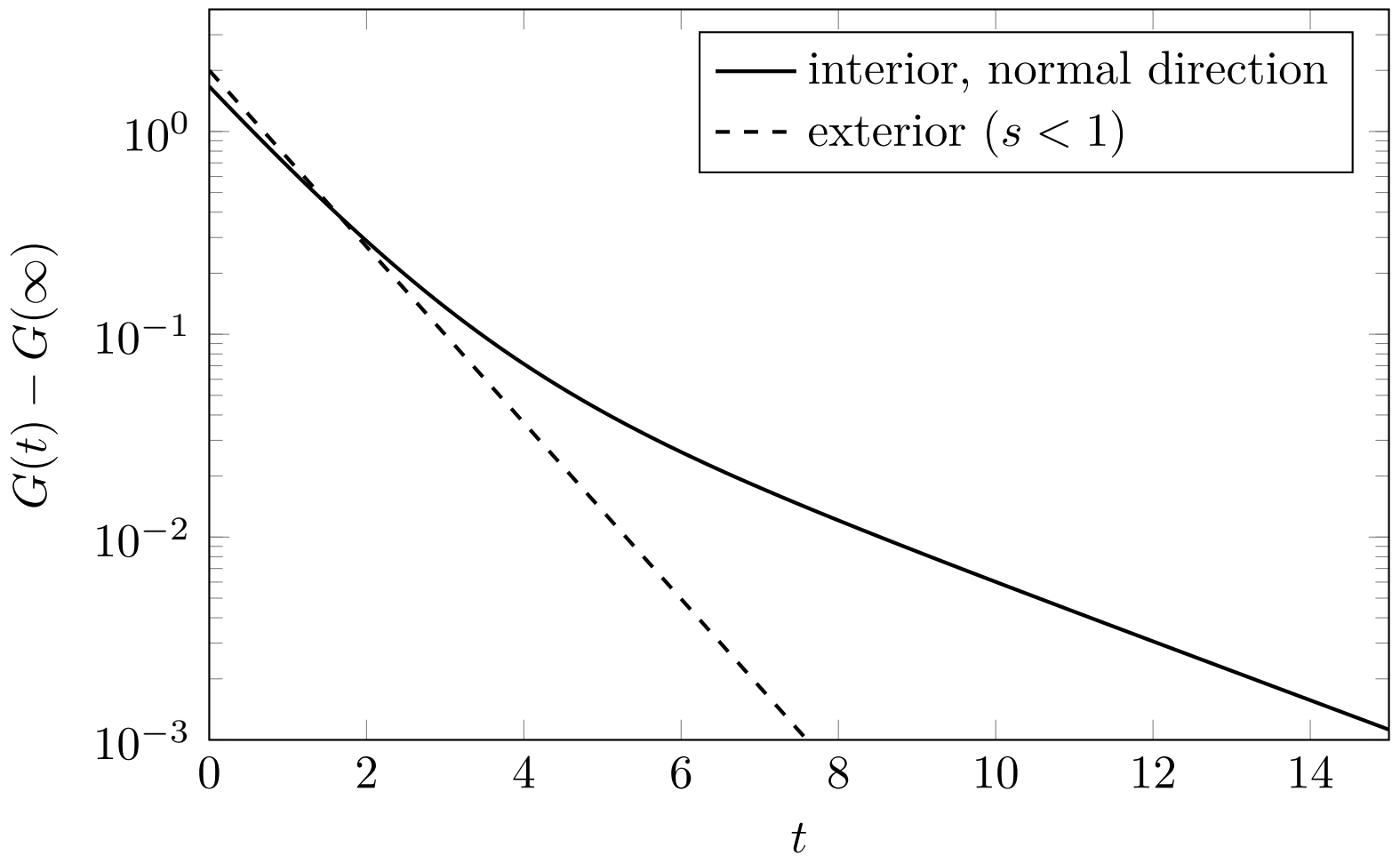
\begin{figure}[ht]
\centering
\begin{tikzpicture}
\begin{semilogyaxis}[
  width=0.62\textwidth, height=0.42\textwidth,
  xmin=0, xmax=15, ymin=1e-3, ymax=4,
  xlabel={$t$}, ylabel={$G(t)-G(\infty)$},
  legend pos=north east, legend cell align=left,
  tick label style={font=\small}, label style={font=\small}, legend style={font=\small}]
\addplot[thick, domain=0:15, samples=200] {1.5*exp(-x)+exp(-x/3)/6};
\addlegendentry{interior, normal direction}
\addplot[thick, dashed, domain=0:15, samples=200] {2*exp(-x)};
\addlegendentry{exterior ($s<1$)}
\end{semilogyaxis}
\end{tikzpicture}
\caption{Relaxation moduli of the two-layer laminate with constituents $a_1(p)=1+\frac{p}{p+1}$ and $a_2(p)=1+3\frac{p}{p+1}$, under normal extension, with the common equilibrium value $G(\infty)=1$ subtracted. Both phases relax at rate $1$. The interior law decays at the slower rate $1/3$ for large $t$, while the exterior law keeps the rate $1$.}
\label{fig:relaxation}
\end{figure}

\paragraph{A laminate with an additional effective relaxation rate.} Take $\theta=1/2$ and the standard linear (Zener) solids
\[
 a_1(p)=1+\frac{p}{p+1},\qquad a_2(p)=1+3\,\frac{p}{p+1},
\]
which share the single relaxation rate $r=1$. With $z=p/(p+1)$, we have $1+z=(2p+1)/(p+1)$, $1+3z=(4p+1)/(p+1)$ and $1+2z=(3p+1)/(p+1)$, so the harmonic mean is
\[
 \Bigl(\frac{1/2}{a_1}+\frac{1/2}{a_2}\Bigr)^{-1}=\frac{2a_1a_2}{a_1+a_2}=\frac{(1+z)(1+3z)}{1+2z}=\frac{(2p+1)(4p+1)}{(p+1)(3p+1)} .
\]
Partial fraction decomposition gives
\[
 \Ahom(p)(n\otimes n):(n\otimes n)=1+\frac32\,\frac{p}{p+1}+\frac16\,\frac{p}{p+1/3},
 \qquad
 \Abar(p)(n\otimes n):(n\otimes n)=1+2\,\frac{p}{p+1}.
\]
In the representation of Proposition~\ref{prop:bernstein-structure}, the normal relaxation measure $\mathbb M_\mathrm{int}(\cdot)(n\otimes n):(n\otimes n)$ is $\frac32\delta_1+\frac16\delta_{1/3}$, whereas $\overline{\mathbb M}(\cdot)(n\otimes n):(n\otimes n)=2\delta_1$. In the time domain, the interior normal stress under normal extension is
\[
 \sigma_{nn}=e_{nn}+\frac32\int_0^te^{-(t-\tau)}\partial_\tau e_{nn}\,d\tau
 +\frac16\int_0^te^{-(t-\tau)/3}\partial_\tau e_{nn}\,d\tau,\qquad e_{nn}=n\cdot e^su_0\,n.
\]
The additional interior mode has relaxation time $3$ and governs the large-time decay of the interior relaxation modulus toward equilibrium. The exterior measure retains the constituent rate $1$. The created rate $1/3$ is smaller than the common rate of the constituents, so the lower bound of Proposition~\ref{prop:rate-range} for Kelvin--Voigt constituents has no analogue in which $r_-$ is replaced by the smallest constituent rate. Figure~\ref{fig:relaxation} compares the corresponding relaxation moduli $G_\mathrm{int}(t)=1+\frac32e^{-t}+\frac16e^{-t/3}$ and $G_\mathrm{ext}(t)=1+2e^{-t}$.

Replacing $p$ by $p^\gamma$ in both phases, $0<\gamma\le1$, gives a Bernstein law again \cite[Corollary~7.6(iii)]{SSV}, with interior term $\frac16\,p^\gamma/(p^\gamma+1/3)$. The relaxation measure of this term is an atom at $r=1/3$ when $\gamma=1$; for $0<\gamma<1$, it has the continuous density
\[
 r\longmapsto\frac{\sin(\pi\gamma)\,r^{\gamma-1}}{18\pi\,\bigl|r^\gamma e^{i\pi\gamma}+1/3\bigr|^2}
 \qquad(r>0),
\]
obtained by Stieltjes inversion. Since the denominator does not vanish ($\sin(\pi\gamma)>0$), the term extends continuously to the upper side of $(-\infty,0)$, so $\pi^{-1}\operatorname{Im}$ of its values at $-r+i\eta$ converges as $\eta\downarrow0$, uniformly on compact subsets of $(0,\infty)$, to $r$ times the displayed density; hence the relaxation measure has no singular part on $(0,\infty)$.

\subsection{Layered isotropic elasticity}
The effective law of layered isotropic elasticity is classical: Backus gave it in three dimensions \cite[(13)]{Backus}; see also \cite[Chapter~9]{Milton}. We derive it for every $N\ge2$ from the cell problem of Definition~\ref{def:elastic-cell}, in the form used below. We take an isotropic elasticity tensor
\[
 \mathbb C(y)E=2\mu(y_1)E+\Lambda(y_1)\operatorname{tr}(E)I.
\]
Let $\Lambda,\mu$ be bounded, measurable and one-periodic, with $\mu$ and $2\mu+N\Lambda$ bounded below by positive constants. These are the two coercivity conditions for the deviatoric and spherical strains. With $P=I-n\otimes n$ as in Proposition~\ref{prop:laminate-memory}, decompose
\[
 E_{nn}=n\cdot En,\qquad E_{nt}=PEn,\qquad D=PEP,\qquad t_D=\operatorname{tr}D.
\]
Set $\Gamma=2\mu+\Lambda$; since $N\Gamma=(2\mu+N\Lambda)+2(N-1)\mu$, $\Gamma$ is bounded below by a positive constant. Let $\mu_h=\langle\mu^{-1}\rangle^{-1}$, and
\[
 k=\frac{E_{nn}+\langle\Lambda/\Gamma\rangle t_D}{\langle \Gamma^{-1}\rangle},
 \qquad \varsigma=2\mu_h E_{nt}.
\]

\begin{proposition}\label{prop:laminate}
Let $N\ge2$, let $\mathbb C$ be the layered isotropic tensor above, and let $k$ and $\varsigma$ be as above. For every $E\in\mathcal S$, the normal component, transverse shear vector, and tangential block of the homogenized stress are
\begin{align*}
 n\cdot(\mathbb C^\mathrm{hom}E)n &= k,\\
 P(\mathbb C^\mathrm{hom}E)n &= \varsigma,\\
 P(\mathbb C^\mathrm{hom}E)P
 &=2\langle\mu\rangle D+
 \left(\langle\Lambda/\Gamma\rangle k+
       \langle 2\mu\Lambda/\Gamma\rangle t_D\right)P.
\end{align*}
\end{proposition}

\begin{proof}
Put $\chi(y)=h(y_1)n+g(y_1)$, where $g(y_1)\in n^\perp$ and $h$ and $g$ are the mean-zero periodic primitives of
\[
 h'=\frac{k-\Lambda t_D}{\Gamma}-E_{nn},\qquad
 g'=\frac{\varsigma}{\mu}-2E_{nt}.
\]
By the definitions of $k$ and $\varsigma$,
\[
 \langle h'\rangle=k\langle \Gamma^{-1}\rangle-\langle\Lambda/\Gamma\rangle t_D-E_{nn}=0,\qquad
 \langle g'\rangle=\varsigma\langle\mu^{-1}\rangle-2E_{nt}=2E_{nt}-2E_{nt}=0,
\]
so these primitives are periodic and Lipschitz, and $\chi\in H^1_\#(Y;\R^N)$. Since $\nabla_y\chi=(h'n+g')\otimes n$ and $g'\cdot n=0$, the corrected strain $F=E+e_y\chi=E+h'\,n\otimes n+\sym(g'\otimes n)$ has
\[
 n\cdot Fn=E_{nn}+h',\qquad PFn=E_{nt}+\tfrac12g',\qquad PFP=D,\qquad
 \operatorname{tr}F=E_{nn}+h'+t_D=\frac{k+2\mu t_D}{\Gamma},
\]
where we used $\Gamma-\Lambda=2\mu$. For the stress $\sigma=2\mu F+\Lambda\operatorname{tr}(F)I$,
\[
 n\cdot\sigma n=\Gamma(E_{nn}+h')+\Lambda t_D=k,\qquad
 P\sigma n=2\mu E_{nt}+\mu g'=\varsigma .
\]
Hence $\sigma n=kn+\varsigma$ almost everywhere. Since $\sigma$ depends only on $y_1$, its divergence is the distributional derivative of this constant column. It is zero, which verifies the cell equation against all periodic vector tests. Since $\chi$ has mean zero, uniqueness on the mean-zero space gives $\chi=\chi_E$.

The averages of the normal and shear stresses are $k$ and $\varsigma$. For the tangential block, $P\sigma P=2\mu D+\Lambda\operatorname{tr}(F)P=2\mu D+\bigl(\Lambda k/\Gamma+2\mu\Lambda t_D/\Gamma\bigr)P$, and averaging yields the third formula.
\end{proof}

\paragraph{Comparison of the interior and exterior responses.}
The Voigt average $\overline{\mathbb C}$, which governs the exterior response, acts as $\overline{\mathbb C}E=2\langle\mu\rangle E+\langle\Lambda\rangle\operatorname{tr}(E)I$. For an uncorrected constant strain, the stress $\mathbb C(y)E$ depends only on $y_1$, and its divergence is the distributional derivative of its first column
\[
 \mathbb C(y)E\,n=\bigl(\Gamma(y_1)E_{nn}+\Lambda(y_1)t_D\bigr)n+2\mu(y_1)E_{nt} .
\]
Formula~\eqref{eq:contrast-kernel} therefore yields the following conditions for $\overline{\mathbb C}E=\mathbb C^\mathrm{hom}E$:
\[
 \Gamma E_{nn}+\Lambda t_D \quad\text{and}\quad 2\mu E_{nt}
 \quad\text{are constant almost everywhere on }(0,1).
\]
These are the normal and tangential components of the uncorrected traction on the layer planes.
For a transverse shear, $E_{nn}=0$ and $D=0$. The interior shear stress is $2\mu_h E_{nt}$ and the exterior shear stress is $2\langle\mu\rangle E_{nt}$. By Cauchy--Schwarz, $\langle\mu\rangle\langle\mu^{-1}\rangle\ge1$, with equality precisely for constant $\mu$ almost everywhere, so nonconstant $\mu$ produces a strict gap in the quadratic energy density for every nonzero such shear.

Assume $\Lambda=0$ and consider a tangential strain, $E_{nn}=0$ and $E_{nt}=0$, so that $E=D$. Then $k=\varsigma=0$, the cell corrector vanishes, and both tensors give the stress $2\langle\mu\rangle D$.

For example, take $\Lambda=0$ and equal layer fractions, with $\mu=1$ on the first half of the period and $\mu=4$ on the second. Then $\mu_h=(\frac12+\frac18)^{-1}=8/5$ and $\langle\mu\rangle=5/2$. For $E_{12}=E_{21}=\delta/2$ with all other entries zero, $E_{nt}=(\delta/2)e_2$, and the interior and exterior shear stresses are respectively $2\mu_h\delta/2=(8/5)\delta$ and $2\langle\mu\rangle\delta/2=(5/2)\delta$. The exterior shear stiffness thus exceeds the interior one by the factor $\langle\mu\rangle\langle\mu^{-1}\rangle=25/16$, that is, by about $56\%$. For $E_{22}=1$ with all other entries zero, both tensors give the stress $2\langle\mu\rangle\,e_2\otimes e_2=5\,e_2\otimes e_2$.

\section*{Declarations}

\emph{Funding.} The authors did not receive support from any organization for this work.

\emph{Competing interests.} The authors have no competing interests to declare that are relevant to the content of this article.

\emph{Data availability.} Data sharing is not applicable to this article, as no datasets were generated or analysed during the current study.

\end{document}